\documentclass[10pt,reqno]{amsart}
\usepackage[T1]{fontenc}
\usepackage{lmodern}
\usepackage{graphicx}
\usepackage{tikz}
\usetikzlibrary{arrows.meta,decorations.markings}
\usepackage{amsmath,amssymb}

\DeclareMathOperator{\Diff}{Diff}
\newcommand{\id}{\mathrm{id}}
\usepackage{mathrsfs}
\usepackage[margin=1.1in]{geometry}
\usepackage[hidelinks]{hyperref}
\usepackage{xcolor}
\AtBeginDocument{\everymath\expandafter{\the\everymath\displaystyle}}
\newtheorem{theorem}{Theorem}[section]
\newtheorem{proposition}[theorem]{Proposition}
\newtheorem{lemma}[theorem]{Lemma}
\newtheorem{corollary}[theorem]{Corollary}
\theoremstyle{definition}
\newtheorem{definition}[theorem]{Definition}
\theoremstyle{remark}

\newtheorem*{remark*}{Remark}

\newcounter{openquestion}
\renewcommand{\theopenquestion}{Q\arabic{openquestion}}
\newcommand{\openquestion}[1]{%
  \refstepcounter{openquestion}\IfBlankF{#1}{\label{#1}}\textbf{\theopenquestion.}%
}

\title[Asymptotic mean action without topological horseshoes]{Asymptotic mean action for area-preserving disk diffeomorphisms without topological horseshoes}
\author{Huadi Qu}
\address[Huadi Qu]{School of Mathematics, Sichuan University, Chengdu 610065, PR China}
\email{11849458@mail.sustech.edu.cn}
\author{Jian Wang}
\address[Jian Wang]{School of Mathematical Sciences and LPMC, Nankai University, Tianjin 300071, PR China}
\email{wangjian@nankai.edu.cn}
\author{Jingzhi Yan}
\address[Jingzhi Yan]{School of Mathematics, Sichuan University, Chengdu 610065, PR China}
\email{jyan@scu.edu.cn}
\date{}

\begin{document}
\begin{abstract}
We study the long-time averages of the action function for area-preserving diffeomorphisms of the closed disk. We prove that for every  $C^1$ area-preserving diffeomorphism of the closed disk without a topological horseshoe, these averages converge uniformly to a function that we call the \emph{asymptotic mean action}. The asymptotic mean action is continuous and constant on each Birkhoff recurrence class. Its range is the interval of mean actions of all invariant probability measures. The asymptotic mean action is constant on the whole disk exactly when the map has finite order or is an irrational pseudo-rotation. Otherwise, its range is a nondegenerate interval, and every value in this interval is a limit of mean actions of interior periodic orbits whose least periods tend to infinity. For $C^{1+\alpha}$ area-preserving disk diffeomorphisms with $0<\alpha<1$, the asymptotic mean action exists at every point if and only if the map has zero topological entropy.
\end{abstract}

\maketitle

\tableofcontents

\section{Introduction}

A periodic orbit of an area-preserving disk diffeomorphism has a well-defined mean action. Birkhoff's ergodic theorem gives a limiting mean action almost everywhere for each invariant probability measure. We study its existence at every point and its approximation by periodic mean actions for $C^1$ area-preserving disk diffeomorphisms without topological horseshoes.

\paragraph{\textbf{\upshape Setting and notation.}}
Let $D$ be the closed unit disk, denote by $\Diff^1_\omega(D)$ the group of $C^1$ diffeomorphisms preserving the normalized area form $\omega$, and let $\lambda$ be its standard primitive:
\[
\omega=\frac{1}{\pi}\,\mathrm{d}x\wedge\mathrm{d}y, \qquad \lambda=\frac{1}{2\pi}(x\,\mathrm{d}y-y\,\mathrm{d}x).
\]
For $f\in\Diff^1_\omega(D)$, fix an identity isotopy $I=(f_t)_{0\le t\le1}$, that is, a path in $\Diff^1_\omega(D)$ joining $\mathrm{id}$ to $f$ that is continuous in the $C^1$ topology. When no ambiguity arises, we also write $I$ for the homotopy class of this path relative to its endpoints. We denote by $\beta$ the real rotation number of the boundary lift determined by $I$.

The normalized action $a_I$ is determined by
\[
\mathrm{d}a_I=f^*\lambda-\lambda,\qquad a_I(z)=\theta_z(1)-\theta_z(0)\quad(z\in\partial D),
\]
where $\theta_z:[0,1]\to\mathbb R$ is any continuous lift of $t\mapsto f_t(z)$ in turns, so that $f_t(z)=e^{2\pi i\theta_z(t)}$.

For $n\ge1$, we write
\[
A_{I,n}(z)=\frac1n\sum_{j=0}^{n-1}a_I(f^j z).
\]
If $A_{I,n}(z)$ converges as $n\to\infty$, its limit is called the \emph{asymptotic mean action} of $z$ and denoted by $a_I^\infty(z)$. For a point $z$ of period $q$, this limit is $A_{I,q}(z)$, the mean action of its periodic orbit.

We write $\mathcal M(f)$ for the set of $f$-invariant Borel probability measures on $D$. The mean action of $\mu\in\mathcal M(f)$ is
\(\displaystyle
\int_D a_I\,\mathrm{d}\mu.
\)
In particular, the Calabi invariant $\operatorname{Cal}(I)=\int_D a_I\,\mathrm{d}\omega$ is the mean action of the normalized area measure $\omega$.

Both the mean action of every invariant probability measure and the asymptotic mean action, wherever it exists, are independent of the choice of primitive of $\omega$. Indeed, when replacing $\lambda$ by $\lambda+\mathrm{d}u$, we prescribe the boundary value $\theta_z(1)-\theta_z(0)+u(f(z))-u(z)$ for $z\in\partial D$. The action function then changes by the coboundary $u\circ f-u$ on all of $D$. This coboundary has integral zero with respect to every invariant probability measure, and its $n$-step average $(u\circ f^n-u)/n$ converges uniformly to zero.

Following Le Calvez and Tal~\cite{LCT19}, we call a compact set $Y\subset D$ a \emph{topological horseshoe} for $f$ if it is preserved by some iterate $f^r$ ($r\ge1$) and there is a homeomorphism $g:Z\to Z$ of a compact Hausdorff space admitting two factor maps with the following properties.
\begin{itemize}
\item The factor map from $(Z,g)$ onto $(Y,f^r|_Y)$ has finite fibers of uniformly bounded cardinality.
\item The second factor map sends $(Z,g)$ onto the two-sided Bernoulli shift $(\Sigma_q,\sigma)$ on $q\ge2$ symbols. Every sequence of least period $n$ under $\sigma$ has a preimage of least period $n$ under $g$.
\end{itemize}
\smallskip

\paragraph{\textbf{\upshape Earlier results and motivation.}}
In 2016, Hutchings related periodic mean actions to the Calabi invariant for smooth area-preserving disk maps that are rigid rotations near the boundary~\cite[Theorem~1.2]{Hut16}. When the Calabi invariant lies below the boundary rotation number, the infimum of the periodic mean actions is at most the Calabi invariant. Pirnapasov proved the same conditional bound for smooth disk maps with arbitrary boundary dynamics~\cite{Pir21}. Bramham and Pirnapasov then removed the hypothesis $\operatorname{Cal}(I)<\beta$ and proved that the Calabi invariant lies between the infimum and supremum of the interior periodic mean actions~\cite[Theorem~2 and Corollary~1]{BP24}. The key step in their proof was to show, using an extension of Viterbo's spectral invariants, that the boundary rotation number $\beta$ lies in the closure of the interior periodic mean action spectrum~\cite[Corollary~2]{BP24}.

For a fixed disk map $f$, we ask whether the mean actions of its periodic orbits can approximate $a_I^\infty(z)$ at each point $z$ where this limit exists. Bechara Senior, Le Calvez, and Pirnapasov posed this question for general area-preserving disk maps~\cite[Question~1.3]{BSLP23}. For the time-one map of a smooth autonomous Hamiltonian compactly supported in the interior of the disk, Bechara Senior proved  that $a_I^\infty$ exists everywhere and is continuous on $D$, and that the periodic mean actions are dense in its range~\cite[Propositions~3.3.1, 3.3.3 and~3.4.1]{BS23thesis}. For irrational pseudo-rotations, whose only periodic point is an interior fixed point, the question has a positive answer under a boundary hypothesis. Pirnapasov proved that the Calabi invariant of a smooth irrational pseudo-rotation equals its boundary rotation number~\cite{Pir21}, and Le Calvez proved the same equality in the $C^1$ case when the boundary map is $C^1$-conjugate to a rigid rotation~\cite[Theorem~1.1]{LC23}. Under the latter hypotheses, Bechara Senior, Le Calvez, and Pirnapasov showed that the action averages converge uniformly to $\beta$ on the entire disk~\cite[Theorem~1.6]{BSLP23}.

A related question is whether the closure of the periodic mean action spectrum is itself an interval. Hutchings asked the analogous question for the frequencies with which closed Reeb orbits intersect a given symplectic surface~\cite[Question~1.20]{Hut25Reeb}. Alizadeh, Cristofaro-Gardiner, Pirnapasov, and Shelukhin formulated the corresponding question for area-preserving surface maps with zero flux and gave a partial answer for the disk~\cite[Question~1.1 and Theorems~1.3--1.4]{ACGPS26}. They proved that, for a smooth area-preserving disk diffeomorphism of infinite order that is not a pseudo-rotation, the closure of the periodic mean action spectrum contains an interval of positive length, and they gave a quantitative estimate for approximation by periodic mean actions on that interval.

The results for autonomous Hamiltonians and irrational pseudo-rotations lead us to expect similar convergence and approximation properties for maps with zero topological entropy. The continuity of $a_I^\infty$ on $D$ would imply that its range is a closed interval, and periodic approximation would identify this interval with the closure of the periodic mean action spectrum. Since a topological horseshoe forces positive entropy~\cite[Introduction]{LCT19}, we study these properties for $C^1$ area-preserving disk diffeomorphisms without a topological horseshoe. We also investigate how positive entropy can obstruct the convergence of the action averages and the continuity of the asymptotic mean action.\smallskip

\paragraph{\textbf{\upshape Uniform convergence and Birkhoff recurrence classes.}}
Following Arnaud~\cite[Section~1.2]{Arnaud01} and using the terminology of Le Calvez and Tal~\cite[Section~2.4]{LCT19}, we recall the notions of Birkhoff connection and recurrence class. A \emph{Birkhoff connection} $z\leadsto z'$ exists if, for every neighborhood $U$ of $z$ and every neighborhood $V$ of $z'$, there is an $n\ge1$ such that $f^n(U)\cap V\ne\varnothing$. A point is \emph{Birkhoff recurrent} if it lies on a finite cycle of Birkhoff connections. Two points belong to the same \emph{Birkhoff recurrence class} if they lie on a common cycle. We denote the class of $z$ by $\mathcal B_f(z)$, or simply by $\mathcal B(z)$. Since $f$ preserves area, every point of $D$ is non-wandering and hence Birkhoff recurrent.

We prove the following uniform convergence result for the action averages.

\begin{theorem}
\label{thm:main}
Let \(f\in\operatorname{Diff}^1_\omega(D)\) have no topological horseshoe. Then:
\begin{enumerate}
\item The action averages \(A_{I,n}\) converge uniformly on \(D\) to a continuous function. Consequently, \(a_I^\infty(z)\) exists for every \(z\in D\), and \(a_I^\infty\) is continuous on \(D\) and \(f\)-invariant.
\item The function \(a_I^\infty\) is constant on every Birkhoff recurrence class \(\mathcal B\) and satisfies \(a_I^\infty|_{\partial D}=\beta\).
\item The range of \(a_I^\infty\) satisfies
\[
a_I^\infty(D) =\left[\min_D a_I^\infty,\max_D a_I^\infty\right] =\left\{\int_D a_I\,\mathrm{d}\mu:\mu\in\mathcal M(f)\right\}.
\]
\end{enumerate}
\end{theorem}

We note that no additional condition is imposed on the boundary map. The proof is based on the following rigidity result for the mean actions of invariant measures supported on the same Birkhoff recurrence class.

\begin{samepage}
\begin{proposition}
\label{prop:class-rigidity}
Let \(f\in\operatorname{Diff}^1_\omega(D)\) have no topological horseshoe. For every Birkhoff recurrence class \(\mathcal B\) of \(f\), the set
\[
\mathcal M_f(\mathcal B) =\bigl\{\mu\in\mathcal M(f):\operatorname{supp}\mu\subset\mathcal B\bigr\}
\]
is nonempty, and all measures in \(\mathcal M_f(\mathcal B)\) have the same mean action.
\end{proposition}
\end{samepage}

As a direct corollary, class rigidity above also gives a criterion for the existence of a topological horseshoe.

\begin{corollary}
Let \(f\in\operatorname{Diff}^1_\omega(D)\). If a Birkhoff recurrence class contains the supports of two invariant probability measures with different mean actions, then \(f\) has a topological horseshoe and positive topological entropy.
\end{corollary}

In particular, \(f\) has a topological horseshoe and positive topological entropy if two periodic orbits with different mean actions are joined by a Birkhoff connection. A heteroclinic orbit between them gives such a connection.\smallskip

\paragraph{\textbf{\upshape Constancy and periodic approximation.}}
We next characterize the maps for which the limit is constant. We say that $f$ has \emph{finite order} if $f^q=\id$ for some $q\ge1$.

\begin{theorem}
\label{thm:global-rigidity}
Let \(f\in\operatorname{Diff}^1_\omega(D)\) have no topological horseshoe. The function \(a_I^\infty\) is constant if and only if \(f\) has finite order or is an irrational pseudo-rotation.
\end{theorem}

We now turn to approximation by the mean actions of periodic orbits of $f$. We write $\operatorname{Fix}(f)=\{z:f(z)=z\}$ and $\operatorname{Per}(f)=\bigcup_{q\ge1}\operatorname{Fix}(f^q)$. For $p\in\operatorname{Per}(f)$, we denote its least period by $\operatorname{per}_f(p)$. The periodic mean action spectrum and its restriction to interior orbits are the sets
\[
\begin{aligned}
\mathcal S(I)&=\{a_I^\infty(p):p\in\operatorname{Per}(f)\},\qquad \mathcal S_{\mathrm{int}}(I) &=\{a_I^\infty(p):p\in\operatorname{Per}(f)\cap\operatorname{int}D\}.
\end{aligned}
\]

\begin{theorem}
\label{thm:periodic-approximation}
Suppose that \(f\in\operatorname{Diff}^1_\omega(D)\) has no topological horseshoe, has infinite order, and is not an irrational pseudo-rotation. Then the range of \(a_I^\infty\) is a nondegenerate closed interval, and
\[
a_I^\infty(D) =\overline{\mathcal S(I)} =\overline{\mathcal S_{\mathrm{int}}(I)} =\overline{\{a_I^\infty(p):p\in\operatorname{Per}(f)\cap\operatorname{int}D, \ \operatorname{per}_f(p)>N\}},
\]
for every integer \(N\ge1\). In particular, every value of \(a_I^\infty\) is the limit of asymptotic mean actions of interior periodic orbits whose least periods tend to infinity.
\end{theorem}

Combining Theorems~\ref{thm:global-rigidity} and~\ref{thm:periodic-approximation}, we obtain \(\overline{\mathcal S(I)}=a_I^\infty(D)\) for every \(C^1\) area-preserving disk diffeomorphism without a topological horseshoe, and this common set is a closed interval, possibly a single point. In this setting, this answers both the approximation question of Bechara Senior, Le Calvez, and Pirnapasov~\cite[Question~1.3]{BSLP23} and the interval question of Alizadeh et al.~\cite[Question~1.1]{ACGPS26}.\smallskip

\paragraph{\textbf{\upshape Horseshoes and nonconvergence.}}
We now ask when the action averages can fail to converge. We first consider an \emph{interior hyperbolic full-shift horseshoe}, that is, a compact, locally maximal, uniformly hyperbolic set $\Lambda\subset\operatorname{int}D$ for some iterate $f^m$, $m\ge1$, such that $f^m|_\Lambda$ is conjugate to the two-sided full shift on at least two symbols. In Section~\ref{sec:entropy-nonconvergence} we show that $\Lambda$ contains two periodic points of $f$ with different mean actions. The full-shift coding then gives a point in $\Lambda$ whose action averages converge to these two values along different subsequences.

Every such horseshoe is a topological horseshoe, and every topological horseshoe gives positive topological entropy~\cite[Introduction]{LCT19}. Conversely, for $C^{1+\alpha}$ diffeomorphisms of compact surfaces, positive topological entropy implies the existence of a hyperbolic horseshoe by Katok's theorem~\cite[Corollary~(4.3)]{Kat80}. This leads us to the following criterion.

\begin{samepage}
\begin{theorem}
\label{thm:entropy-convergence}
For $f\in\operatorname{Diff}^{1+\alpha}_\omega(D)$ with $0<\alpha<1$, the following are equivalent.
\begin{enumerate}
\item $h_{\mathrm{top}}(f)=0$;
\item $f$ has no topological horseshoe;
\item $A_{I,n}$ converges uniformly on $D$;
\item $A_{I,n}(z)$ converges for every $z\in D$.
\end{enumerate}
\end{theorem}
\end{samepage}

\paragraph{\textbf{\upshape Open problems.}}
At $C^1$ regularity, we show in Section~\ref{sec:entropy-nonconvergence} that an interior hyperbolic full-shift horseshoe contains both a point where the action averages fail to converge and a periodic point at which the asymptotic mean action is discontinuous on its domain of definition. We ask whether a topological horseshoe alone forces these two phenomena.

Suppose that $f\in\Diff^1_\omega(D)$ has a topological horseshoe, and let
\[
E_I=\{z\in D:A_{I,n}(z)\text{ converges as }n\to\infty\}.
\]
By Birkhoff's ergodic theorem, $E_I$ has full measure with respect to every $f$-invariant probability measure, including normalized area. We give $E_I$ the subspace topology inherited from $D$.

\openquestion{} Must there be a point in $D\setminus E_I$?

\openquestion{} Must $a_I^\infty:E_I\to\mathbb R$ be discontinuous at some point of $E_I$?

\bigskip

\paragraph{\textbf{\upshape Organization.}}
Section~\ref*{sec:action-winding} recalls the action--winding identity. In Section~\ref*{sec:convergence}, we deduce Theorem~\ref{thm:main} from Proposition~\ref{prop:class-rigidity}. Sections~\ref*{sec:rotation-classification}--\ref*{sec:uniform-estimate} are devoted to the proof of Proposition~\ref{prop:class-rigidity}. In Section~\ref*{sec:rotation-classification}, we use rotation theory to distinguish three cases for a Birkhoff recurrence class. In Section~\ref*{sec:class-mean-action}, we compare the mean actions of invariant measures supported on the same class in each of these cases. The irrational-type case requires a uniform estimate for mean winding, which we prove in Section~\ref*{sec:uniform-estimate} using the transverse isotopy constructed in Appendix~\ref*{sec:transverse-isotopy}. Sections~\ref*{sec:global-rigidity} and~\ref*{sec:periodic-approximation} prove the constancy criterion (Theorem~\ref{thm:global-rigidity}) and the periodic approximation result (Theorem~\ref{thm:periodic-approximation}), respectively. Section~\ref*{sec:entropy-nonconvergence} studies nonconvergence on hyperbolic horseshoes and proves the entropy criterion (Theorem~\ref{thm:entropy-convergence}).

\bigskip

\paragraph{\textbf{\upshape Acknowledgements and AI assistance.}}

We thank Prof.~Zhihong Xia for bringing this problem to our attention, and Prof.~Patrice Le Calvez for introducing a key technique and for helpful discussions during the 2025 conferences at Nankai University. Huadi Qu was supported by the China Postdoctoral Science Foundation (No. 2025M773089). Jian Wang was partially supported by NSFC (No. 12361141812) and the Fundamental Research Funds for the Central University (No. 63213122).  Jingzhi Yan was supported by NSFC (No. 12371193).

In our winter study group in early 2026, we proposed treating the problem in three cases and developed the framework for the proof. In discussions with ChatGPT, we adjusted Le Calvez's method for torus diffeomorphisms~\cite{LC99} to the planar case, and obtained the isotopy--foliation construction presented in the appendix. This allowed us to complete the proof. We also used ChatGPT to polish the final draft. The authors take full responsibility for the final result.

\section{Action and winding numbers}\label{sec:action-winding}

We recall the action--winding identity, a main tool in the proof of Proposition~\ref{prop:class-rigidity}, and establish auxiliary facts about isotopies and coboundaries.

\begin{definition}
The winding number $W_{I}(z,z')$ of a pair of distinct points $z,z'\in D$ is the real number
\[
W_I(z,z'):=\theta(1)-\theta(0),
\]
where $\theta:[0,1]\to\mathbb R$ is a continuous angular lift in turns, so that
\[
\frac{f_t(z')-f_t(z)}{\|f_t(z')-f_t(z)\|}=e^{2\pi i\theta(t)}.
\]
\end{definition}

Two identity isotopies of $f$ that have the same real boundary rotation number are homotopic relative to their endpoints. Both the normalized action and the pairwise winding number depend only on the homotopy class of the isotopy relative to its endpoints. The map $W_{I}$ is continuous and bounded on $(D\times D)\setminus\Delta$, where $\Delta=\{(z,z)\mid z\in D\}.$ Since $I$ is continuous in the $C^1$ topology, $W_I$ extends continuously to the blow-up of the diagonal in $D\times D$, obtained by replacing each $(z,z)$ by the unit tangent directions at $z$. Hence $W_{I}$ is bounded.

Write $a=a_I$. For $m\ge1$, let $I^m$ be the concatenation of the paths $t\mapsto f_t\circ f^j$, $0\le j<m$. The normalization gives
\[
 a_m:=a_{I^m}=\sum_{j=0}^{m-1}a\circ f^j=mA_{I,m}.
\]
The next lemma recalls the finite-time action--winding estimate of Bechara Senior, Le Calvez, and Pirnapasov~\cite[Theorem~4.1]{BSLP23}.

\begin{lemma}
\label{lem:finite-action-winding}
Let \(f\in\operatorname{Diff}^1_\omega(D)\), and let \(I\) be an identity isotopy of \(f\). Then
\[
 \left|A_{I,n}(z)-\frac1n\int_D W_{I^n}(z,z')\,\mathrm{d}\omega(z')\right| \le\frac8n \qquad(z\in D,\ n\ge1).
\]
\end{lemma}

Lemma~\ref{lem:finite-action-winding} requires no additional assumption on the boundary map. Let $\mu$ be an $f$-invariant probability measure. Integrating the estimate with respect to $\mu$ and using the invariance of $\mu$ and $\omega$, we obtain, as in~\cite[equations~(4.2)--(4.4)]{BSLP23}, an estimate for the difference between the mean action and the mean winding for a single iterate. This difference is at most $8/n$ for every $n\ge1$. Letting $n\to\infty$ gives the following action--winding identity.

\begin{proposition}
\label{prop:action-winding}
For every \(f\)-invariant Borel probability \(\mu\) on \(D\),
\[
 \int_D a_I\,\mathrm{d}\mu =\int_{D\times D}W_I(z,z')\,\mathrm{d}\mu(z)\,\mathrm{d}\omega(z').
\]
\end{proposition}

For \(m\ge1\), applying Proposition~\ref{prop:action-winding} to \(f^m\) and \(I^m\) gives the same identity for every \(f^m\)-invariant probability measure. In particular, if \(f^m(p)=p\), taking \(\mu=\delta_p\) gives
\[
 a_m(p)=\int_D W_{I^m}(p,z)\,\mathrm{d}\omega(z).
\]

Given an identity isotopy $I=(f_t)_{0\le t\le1}$, we say that a point $p$ is \emph{fixed by $I$} if $f_t(p)=p$ for every $t\in[0,1]$. The next lemma follows by applying the construction in the proof of Le Calvez's Lemma~7.2~\cite{LC16} to the straight-line contraction of the loop $t\mapsto f_t(p)$ to $p$, where $p$ is an interior fixed point of $f$.

\begin{lemma}\label{lem:isotopy-fixing}
Let $I=(f_t)_{0\le t\le1}$ be an identity isotopy of $f\in\Diff^1_\omega(D)$. If $p$ is a fixed point of $f$ in the interior of $D$, then there is an identity isotopy $J=(h_t)_{0\le t\le1}$ of $f$ satisfying
\[
 h_t(p)=p,\qquad h_t|_{\partial D}=f_t|_{\partial D} \quad(0\le t\le1).
\]
Moreover, $I$ and $J$ are homotopic relative to their endpoints.
\end{lemma}

Next we extend the $C^1$ isotopy to the plane.

\begin{lemma}\label{lem:anchored-extension}
Let $I=(f_t)_{0\le t\le1}$ be an identity isotopy of $f\in\Diff^1_\omega(D)$, and suppose that $p\in\operatorname{int}D$ is fixed by $I$. Then \(I\) extends to an area-preserving identity isotopy on \(\mathbb R^2\) that is continuous in the \(C^1\) topology. All maps in the extended isotopy are equal to the identity outside a common compact set.
\end{lemma}

\begin{proof}
First suppose that $g\in\Diff^1_\omega(D)$ is $C^1$-close to the identity. In the area coordinates $z=\sqrt{1-s}\,e^{2\pi i\theta}$, write $g(\theta,s)=(\Theta,S)$. Since $S=0$ on the boundary and $\partial_s S>1/2$ on a fixed inner collar, we may use $(\theta,S)$ as coordinates on a smaller collar $0\le S\le a$ common to all such $g$. Area preservation gives $\partial_S s=\partial_\theta\Theta$.  We can define the generating function $\Phi(\theta,S)=\int_0^S(\Theta(\theta,S')-\theta)\,\mathrm{d}S'$, and have
\begin{equation}\label{eq:collar-generating}
 S-s=-\partial_\theta\Phi(\theta,S),\qquad \Theta-\theta=\partial_S\Phi(\theta,S).
\end{equation}

For $-a/2\le S<0$, define
\[
 \widetilde\Phi(\theta,S) =\chi(S)\bigl(\Phi(\theta,-2S)-3\Phi(\theta,-S)\bigr),
\]
where $\chi$ is a fixed smooth cutoff which equals $1$ near $0$ and vanishes near $-a/2$. Set $\widetilde\Phi=\Phi$ for $0\le S\le a$ and $\widetilde\Phi=0$ for $S<-a/2$.

At $S=0$, the two formulas agree because $\Phi(\theta,0)=0$. The first and second derivatives of the reflection formula with respect to $S$ are, at $S=0$,
\[
 (-2+3)\partial_S\Phi(\theta,0) \quad\text{and}\quad (4-3)\partial_S^2\Phi(\theta,0),
\]
respectively. Thus the derivatives up to order two agree along $S=0$, and $\widetilde\Phi$ is $C^2$ across the boundary.

By \eqref{eq:collar-generating}, the first derivatives of $\Phi$ depend continuously on $g$ in the $C^1$ topology. The same is therefore true of $\widetilde\Phi$ in the $C^2$ topology. Moreover, $\widetilde\Phi=0$ when $g=\id$. Hence
\[
 1+\partial_{\theta S}\widetilde\Phi>0
\]
provided that $g$ is sufficiently $C^1$-close to the identity.

Let $\widetilde g$ be the map generated by $\widetilde\Phi$ as in \eqref{eq:collar-generating}. For fixed $\theta$, the radial equation defines an increasing diffeomorphism of $(-\infty,0]$ onto itself. For fixed $S$, the angular equation defines an increasing circle diffeomorphism of degree one. It follows that $\widetilde g$ is a $C^1$ area-preserving diffeomorphism of the exterior.

On the inner collar, the same equations define $g$. We may therefore join $\widetilde g$ to $g$ on $D$ to obtain a $C^1$ diffeomorphism of the plane. This extension depends continuously on $g$ in the $C^1$ topology and is the identity for
\[
 |z|\ge\sqrt{1+a/2}.
\]

Choose a subdivision $0=t_0<t_1<\cdots<t_r=1$ such that $f_t\circ f_{t_i}^{-1}$ is $C^1$-close to the identity whenever $t\in[t_i,t_{i+1}]$. Extend each of these paths by the construction above. Starting at $t=0$, compose each extended path with the extension already obtained at $t_i$.

At the subdivision times the pieces agree, since the identity extends to the identity. The resulting isotopy is continuous in the \(C^1\) topology, area-preserving, and has common compact support. It agrees with $I$ on $D$ and therefore fixes $p$.
\end{proof}

We will also use the following fact about coboundaries.

\begin{lemma}\label{lem:coboundary}
Suppose that $F:X\to X$ preserves a finite measure $\mu$. For a measurable function $\varphi:X\to\mathbb R$, let $\psi=\varphi\circ F-\varphi$ and denote its negative part by $\psi^-:=\max\{-\psi,0\}$. If $\psi^-\in L^1(\mu)$, then $\psi\in L^1(\mu)$ and $\int_X\psi\,\mathrm{d}\mu=0$.
\end{lemma}

\begin{proof}
The $F$-invariance of $\mu$ implies that $\varphi$ and $\varphi\circ F$ have the same distribution. Hence, for every $t\in\mathbb R$,
\[
 \mu\{\varphi\le t<\varphi\circ F\} =\mu\{\varphi\circ F\le t<\varphi\}.
\]
Writing $\psi^+=\max\{\psi,0\}$, integration in $t$ and Tonelli's theorem give
\[
 \int_X\psi^+\,\mathrm{d}\mu =\int_X\psi^-\,\mathrm{d}\mu<\infty.
\]
Thus $\psi\in L^1(\mu)$ and $\int_X\psi\,\mathrm{d}\mu=0$.
\end{proof}

\section{From class rigidity to uniform convergence of the action averages}
\label{sec:convergence}

In this Section, we will prove Theorem~\ref{thm:main} assuming Proposition~\ref{prop:class-rigidity}. We begin with a lemma on limits of empirical measures whose initial points vary.

\begin{lemma}\label{lem:empirical-support}
Let $f$ be an area-preserving homeomorphism of $D$. Suppose that $z_k\to z$ in $D$ and that $n_k\to\infty$ is a sequence of positive integers. Then every weak accumulation point $\mu$ of the empirical measures
\[
 \frac{1}{n_k}\sum_{j=0}^{n_k-1}\delta_{f^j(z_k)}
\]
is $f$-invariant and satisfies $\operatorname{supp}\mu\subset\mathcal B_f(z)$.
\end{lemma}

\begin{proof}
Write $\mu_k$ for the empirical measures and pass to a subsequence for which $\mu_k$ converges weakly to $\mu$. Since
\[
 f_*\mu_k-\mu_k =\frac{\delta_{f^{n_k}(z_k)}-\delta_{z_k}}{n_k} \longrightarrow0
\]
weakly, the measure $\mu$ is $f$-invariant.

Let $z'\in\operatorname{supp}\mu$, and let $U$ and $V$ be relatively open neighborhoods of $z$ and $z'$, respectively. For all large $k$, we have $z_k\in U$ and
\[
 \mu_k(V)>\frac1{n_k},
\]
because $\liminf_k\mu_k(V)\ge\mu(V)>0$. Thus there is an $n>0$ such that $f^n(z_k)\in V$, and consequently $z\leadsto z'$.

The open set $U\cap f^{-n}(V)$ has positive area. By Poincar\'e recurrence, a point in this set returns to it after some $m>n$ iterates. Its $n$th iterate lies in $V$, and its $(m-n)$th iterate thereafter lies in $U$. Hence $z'\leadsto z$, which proves that $z'\in\mathcal B_f(z)$.
\end{proof}

\begin{proof}[Proof of Theorem~\ref{thm:main} assuming Proposition~\ref{prop:class-rigidity}]
By Proposition~\ref{prop:class-rigidity}, each Birkhoff recurrence class $\mathcal B$ supports an invariant probability measure, and all such measures have the same mean action, which we denote by $c(\mathcal B)$. Let $z_k\to z$ in $D$ and $n_k\to\infty$. Write $\mu_k$ for the corresponding empirical measures in Lemma~\ref{lem:empirical-support}. Every weak accumulation point of $(\mu_k)$ belongs to $\mathcal M_f(\mathcal B_f(z))$. Since $D$ is compact, every subsequence of $(\mu_k)$ has a weakly convergent subsequence. The continuity of $a_I$ therefore gives
\begin{equation}\label{eq:moving-base-average}
 A_{I,n_k}(z_k)=\int_D a_I\,\mathrm{d}\mu_k\longrightarrow c(\mathcal B_f(z)).
\end{equation}
Taking $z_k=z$ and $n_k=k$, we obtain $a_I^\infty(z)=c(\mathcal B_f(z))$ for every $z\in D$. Thus $a_I^\infty$ is constant on each Birkhoff recurrence class.

To prove continuity, let $z_k\to z$ and choose $n_k\ge k$ such that
\[
 |A_{I,n_k}(z_k)-a_I^\infty(z_k)|<1/k.
\]
Equation~\eqref{eq:moving-base-average} then implies that $a_I^\infty(z_k)\to a_I^\infty(z)$.

Suppose that the convergence is not uniform. We can then find $n_k\to\infty$ and $z_k\in D$ such that
\[
 |A_{I,n_k}(z_k)-a_I^\infty(z_k)|
\]
stays bounded away from zero. After passing to a subsequence, $z_k\to z$. This contradicts \eqref{eq:moving-base-average} and the continuity of $a_I^\infty$.

Moreover,
\[
 A_{I,n}(f(z))-A_{I,n}(z) =\frac{a_I(f^n(z))-a_I(z)}{n} \longrightarrow0,
\]
since $a_I$ is bounded. Thus $a_I^\infty$ is $f$-invariant.

On $\partial D$, the function $a_I$ is the angular displacement in turns for the lift determined by $I$. Its orbit averages therefore converge to the boundary rotation number $\beta$.

Finally, $D$ is compact and connected, so
\[
 a_I^\infty(D) =[\min_D a_I^\infty,\max_D a_I^\infty].
\]
For every $\mu\in\mathcal M(f)$, invariance gives
\[
 \int_D A_{I,n}\,\mathrm{d}\mu =\int_D a_I\,\mathrm{d}\mu.
\]
Uniform convergence implies that the latter integral equals $\int_D a_I^\infty\,\mathrm{d}\mu$. Hence the mean action of $\mu$ lies in $a_I^\infty(D)$. Conversely, for every $z\in D$, a weak accumulation point of the empirical measures based at $z$ is an invariant probability with mean action $a_I^\infty(z)$. This proves assertion~(3).
\end{proof}

\section{Rotation theory and classification of Birkhoff recurrence classes}
\label{sec:rotation-classification}

In this section, we first study the connected components of irrational rotation levels on the annulus and the disk and construct invariant neighborhoods of these components. We then collapse the boundary of the disk to a point and use the induced map on the sphere to classify Birkhoff recurrence classes. In Proposition~\ref{prop:disk-class-reduction}, we describe the dynamics in each of the three cases. We use this classification in Section~\ref{sec:class-mean-action} to compare mean actions and return to the rational- and irrational-type cases in Section~\ref{sec:periodic-approximation} to approximate asymptotic mean action values by the mean actions of periodic orbits.

We use two operations in this section. We blow up an interior fixed point by replacing it with an invariant circle, and we collapse an invariant compact connected set  to a fixed point. Both operations preserve the absence of topological horseshoes. Indeed, away from the exceptional circle or point, the modified map is conjugate to the original map. It therefore suffices to show that if the modified map has a horseshoe, it has one disjoint from the exceptional set. In the finite extension defining the horseshoe, the part lying over the exceptional set has zero entropy, so its image in the full shift omits some finite word $w$. For two distinct symbols $a$ and $b$, the words $wa$ and $wb$ can be concatenated freely to give a full two-shift under the $(|w|+1)$st iterate of the shift, and hence a smaller horseshoe disjoint from the exceptional set.

\subsection{Rotation theory on the annulus}

We denote the open annulus $\mathbb S^1\times\mathbb R$ by $\mathbb{A}$ and the closed annulus $\mathbb S^1\times[0,1]$ by $\mathbb{A}_c$, where $\mathbb S^1=\mathbb R/\mathbb Z$. Let $h$ be a homeomorphism of either annulus isotopic to the identity, and fix a lift $\widetilde h$ to the universal cover. Let $\pi_1$ denote the first-coordinate projection on the cover.

On the closed annulus, the rotation number of $z$ relative to $\widetilde h$ is defined, whenever the limit exists, by
\[
 \rho_{\widetilde h}(z) =\lim_{n\to\infty} \frac{\pi_1(\widetilde h^n(\widetilde z))- \pi_1(\widetilde z)}{n},
\]
where $\widetilde z$ is any lift of $z$. The limit is independent of the choice of  \(\widetilde{z}\). On the open annulus, we restrict our attention to recurrent points and use the same formula, requiring the same limit along every sequence $n_j\to\infty$ for which the points $h^{n_j}(z)$ lie in a common compact subset of $\mathbb{A}$.

For either annulus, changing the lift of $h$ gives
\[
 \rho_{T^k\widetilde h}(z)=\rho_{\widetilde h}(z)+k,\qquad k\in\mathbb Z,
\]
where $T$ is the deck transformation $T(x,y)=(x+1,y)$.

We now consider a homeomorphism $h$ of the closed annulus $\mathbb{A}_c$ that is isotopic to the identity and has no topological horseshoe. We assume that $h$ preserves an area measure, i.e., a finite Borel measure with full support and no atoms. Under these assumptions, the following proposition follows from a result of Conejeros~\cite[Lemma~3.4]{Conejeros2026}.

\begin{proposition}
\label{prop:closed-annulus}
The rotation number $\rho_{\widetilde h}(z)$ exists for every $z\in\mathbb{A}_c$, and the function $\rho_{\widetilde h}$ is continuous and $h$-invariant.
\end{proposition}

Fix any lift $\widetilde h$ of $h$, and denote the corresponding rotation function by $\rho=\rho_{\widetilde h}$.

\begin{lemma}
\label{lem:periodic-inessential-disk}
If $B\subset\operatorname{int}\mathbb A_c$ is an inessential open topological disk such that $h^k(B)=B$ for some integer $k\geq1$, then $\rho$ is constant on $B$, with value $m/k$ for some $m\in\mathbb Z$.
\end{lemma}

\begin{proof}
Choose a lift $\widetilde B$ of $B$ and let $m\in\mathbb Z$ be the integer such that $\widetilde h^{\,k}(\widetilde B)=T^m\widetilde B$. Let $z\in B$ be recurrent under $h^k$ and choose positive integers $n_i\to\infty$ such that $h^{kn_i}(z)\to z$. Let $\widetilde z$ be the lift of $z$ in $\widetilde B$. Since $\widetilde B$ projects homeomorphically onto $B$, the points $T^{-mn_i}\widetilde h^{\,kn_i}(\widetilde z)$ converge to $\widetilde z$ in $\widetilde B$. Dividing the horizontal displacement by $kn_i$ and passing to the limit gives $\rho(z)=m/k$ by Proposition~\ref{prop:closed-annulus}. Since $h^k$ preserves area, its recurrent points are dense in $B$ by the Poincar\'e recurrence theorem. The conclusion follows from the continuity of $\rho$.
\end{proof}

We now consider irrational rotation levels. Fix an irrational number $\alpha\in\rho(\mathbb{A}_c)$ and let $K$ be a connected component of $\rho^{-1}(\alpha)$. For each $\varepsilon>0$, denote by $C_\varepsilon$ the connected component of $\{|\rho-\alpha|\leq\varepsilon\}$ containing $K$. Both $K$ and $C_\varepsilon$ are compact.

\begin{proposition}
\label{prop:rotation-bands}
For every $\varepsilon>0$, both $K$ and $C_\varepsilon$ are essential $h$-invariant subsets of $\mathbb{A}_c$. Each connected component of either $\mathbb{A}_c\setminus K$ or $\mathbb{A}_c\setminus C_\varepsilon$ contains exactly one boundary circle of $\mathbb{A}_c$.

Moreover, with interiors and boundaries taken in $\mathbb{A}_c$, we have
\[
 K\subset\operatorname{int}_{\mathbb{A}_c} C_\varepsilon \subset C_\varepsilon \subset\operatorname{int}_{\mathbb{A}_c} C_{2\varepsilon}, \qquad \bigcap_{\varepsilon>0}C_\varepsilon=K, \quad\text{and}\quad \partial_{\mathbb{A}_c} C_\varepsilon\subset\{|\rho-\alpha|=\varepsilon\}.
\]
\end{proposition}

\begin{proof}
For every $\varepsilon>0$, each point of $C_\varepsilon$ at which $|\rho-\alpha|<\varepsilon$ has a connected open neighborhood in $\{|\rho-\alpha|<\varepsilon\}$. This neighborhood lies in $C_\varepsilon$ by maximality of the connected component. It follows that
\[
 K\subset\operatorname{int}_{\mathbb{A}_c} C_\varepsilon, \qquad \partial_{\mathbb{A}_c} C_\varepsilon\subset\{|\rho-\alpha|=\varepsilon\}.
\]
Since $C_\varepsilon$ is connected and contains $K$, it lies in $C_{2\varepsilon}$. At every point of $C_\varepsilon$ we have $|\rho-\alpha|\leq\varepsilon<2\varepsilon$, so the same argument gives $C_\varepsilon\subset\operatorname{int}_{\mathbb{A}_c} C_{2\varepsilon}$.

In particular, $C_\varepsilon$ has nonempty interior and therefore has positive area. Since $\rho$ is $h$-invariant, the distinct iterates of $C_\varepsilon$ are disjoint connected components of $\{|\rho-\alpha|\leq\varepsilon\}$ and have the same area. Since the total area is finite, there exists $k\geq 1$ such that $h^k(C_\varepsilon)=C_\varepsilon$.

If $K$ or $C_\varepsilon$ intersects a boundary circle of $\mathbb{A}_c$, it contains the entire circle, since the circle is connected and $\rho$ is constant on it. We now prove by contradiction that $C_\varepsilon$ is essential. Suppose that it is inessential. Then $C_\varepsilon$ is disjoint from both boundary circles. Moreover, every lift of $C_\varepsilon$ to the universal cover is compact. Choose one such lift $\widetilde C_\varepsilon$. Since $h^k(C_\varepsilon)=C_\varepsilon$, there is an integer $m$ such that $\widetilde h^{\,k}(\widetilde C_\varepsilon)=T^m\widetilde C_\varepsilon$. For any $z\in K$, every lift $\widetilde z\in\widetilde C_\varepsilon$ of $z$ satisfies $T^{-nm}\widetilde h^{\,kn}(\widetilde z)\in\widetilde C_\varepsilon$ for all $n\geq 1$. By compactness, the horizontal displacement of $\widetilde z$ over $kn$ iterates is $nm+O(1)$. Hence $\rho(z)=m/k$, contradicting the fact that $\rho(z)=\alpha$ is irrational. Thus $C_\varepsilon$ is essential.

We next show that every connected component of $\mathbb{A}_c\setminus C_\varepsilon$ intersects a boundary circle of $\mathbb{A}_c$. Suppose that some connected component $B$ is disjoint from both boundary circles. Then $B$ is an inessential open disk in $\mathbb{A}_c$. Since $h^k(C_\varepsilon)=C_\varepsilon$, the iterates of $B$ under $h^k$ are connected components of $\mathbb{A}_c\setminus C_\varepsilon$ and have the same positive area. Distinct connected components are disjoint, so finiteness of the total area implies that $B$ is periodic. By Lemma~\ref{lem:periodic-inessential-disk}, $\rho$ takes a constant value $c$ on $B$. By continuity, $\rho=c$ on $\partial_{\mathbb{A}_c}B$ as well. Since this boundary lies in $C_\varepsilon$, we have $|c-\alpha|\leq\varepsilon$. Thus $B\subset\{|\rho-\alpha|\leq\varepsilon\}$ and $\overline B\cap C_\varepsilon\neq\varnothing$. It follows that $B\cup C_\varepsilon$ is a connected subset of $\{|\rho-\alpha|\leq\varepsilon\}$ strictly containing the connected component $C_\varepsilon$, a contradiction.

Each connected component of $\mathbb{A}_c\setminus C_\varepsilon$ therefore contains the whole boundary circle that it intersects, and essentiality of $C_\varepsilon$ prevents it from intersecting both.

We now show that $h(C_\varepsilon)=C_\varepsilon$. If $C_\varepsilon$ intersects a boundary circle, then both $C_\varepsilon$ and $h(C_\varepsilon)$ contain that circle. As connected components of $\{|\rho-\alpha|\leq\varepsilon\}$, they must coincide. Suppose now that $C_\varepsilon$ is disjoint from both boundary circles. Its complement has two connected components, each containing one boundary circle. If $h(C_\varepsilon)\ne C_\varepsilon$, then $h(C_\varepsilon)$ is disjoint from $C_\varepsilon$ and lies in one of these connected components, say $U$. The complement of $U$ is connected and disjoint from $h(C_\varepsilon)$. It contains the boundary circle outside $h(U)$, so it lies in the other connected component of $\mathbb{A}_c\setminus h(C_\varepsilon)$. Thus $h(U)\subset U$, and hence $C_\varepsilon=h^k(C_\varepsilon)\subset U$, a contradiction.

The sets $C_\varepsilon$ decrease as $\varepsilon$ decreases to zero. Their intersection is compact and connected, contains $K$, and lies in $\rho^{-1}(\alpha)$. Since $K$ is a connected component of this level set, the intersection equals $K$. It follows that $h(K)=K$. Every arc joining the boundary circles intersects each $C_\varepsilon$ and hence, by compactness and nestedness, also intersects $K$. Thus $K$ is essential. Now let $V$ be a connected component of $\mathbb{A}_c\setminus K$ and choose $z\in V$. For some $\varepsilon>0$, we have $z\notin C_\varepsilon$. The component of $\mathbb{A}_c\setminus C_\varepsilon$ containing $z$ lies in $V$ and contains a boundary circle. Hence $V$ contains that circle, and the essentiality of $K$ excludes the other one.
\end{proof}

\subsection{Rotation theory on the disk}
\label{sec:disk-rotation}

Let $f$ be a $C^1$ area-preserving diffeomorphism of the closed unit disk $D$ with no topological horseshoe. Fix an identity isotopy $I=(f_t)_{t\in[0,1]}$ of $f$, continuous in the \(C^1\) topology on \(\mathrm{Diff}^1(D)\).  Suppose that  $p\in\operatorname{int}D$  is fixed by $I$. We blow up $D$ at $p$ by adjoining the unit circle in $T_pD$ to the punctured disk $D\setminus\{p\}$. This circle is the inner boundary of the resulting closed annulus. Each $f_t$ extends to the annulus by sending a unit vector $v$ on the inner boundary to $Df_t(p)v/\lVert Df_t(p)v\rVert$. The extension of $f$ has no topological horseshoe and preserves the area measure of the punctured disk. By Proposition~\ref{prop:closed-annulus}, the rotation number for the lift determined by $I$ defines a continuous invariant function on the annulus.

On the inner boundary, the path $(Df_t(p))_{t\in[0,1]}$ determines a lift of the orientation-preserving circle map induced by $Df(p)$. Its real rotation number is independent of the initial unit vector, so the annular rotation function is constant on this circle. Collapsing the circle back to $p$ gives a continuous $f$-invariant function $\rho_{I,p}:D\to\mathbb R$ whose value at $p$ is this rotation number. On $\partial D$, its value is the real boundary rotation number determined by $I$. For $z\in D\setminus\{p\}$, we have
\[
 \rho_{I,p}(z)=\lim_{n\to\infty}\frac{W_{I^n}(p,z)}{n},
\]
where $W_{I^n}(p,z)$ is the angular displacement of $z$ about $p$ along $I^n$, with one counterclockwise turn counted as $1$.

An open annulus $V\subset\operatorname{int}D\setminus\{p\}$ is \emph{essential about $p$} if it contains a simple closed curve that separates $p$ from infinity. If such an annulus is $f$-invariant, we use the lift determined by $I$ and orient the angular coordinate by positive winding about $p$. If $V$ contains no periodic point, then all positively recurrent points of $f|_V$ have the same irrational rotation number for the chosen lift, as observed by Le Calvez in the paragraph following Proposition~3.3 of~\cite{LC06-ICM}. The difference between the lifted annular and polar angles descends to a continuous function on $V$. Along any return sequence this difference remains bounded, so the annular rotation number at each positively recurrent point $z$ equals $\rho_{I,p}(z)$. Such points are dense in $V$ by Poincar\'e recurrence, and the following lemma follows from the continuity of $\rho_{I,p}$.

\begin{lemma}
\label{lem:periodic-free-annulus}
If $V\subset\operatorname{int}D\setminus\{p\}$ is an $f$-invariant open annulus that is essential about $p$ and contains no periodic point of $f$, then $\rho_{I,p}$ is an irrational constant on $V$.
\end{lemma}

We now construct invariant annuli near a connected component of an irrational rotation level. Fix an irrational number $\alpha\in\rho_{I,p}(D)$ and let $K$ be a connected component of $\rho_{I,p}^{-1}(\alpha)$. For each $\varepsilon>0$, let $C_\varepsilon$ be the connected component of $\{|\rho_{I,p}-\alpha|\leq\varepsilon\}$ containing $K$. Both $K$ and $C_\varepsilon$ are compact.

The blow-down map is closed and has connected fibers, so the preimage of each compact connected set is connected. The preimages of $K$ and $C_\varepsilon$ are therefore the corresponding connected components for the rotation function on the closed annulus. By Proposition~\ref{prop:rotation-bands}, we have $f(K)=K$, $f(C_\varepsilon)=C_\varepsilon$, and
\[
 K\subset\operatorname{int}_D C_\varepsilon \subset C_\varepsilon\subset\operatorname{int}_D C_{2\varepsilon}, \qquad \bigcap_{\varepsilon>0}C_\varepsilon=K, \quad\text{and}\quad \partial_D C_\varepsilon\subset\{|\rho_{I,p}-\alpha|=\varepsilon\}.
\]

Projecting the connected components of the complements in Proposition~\ref{prop:rotation-bands} under blow-down shows that each connected component of $D\setminus K$ or $D\setminus C_\varepsilon$ contains exactly one of the two boundary images, $\{p\}$ and $\partial D$. If $p\notin K$, then $\mathbb R^2\setminus K$ has exactly two connected components, one containing $p$ and the other containing $\mathbb R^2\setminus D$. If $p\in K$, every connected component of $D\setminus K$ contains $\partial D$, so $K$ is a full planar continuum. The same alternatives hold for $C_\varepsilon$ according to whether $p\notin C_\varepsilon$ or $p\in C_\varepsilon$. Since $\rho_{I,p}$ is constant on $\partial D$, any $K$ intersecting $\partial D$ contains the whole circle. If $p\in K$ and $K\cap\partial D\ne\varnothing$, then $K=D$.

For each $\varepsilon>0$, let $O_\varepsilon$ be the connected component of $\operatorname{int}_D C_\varepsilon$ containing $K$, and let
\[
 V_\varepsilon=(O_\varepsilon\cap\operatorname{int}D)\setminus\{p\}.
\]

\begin{proposition}
\label{prop:disk-rotation-bands}
For all sufficiently small $\varepsilon>0$, $V_\varepsilon$ is an $f$-invariant open annulus essential about $p$, with
\[
 K\cap(\operatorname{int}D\setminus\{p\})\subset V_\varepsilon, \qquad K\subset\overline{V_\varepsilon}\subset C_\varepsilon.
\]
If $p\notin K$, then $p\notin\overline{V_\varepsilon}$. If $p\in K$, then $V_\varepsilon\cup\{p\}$ is an $f$-invariant open disk.
\end{proposition}

\begin{proof}
Since $f$ preserves both $K$ and $C_\varepsilon$, it preserves $O_\varepsilon$. As $f$ fixes $p$, it also preserves $V_\varepsilon$. Since $K\subset O_\varepsilon$, we immediately obtain
\[
 K\cap(\operatorname{int}D\setminus\{p\})\subset V_\varepsilon.
\]
If $K$ intersects $\partial D$, then $\partial D\subset K\subset O_\varepsilon$, so compactness of $\partial D$ ensures that $V_\varepsilon$ contains an interior collar of $\partial D$. If $p\in K$, then $O_\varepsilon$ contains an open disk about $p$, and $V_\varepsilon$ contains the corresponding punctured disk. Since $O_\varepsilon$ is open in $D$, removing $p$ and $\partial D$ leaves its closure unchanged. Since $C_\varepsilon$ is closed and contains $V_\varepsilon$, we obtain
\[
 K\subset O_\varepsilon\subset\overline{V_\varepsilon}\subset C_\varepsilon.
\]
Any two points of $V_\varepsilon$ can be joined by a path in $O_\varepsilon$, which can be pushed off $\partial D$ and made to avoid $p$ while keeping its endpoints fixed. Thus $V_\varepsilon$ is connected.

We show that $D\setminus V_\varepsilon$ has exactly two connected components, one containing $p$ and the other containing $\partial D$. Each connected component $B$ of $D\setminus V_\varepsilon$ intersects $\partial_D V_\varepsilon \subset\{p\}\cup\partial D\cup\partial_D C_\varepsilon$. If $B$ intersects $\partial_D C_\varepsilon$, it intersects the closure of a connected component of $D\setminus C_\varepsilon$. This closure is connected and lies in $D\setminus V_\varepsilon$, so $B$ contains it and hence contains $p$ or $\partial D$. Thus every connected component contains $p$ or $\partial D$. It remains to show that $p$ and $\partial D$ lie in distinct connected components. If $p\in K$, the punctured disk about $p$ in $V_\varepsilon$ makes $\{p\}$ a connected component of $D\setminus V_\varepsilon$. If $p\notin K$ and $K$ is disjoint from $\partial D$, then $K\subset V_\varepsilon$ separates $p$ from $\partial D$. If $K$ intersects $\partial D$, a circle sufficiently close to $\partial D$ in the interior collar separates them. This proves the claim.

If $p\in K$, then $V_\varepsilon\cup\{p\}$ is simply connected and hence is an open disk by the Riemann mapping theorem. The disk is $f$-invariant since $f(p)=p$, and removing $p$ gives an open annulus essential about $p$.

If $p\notin K$, then $V_\varepsilon$ is a doubly connected plane domain with $p$ and infinity in different connected components of its complement, hence an open annulus essential about $p$. Since the sets $C_\varepsilon$ are nested with intersection $K$, we have $p\notin C_\varepsilon$ and therefore $p\notin\overline{V_\varepsilon}$ for all sufficiently small $\varepsilon$.
\end{proof}

\subsection{Birkhoff recurrence classes}
\label{sec:birkhoff-classes}
We classify the Birkhoff recurrence classes on the sphere obtained by collapsing the boundary circle. Throughout this subsection, we fix $f\in\operatorname{Diff}^1_\omega(D)$ with no topological horseshoe and use the notation $a$ and $a_m$ from Section~\ref{sec:action-winding}. Collapsing $\partial D$ gives the quotient map $\pi$ and the sphere homeomorphism $\bar{f}$ induced by $f$, with
\[
 \pi:D\longrightarrow S^2:=D/\partial D,\qquad \infty_\partial=\pi(\partial D),\qquad \bar{f}\circ\pi=\pi\circ f.
\]
The map $\bar{f}$ preserves the area measure $\pi_*\omega$. It has no topological horseshoe. We identify $\operatorname{int}D$ with $S^2\setminus\{\infty_\partial\}$, but evaluate the action on $D$.

Since $\pi$ sends each Birkhoff cycle for $f$ to one for $\bar{f}$, each Birkhoff recurrence class $\mathcal B$ of $f$ determines a unique Birkhoff recurrence class $\mathcal B_{S^2}$ of $\bar{f}$ satisfying
\begin{equation}
 \pi(\mathcal B)\subset\mathcal B_{S^2}=\mathcal B_{\bar{f}}(\pi(z)) \qquad\text{for every }z\in\mathcal B.
 \label{eq:class-functoriality}
\end{equation}

On the disk, recall that
\[
 \mathcal M_f(\mathcal B)=\{\mu\in\mathcal M(f):\operatorname{supp}\mu\subset\mathcal B\}.
\]
This condition involves only set inclusion. Neither closedness nor measurability is required of $\mathcal B$. For every Borel probability $\mu$ on the compact disk,
\begin{equation}
 \operatorname{supp}(\pi_*\mu)=\pi(\operatorname{supp}\mu).
 \label{eq:quotient-support}
\end{equation}
It follows that $\operatorname{supp}(\pi_*\mu)\subset\mathcal B_{S^2}$ for every $\mu\in\mathcal M_f(\mathcal B)$.

Let $\bar z\in S^2$ be a recurrent nonperiodic point of $\bar{f}$. For any two distinct periodic points $p,p'$ of $\bar{f}$, choose $m\geq1$ such that $\bar{f}^m(p)=p$ and $\bar{f}^m(p')=p'$. The rotation number of $\bar z$ under the restriction of $\bar{f}^m$ to the annulus $S^2\setminus\{p,p'\}$ determines a class in $\mathbb R/\mathbb Z$, which we denote by $\operatorname{rot}_{\bar{f}^m;p,p'}(\bar z)$. The positive generator
is represented by the positively oriented boundary of a small disk
about $p$. We follow Le Calvez and Tal's definition of rotation type in Section~7.2 of~\cite{LCT19}.

\begin{definition}
The point $\bar z$ is of \emph{rational type} if every such rotation number belongs to $\mathbb Q/\mathbb Z$, and of \emph{irrational type} otherwise.
\end{definition}

We now classify the Birkhoff recurrence classes of the disk map by examining the corresponding classes on the sphere. We first consider whether every recurrent point of the sphere class is periodic. If the class contains recurrent nonperiodic points, we then consider whether at least one of them is of rational type. The following proposition is the main result of this subsection. It describes the dynamics on the disk in each of the three cases and will be used in Section~\ref{sec:class-mean-action} to compare mean actions.

\begin{proposition}
\label{prop:disk-class-reduction}
Let $\mathcal B$ be a Birkhoff recurrence class of $f$, and let $\mathcal B_{S^2}$ be the corresponding class on the sphere. Exactly one of the following three cases occurs.
\begin{enumerate}
\item \emph{Periodic case.} Every recurrent point of $\mathcal B_{S^2}$ is periodic. Then each ergodic measure in $\mathcal M_f(\mathcal B)$ is either the uniform probability measure on a periodic orbit in $\operatorname{int}D$ or a measure supported on $\partial D$.
\item \emph{Rational-type case.} The class $\mathcal B_{S^2}$ contains a recurrent nonperiodic point of rational type. Then there are nested open disks $D_n\subset\operatorname{int}D$ and positive integers $q_n\to\infty$ with $q_n\mid q_{n+1}$. For each $n$, the map $f^{q_n}$ preserves $D_n$, and $D_n$ contains a point $p_n$ of least period $q_n$. The disks $D_n,f(D_n),\ldots,f^{q_n-1}(D_n)$ are pairwise disjoint, and $\bigcup_{j=0}^{q_n-1}f^j(D_n)$ contains $\mathcal B$.
\item \emph{Irrational-type case.} The class $\mathcal B_{S^2}$ contains recurrent nonperiodic points, and every such point is of irrational type. For some $m\geq1$, there is an identity isotopy $J$ of $f^m$ in the class of $I^m$ such that $a_J=a_m$ and some interior point $p$ is fixed by $J$. For some irrational $\alpha$, there is an $f^m$-invariant connected component $K$ of $\rho_{J,p}^{-1}(\alpha)$ such that
\[
 \mathcal B\subset\bigcup_{j=0}^{m-1}f^j(K).
\]
For every $\mu\in\mathcal M_f(\mathcal B)$, there is a measure $\nu\in\mathcal M(f^m)$ supported on this same $K$ such that
\[
 \mu=\frac1m\sum_{j=0}^{m-1}(f^j)_*\nu,\qquad \int_D a\,\mathrm{d}\mu=\frac1m\int_K a_J\,\mathrm{d}\nu.
\]
\end{enumerate}
\end{proposition}

In the remainder of this subsection, we first prove the periodic case. We then establish Lemmas~\ref{lem:lc-periodic-towers}--\ref{lem:disk-rational-type} and use them to prove the rational-type case. Finally, the irrational-type case follows as a corollary of Lemma~\ref{lem:irrational-class-reduction}.

\begin{proof}[Proof of the periodic case]
Let $\mu\in\mathcal M_f(\mathcal B)$ be ergodic. Choose a recurrent point $z\in\operatorname{supp}\mu$ whose forward orbit is dense in $\operatorname{supp}\mu$. Such points have full $\mu$-measure by ergodicity and Poincar\'e recurrence. If $z\in\partial D$, its orbit and hence $\operatorname{supp}\mu$ lie in $\partial D$. If $z\in\operatorname{int}D$, then $\pi(z)$ is a recurrent point of $\mathcal B_{S^2}$ and is therefore periodic. Since $\pi$ is injective on $\operatorname{int}D$, $z$ is also periodic. Its orbit is then $\operatorname{supp}\mu$, and $f$-invariance gives equal mass to each point of the orbit.
\end{proof}

For the two remaining cases, we use the following properties of Birkhoff recurrence classes in Propositions~7 and 8 of~\cite{LCT19}.
\begin{enumerate}
\item[(1)] A Birkhoff recurrence class contains the orbit closure of each of its points.
\item[(2)] For every integer $m\geq1$, there is a positive divisor $m'$ of $m$ such that
\[
 \mathcal B_{\bar{f}}(\bar z) =\bigcup_{j=0}^{m'-1}\bar{f}^{\,j}\left(\mathcal B_{\bar{f}^m}(\bar z)\right),
\]
where the $m'$ classes in the union are pairwise disjoint.
\item[(3)] If $\mathcal B_{\bar{f}}(\bar z)$ contains a fixed point of $\bar{f}$, then $m'=1$ and $\mathcal B_{\bar{f}}(\bar z)=\mathcal B_{\bar{f}^m}(\bar z)$.
\end{enumerate}
In particular, if $\bar z$ and $\bar z'$ belong to the same $\bar{f}$-class, some iterate of $\bar z'$ belongs to $\mathcal B_{\bar{f}^m}(\bar z)$.

A recurrent point $\bar z$ of $\bar{f}$ remains recurrent under every positive iterate. If $\bar z$ is not periodic, it has the same rotation type for $\bar{f}$ and $\bar{f}^m$ for every $m\geq1$. Indeed, $\bar{f}$ and $\bar{f}^m$ have the same periodic points, and for each pair we may test the rationality of the rotation number of $\bar z$ in $\mathbb R/\mathbb Z$ using a common iterate that fixes both points. Every point on the orbit of $\bar z$ has the same rotation type as $\bar z$, since conjugation by $\bar{f}^j$ carries $(p,p')$ to $(\bar{f}^j(p),\bar{f}^j(p'))$ and preserves the angular orientation.

For the rational-type case, we will use the following result of Le Calvez and Tal~\cite[Proposition~66 and Lemma~67]{LCT19}.

\begin{lemma}
\label{lem:lc-periodic-towers}
Let $\bar{f}$ be an orientation-preserving homeomorphism of $S^2$ without a topological horseshoe, and let $\bar z$ be a recurrent nonperiodic point of rational type. There are nested open disks $\bar D_n\subset S^2$ containing $\bar z$ and positive integers $q_n\to\infty$, with $q_n\mid q_{n+1}$, such that $\bar{f}^{q_n}(\bar D_n)=\bar D_n$. For each $n$, the disks $\bar{f}^j(\bar D_n)$, $0\le j<q_n$, are pairwise disjoint and satisfy
\[
 \omega_{\bar{f}}(\bar z)\subset\bigcup_{j=0}^{q_n-1}\bar{f}^{\,j}(\bar D_n).
\]
Moreover, for each $q_n\geq2$, the points $\bar z$ and $\bar{f}(\bar z)$ belong to distinct Birkhoff recurrence classes of $\bar{f}^{q_n}$.
\end{lemma}

We will show that, for each $n$, the union of the iterates of $\bar D_n$ contains the entire Birkhoff recurrence class of $\bar z$. We first show that this class contains no periodic point.

\begin{lemma}
\label{lem:rational-no-periodic}
If $\bar z$ is a recurrent nonperiodic point of rational type for an orientation-preserving sphere homeomorphism $\bar{f}$ without a topological horseshoe, then $\mathcal{B}_{\bar{f}}(\bar z)\cap\operatorname{Per}(\bar{f})=\varnothing$.
\end{lemma}

\begin{proof}
Suppose that $\mathcal B_{\bar{f}}(\bar z)$ contains a point of period $m$, and let $g=\bar{f}^m$. By the cyclic decomposition above, some point on this periodic orbit belongs to $\mathcal B_g(\bar z)$. Since it is fixed by $g$, property~(3) gives $\mathcal B_g(\bar z)=\mathcal B_{g^q}(\bar z)$ for every $q\geq1$. Thus $\bar z$ and $g(\bar z)$ lie in the same $g^q$-class for every $q\geq1$. Since $g$ has no topological horseshoe and $\bar z$ is still recurrent, nonperiodic and of rational type for $g$, Lemma~\ref{lem:lc-periodic-towers} gives an integer $q\geq2$ for which $\bar z$ and $g(\bar z)$ lie in distinct $g^q$-classes. We get a contradiction.
\end{proof}

To apply Lemma~\ref{lem:rational-no-periodic} to the return map on a periodic disk, we must check that $\bar z$ remains of rational type when the disk is compactified by adding a fixed point.

\begin{lemma}
\label{lem:disk-rational-type}
Let $\bar{f}:S^2\to S^2$ be an orientation-preserving homeomorphism without a topological horseshoe, and let $U$ be an invariant open topological disk. Let $\widehat{f}$ be the extension of $\bar{f}|_U$ to the one-point compactification $U\cup\{\infty_U\}$ that fixes $\infty_U$. If $\bar z\in U$ is recurrent, nonperiodic and of rational type for $\bar{f}$, then it has the same properties for $\widehat{f}$.
\end{lemma}

\begin{proof}
The compactified disk is the sphere obtained by collapsing $S^2\setminus U$ to $\infty_U$. Adding this fixed point preserves the absence of topological horseshoes. Since $\widehat{f}$ agrees with $\bar{f}$ on $U$, the point $\bar z$ remains recurrent and nonperiodic.

Let $p\in U$ be periodic, and choose $m\geq1$ such that $\bar{f}^m(p)=p$. The set $S^2\setminus U$ is a compact connected set that is invariant under $\bar{f}^m$ and does not separate the plane $S^2\setminus\{p\}$. By the Cartwright--Littlewood fixed point theorem~\cite[Theorem~A]{CL51}, it contains a fixed point of $\bar{f}^m$. Removing this point and $p$ from $S^2$ gives an annulus containing $U\setminus\{p\}$. A positive loop around $p$ represents the same generator in both annuli. With compatible lifts, the angular displacements in the two annuli differ by a bounded amount whenever the orbit of $\bar z$ returns to a fixed compact neighborhood of $\bar z$ in $U\setminus\{p\}$. Dividing by the return times and passing to the limit, we see that $\operatorname{rot}_{\widehat{f}^m;p,\infty_U}(\bar z)$ agrees modulo integers with the relative rotation number of $\bar z$ for the two fixed points on the original sphere. This number is rational by hypothesis.

Finally, if $p,p'\in U$ are distinct periodic points, choose $m\geq1$ such that $\bar{f}^m$ fixes both. Then
\begin{equation}\label{eq:relative-rotation-identity}
 \operatorname{rot}_{\widehat{f}^m;p,p'}(\bar z) =\operatorname{rot}_{\widehat{f}^m;p,\infty_U}(\bar z) -\operatorname{rot}_{\widehat{f}^m;p',\infty_U}(\bar z) \quad\text{in }\mathbb R/\mathbb Z,
\end{equation}
which follows from Proposition~5 of~\cite{LCT19}. Both terms on the right are rational. This completes the proof.
\end{proof}

We now use Lemmas~\ref{lem:lc-periodic-towers}--\ref{lem:disk-rational-type} to prove the rational-type case of Proposition~\ref{prop:disk-class-reduction}.

\begin{proof}[Proof of the rational-type case of Proposition~\ref{prop:disk-class-reduction}]
Choose a recurrent nonperiodic point $\bar z\in\mathcal B_{S^2}$ of rational type, and let $\bar D_n$ and $q_n$ be the disks and periods given by Lemma~\ref{lem:lc-periodic-towers}. After discarding finitely many terms, we may assume that $q_n\geq2$. Since $\bar f$ cyclically permutes the $q_n$ pairwise disjoint disks $\bar D_n,\bar f(\bar D_n),\ldots,\bar f^{q_n-1}(\bar D_n)$, none contains the fixed point $\infty_\partial$. Let $D_n=\pi^{-1}(\bar D_n)\subset\operatorname{int}D$.

To see that $\bigcup_{j=0}^{q_n-1}f^j(D_n)$ covers the whole class $\mathcal B$, fix $n$ and collapse $S^2\setminus\bar D_n$ to a point $\infty_n$. Let $\widehat f_n$ be the homeomorphism induced by $\bar f^{q_n}$ on the resulting sphere. We use $\bar z$ also for its image in that sphere, identifying $\bar D_n$ with its image under the collapse. By Lemma~\ref{lem:disk-rational-type}, applied to $\bar f^{q_n}$ on the invariant disk $\bar D_n$, $\bar z$ is of rational type for $\widehat f_n$. Lemma~\ref{lem:rational-no-periodic} therefore excludes $\infty_n$ from $\mathcal B_{\widehat f_n}(\bar z)$. If $\mathcal B_{\bar f^{q_n}}(\bar z)$ intersected $S^2\setminus\bar D_n$, projecting a Birkhoff cycle through $\bar z$ and a point of that intersection would place $\infty_n$ in $\mathcal B_{\widehat f_n}(\bar z)$. Thus $\mathcal B_{\bar f^{q_n}}(\bar z)\subset\bar D_n$. By the cyclic decomposition,
\[
 \mathcal B_{S^2}=\bigcup_{j=0}^{q_n-1}\bar f^{\,j}\mathcal B_{\bar f^{q_n}}(\bar z)\subset \bigcup_{j=0}^{q_n-1}\bar f^{\,j}(\bar D_n).
\]
Since all the disks lie in $\operatorname{int}D$, taking preimages gives
\[
 \pi^{-1}(\mathcal B_{S^2}) \subset U_n:=\bigcup_{j=0}^{q_n-1}f^j(D_n).
\]
In particular, $\mathcal B\subset U_n$ for every $n$.

Finally, $f^{q_n}|_{D_n}$ preserves the finite positive area of $D_n$, so $D_n$ contains a recurrent point for the return map. Brouwer's plane translation theorem then gives a fixed point $p_n$ of this map. Since $f^j(D_n)$ is disjoint from $D_n$ for $0<j<q_n$, the least period of $p_n$ under $f$ is $q_n$. These disks and periodic points depend only on the choices made for the class.
\end{proof}

\medskip

We now turn to the irrational-type case. Let $\bar z$ be a recurrent nonperiodic point of irrational type for $\bar f$. Denote its Birkhoff recurrence class by $\mathcal B_{S^2}$, and let $z\in\operatorname{int}D$ be its unique preimage under $\pi$. In the third case of Proposition~\ref{prop:disk-class-reduction}, $\mathcal B_{S^2}$ contains such a point. Since $\mathcal B\subset\pi^{-1}(\mathcal B_{S^2})$ and $\operatorname{supp}(\pi_*\mu)\subset\mathcal B_{S^2}$ for every $\mu\in\mathcal M_f(\mathcal B)$, the following lemma gives both conclusions of that case with the same $K$ for all these measures.

\begin{lemma}
\label{lem:irrational-class-reduction}
There exist an integer $m\geq1$, an interior fixed point $p$ of $f^m$, and an identity isotopy $J$ of $f^m$ such that $p$ is fixed by $J$ and $J$ is homotopic to $I^m$ relative to the endpoints. Moreover, $a_J=a_m$, and the following hold.
\begin{enumerate}
\item The rotation number $\alpha=\rho_{J,p}(z)$ is irrational. Let $K$ be the connected component of $\rho_{J,p}^{-1}(\alpha)$ containing $z$. Then $K$ is compact and $f^m$-invariant, and
\begin{equation}\label{eq:irrational-class-support}
 \pi^{-1}(\mathcal B_{S^2})\subset\bigcup_{j=0}^{m-1}f^j(K).
\end{equation}
\item For every $\mu\in\mathcal M(f)$ with $\operatorname{supp}(\pi_*\mu)\subset\mathcal B_{S^2}$, there is a measure $\nu\in\mathcal M(f^m)$ supported on $K$ such that
\begin{equation}\label{eq:irrational-class-measure-reduction}
 \mu=\frac1m\sum_{j=0}^{m-1}(f^j)_*\nu, \qquad \int_D a\,\mathrm{d}\mu=\frac1m\int_K a_J\,\mathrm{d}\nu.
\end{equation}
\end{enumerate}
\end{lemma}

\begin{proof}
Choose $m\geq1$ and two fixed points of $\bar f^{\,m}$ relative to which the rotation number of $\bar z$ in $\mathbb R/\mathbb Z$ is irrational. If neither fixed point is $\infty_\partial$, we apply the same
three-point identity as in~\eqref{eq:relative-rotation-identity}
to $\bar f^{\,m}$ with $\infty_\partial$ as the third fixed point.
At least one of the two terms in the resulting difference is
irrational. We may therefore take the fixed points to be $\pi(p)$ and $\infty_\partial$, where $p$ is an interior fixed point of $f^m$.

By Lemma~\ref{lem:isotopy-fixing}, there is an identity isotopy $J$ of $f^m$, homotopic to $I^m$ relative to the endpoints, such that $p$ is fixed by $J$. Thus $a_J=a_m$. The quotient map $\pi$ identifies $\operatorname{int}D\setminus\{p\}$ with the annulus $S^2\setminus\{\pi(p),\infty_\partial\}$, with positive winding about $p$ as the angular orientation. Under this identification, $\alpha=\rho_{J,p}(z)$ is the rotation number of $\bar z$ for the lift determined by $J$. Its image in $\mathbb R/\mathbb Z$ is the irrational rotation number chosen above, so $\alpha$ is irrational. Let $K$ be the connected component of $\rho_{J,p}^{-1}(\alpha)$ containing $z$. It is compact, and Proposition~\ref{prop:rotation-bands} applied on the blown-up annulus gives $f^m(K)=K$ after blowing down, as in the discussion preceding Proposition~\ref{prop:disk-rotation-bands}.

Since $\rho_{J,p}$ is constant on $\partial D$, it descends to a continuous $\bar f^{\,m}$-invariant function $\bar\rho$ on $S^2$. Let $\bar K$ be the connected component of $\bar\rho^{-1}(\alpha)$ containing $\bar z$. Then $\pi(K)\subset\bar K$. Since $\pi$ is closed with connected fibers, $\pi^{-1}(\bar K)$ is a connected subset of $\rho_{J,p}^{-1}(\alpha)$ containing $z$. Hence $\pi^{-1}(\bar K)=K$ and $\bar K=\pi(K)$ is $\bar f^{\,m}$-invariant.

We first show that $\mathcal B_{\bar f^{\,m}}(\bar z)\subset\bar K$. For $\varepsilon>0$, let $O_\varepsilon$ be the connected component of $\{|\bar\rho-\alpha|<\varepsilon\}$ containing $\bar K$. It is open and is invariant under $\bar f^{\,m}$ because $\bar K$ is invariant. The nested compact connected sets $\overline{O_\varepsilon}$ have connected intersection. This intersection contains $\bar K$ and lies in $\bar\rho^{-1}(\alpha)$, so it equals $\bar K$. A Birkhoff connection for $\bar f^{\,m}$ starting in $\bar K$ must end in every $\overline{O_\varepsilon}$, since no iterate of $O_\varepsilon$ intersects $S^2\setminus\overline{O_\varepsilon}$. Thus it ends in $\bar K$. Applying this to each connection in a Birkhoff cycle containing $\bar z$ gives $\mathcal B_{\bar f^{\,m}}(\bar z)\subset\bar K$.

By the cyclic decomposition recalled above,
\[
 \mathcal B_{S^2} =\bigcup_{j=0}^{m-1}\bar f^{\,j}\bigl(\mathcal B_{\bar f^{\,m}}(\bar z)\bigr) \subset\bigcup_{j=0}^{m-1}\bar f^{\,j}(\bar K).
\]
Taking preimages under $\pi$ proves \eqref{eq:irrational-class-support}.

For $0\leq j<m$, let $p_j=f^j(p)$ and $K_j=f^j(K)$. We will prove that $\rho_{J,p}$ is constant on $K_j$. For the conjugate isotopy $f^jJf^{-j}$, the rotation function about $p_j$ is $\rho_j=\rho_{J,p}\circ f^{-j}$, and $K_j$ is a connected component of $\rho_j^{-1}(\alpha)$. Proposition~\ref{prop:disk-rotation-bands} applied to $K_j$ gives an $f^m$-invariant open annulus $V_\varepsilon$ essential about $p_j$, with $K_j\subset\overline{V_\varepsilon}$ and $|\rho_j-\alpha|\leq\varepsilon$ on $V_\varepsilon$. For small $\varepsilon$, this annulus also avoids $p$, since if $p\ne p_j$, the fixed point $p$ has integer rotation number about $p_j$. Every closed curve in $V_\varepsilon$ winds equally about $p$ and $p_j$ if $p$ lies in the bounded complementary component, and has zero winding about $p$ otherwise. To compare rotation numbers, take an identity isotopy of $f^m|_{V_\varepsilon}$ in the annulus, which exists since $f^m$ preserves orientation and both ends. At returns of a recurrent point, close its trajectory by a short arc in $V_\varepsilon$. For either puncture, the angular displacements along the annular and disk isotopies differ by a constant integer, by continuity on $V_\varepsilon$. Dividing the winding numbers of the closed curves by the return times and passing to the limit gives $\rho_{J,p}=\rho_j$ in $\mathbb R/\mathbb Z$ in the first case and $\rho_{J,p}=0$ in $\mathbb R/\mathbb Z$ in the second. Area preservation gives density of recurrent points in $V_\varepsilon$, so the same comparison holds on $K_j$ by continuity. Since $\rho_j=\alpha$ on $K_j$, the image of $\rho_{J,p}$ in $\mathbb R/\mathbb Z$ is constant there. Connectedness of $K_j$ then gives constancy in $\mathbb R$.

If $K_j$ intersects $K$, this constant is $\alpha$. Thus $K_j$ is a connected subset of $\rho_{J,p}^{-1}(\alpha)$ intersecting its connected component $K$, so $K_j\subset K$. Iterating this inclusion gives $K\supset f^j(K)\supset\cdots\supset f^{mj}(K)=K$, hence $K_j=K$. If $K_i$ intersects $K_j$ for $i<j$, applying $f^{-i}$ gives an intersection of $K$ and $K_{j-i}$, so $K=K_{j-i}$ and $K_i=K_j$. Thus any two of the sets $K_0,\ldots,K_{m-1}$ are equal or disjoint.

Now fix $\mu$ as in the second assertion, and let $\ell$ be the least positive integer such that $f^\ell(K)=K$. Then $\ell\mid m$, and $K,f(K),\ldots,f^{\ell-1}(K)$ are pairwise disjoint. Their union contains $\operatorname{supp}\mu$ by \eqref{eq:quotient-support} and \eqref{eq:irrational-class-support}. Since $f$ permutes these sets cyclically and preserves $\mu$, each has $\mu$-measure $1/\ell$. Let $\nu=\ell\,\mu|_K$. This is an $f^\ell$-invariant probability measure on $K$, hence also $f^m$-invariant. Since $(f^j)_*(\mu|_K)=\mu|_{f^j(K)}$, we obtain
\[
 \frac1m\sum_{j=0}^{m-1}(f^j)_*\nu =\frac1\ell\sum_{j=0}^{\ell-1}(f^j)_*\nu=\mu.
\]
Integrating $a$ and using $a_J=a_m=\sum_{j=0}^{m-1}a\circ f^j$ gives the mean-action identity in \eqref{eq:irrational-class-measure-reduction}.
\end{proof}

\section{Mean action on Birkhoff recurrence classes}
\label{sec:class-mean-action}

Our main goal in this section is to prove Proposition~\ref{prop:class-rigidity}. Throughout this section, we assume that $f\in\operatorname{Diff}^1_\omega(D)$ has no topological horseshoe and use the notation $a=a_I$ and $a_m=a_{I^m}$ from Section~\ref{sec:action-winding}. The proposition asserts that every Birkhoff recurrence class of $f$ supports an $f$-invariant Borel probability measure and that any two such measures supported on the same class have the same mean action.

Fix a Birkhoff recurrence class $\mathcal B$ and choose $z\in\mathcal B$. By compactness, the empirical measures of $z$ have a weakly convergent subsequence. Lemma~\ref{lem:empirical-support} shows that its limit is $f$-invariant and has support contained in $\mathcal B$. Thus $\mathcal M_f(\mathcal B)$ is nonempty. To prove equality of the mean actions, we consider the periodic, rational-type, and irrational-type cases of Proposition~\ref{prop:disk-class-reduction}.

In each case we pass to an iterate of $f$. For $m\geq1$, we have
\begin{equation}
 a_m=a_{I^m}=\sum_{j=0}^{m-1}a\circ f^j=mA_{I,m}, \qquad a_m\circ f-a_m=a\circ f^m-a.
 \label{eq:iterate-action}
\end{equation}
For every $f^m$-invariant probability $\nu$, the action--winding identity of Proposition~\ref{prop:action-winding} gives
\begin{equation}
 \int_D a_m\,\mathrm{d}\nu =\int_{D\times D}W_{I^m}(z,z')\,\mathrm{d}\nu(z)\,\mathrm{d}\omega(z').
 \label{eq:class-action-winding}
\end{equation}
The diagonal has zero product measure because $\omega$ has no atoms. Applying \eqref{eq:class-action-winding} to two $f^m$-invariant probabilities $\mu,\mu'$ and subtracting gives
\[
 \int_D a_m\,\mathrm{d}\mu-\int_D a_m\,\mathrm{d}\mu' =\int_{D\times D}W_{I^m}(z,z')\, \mathrm{d}(\mu-\mu')(z)\,\mathrm{d}\omega(z').
\]
Thus it suffices to compare the winding integrals. By Section~\ref{sec:action-winding}, the winding over one iterate is bounded, and summing over $m$ iterates gives
\begin{equation}
 M=\sup_{z\ne z'}|W_I(z,z')|<\infty, \qquad |W_{I^m}(z,z')|\leq mM.
 \label{eq:class-winding-bound}
\end{equation}

We now use the classification in Proposition~\ref{prop:disk-class-reduction} to compare mean actions on $\mathcal B$.

\subsection{Periodic case}

In this subsection, we suppose that every recurrent point of $\mathcal B_{S^2}$ is periodic, as in the periodic case of Proposition~\ref{prop:disk-class-reduction}. It follows that every ergodic measure in $\mathcal M_f(\mathcal B)$ is either the uniform probability measure on an interior periodic orbit or a probability measure supported on $\partial D$. On $\partial D$, the averages of $a_m$ under $f^m$ converge to $m\beta$ by the boundary normalization. Hence every $f^m$-invariant probability measure supported on $\partial D$ integrates $a_m$ to $m\beta$.

By ergodic decomposition, it suffices to compare the mean actions of the interior periodic orbits in $\mathcal B$ and, when $\mathcal B$ intersects the boundary, show that their common value is $\beta$. For every Birkhoff recurrence class of $f$, we have the following comparison of mean actions, which implies Proposition~\ref{prop:class-rigidity} in the periodic case.

\begin{proposition}
\label{prop:periodic-class-action}
Let $p,p'$ be interior periodic points in the same Birkhoff recurrence class $\mathcal B$ of $f$. For any positive integers $q,q'$ such that $f^q(p)=p$ and $f^{q'}(p')=p'$, we have
\[
 \frac{a_q(p)}{q}=\frac{a_{q'}(p')}{q'}.
\]
If $\mathcal B$ intersects $\partial D$, every interior periodic orbit in $\mathcal B$ has mean action $\beta$, the common mean action of all $f$-invariant probability measures supported on $\partial D$.
\end{proposition}

Before proving Proposition~\ref{prop:periodic-class-action}, we give two lemmas. Both lemmas concern a pair of fixed points in the same Birkhoff recurrence class of $\bar f^{\,m}$. In Lemma~\ref{lem:fixed-pair-action}, the pair consists of the images of two interior periodic points. In Lemma~\ref{lem:fixed-boundary-action}, it consists of the image of an interior periodic point and the collapsed boundary point $\infty_\partial$. We then combine these lemmas with the action--winding identity~\eqref{eq:class-action-winding} to complete the proof.

Both proofs use the following consequence of Proposition~41 of Le Calvez and Tal~\cite{LCT19}. Suppose that $h$ is an orientation- and area-preserving homeomorphism of $S^2$ with no topological horseshoe, and that two distinct fixed points of $h$ belong to the same Birkhoff recurrence class. Removing these points gives an open annulus $A$. For any fixed lift of $h|_A$, the rotation number has the same value at every point of $A$ where it is well defined.

\begin{lemma}
\label{lem:fixed-pair-action}
Let $p,p'\in\operatorname{int}D$ be periodic points of $f$ with respective periods $q,q'$, and fix a positive common multiple $m$ of these periods. Suppose that $\pi(p)$ and $\pi(p')$ belong to the same Birkhoff recurrence class of $\bar f^{\,m}$. Then, for $\omega$-almost every $z\in D$,
\[
 \lim_{n\to\infty}\frac{W_{I^{mn}}(p,z)-W_{I^{mn}}(p',z)}{n}=0.
\]
In particular, $\int_D W_{I^m}(p,z)\,\mathrm{d}\omega(z) =\int_D W_{I^m}(p',z)\,\mathrm{d}\omega(z)$.
\end{lemma}

\begin{proof}
If $p=p'$, the conclusions are immediate. Suppose $p\ne p'$ and write $I^m=(g_t)_{0\le t\le1}$. In this proof, $\arg$ denotes the argument in turns, with values in $\mathbb R/\mathbb Z$. For $z\in D\setminus\{p,p'\}$, let $\theta_z(t)=\arg\frac{g_t(z)-g_t(p)}{g_t(z)-g_t(p')}$ be the relative angle. By the definition of winding, any continuous lift $\widetilde\theta_z:[0,1]\to\mathbb R$ of $\theta_z$ satisfies
\[
 \widetilde\theta_z(1)-\widetilde\theta_z(0) =W_{I^m}(p,z)-W_{I^m}(p',z).
\]
We denote this difference by $d(z)$.

We add a bounded correction to make the relative angle vanish on
$\partial D$, so that it descends to the quotient sphere.
Define the corrected relative angle by
\[
\Theta_z(t) =\arg\!\left[ \frac{g_t(z)-g_t(p)}{g_t(z)-g_t(p')} \cdot \frac{1-\overline{g_t(p)}\,g_t(z)} {1-\overline{g_t(p')}\,g_t(z)} \right] =\theta_z(t)+b_z(t) \quad\text{in }\mathbb R/\mathbb Z,
\]
where
\[
 b_z(t)=\arg\left(1-\overline{g_t(p)}\,g_t(z)\right) -\arg\left(1-\overline{g_t(p')}\,g_t(z)\right).
\]
Both complex numbers lie in the open right half-plane, so we choose their arguments in $(-1/4,1/4)$ turns. Their difference gives a continuous real lift $b_z(t)\in(-1/2,1/2)$. For $z\in\partial D$, we have $\Theta_z(t)=0$ for all $t$. Let $B(z)=b_z(0)\in(-1/2,1/2)$ for every $z\in D$. Since $g_1=f^m$ fixes $p$ and $p'$, we have $b_z(1)=B(f^m(z))$. Thus the total change in $\Theta_z(t)$ from time $0$ to time $1$ is
\[
 d(z)+B(f^m(z))-B(z).
\]

Collapse the boundary of $D$ to the point $\infty_\partial$, denote the quotient map by $\pi:D\to S^2$, and let $A=S^2\setminus\{\pi(p),\pi(p')\}$. Since $\Theta_z(t)=0$ on $\partial D$ for every $t$, the map $(z,t)\mapsto\Theta_z(t)$ descends to a continuous map $\bar{\Theta}:A\times[0,1]\to\mathbb R/\mathbb Z$ satisfying $\bar{\Theta}(\pi(z),t)=\Theta_z(t)$ and $\bar{\Theta}(\infty_\partial,t)=0$. At time one, $f^m$ fixes $p$ and $p'$, so $g_A=\bar f^{\,m}|_A$ is a homeomorphism of $A$ and $\bar{\Theta}(\cdot,1)=\bar{\Theta}(\cdot,0)\circ g_A$.

Let $\widetilde A$ be the universal cover of $A$. Choose a lift $\widetilde{\infty_\partial}$ of $\infty_\partial$, and let $\widetilde g_A$ be the lift of $g_A$ that fixes $\widetilde{\infty_\partial}$. Let $\widetilde{\Theta}:\widetilde A\times[0,1]\to\mathbb R$ be the lift of $\bar{\Theta}$ that vanishes at $\widetilde{\infty_\partial}$ for every $t\in[0,1]$. Since $\widetilde{\Theta}(\cdot,1)$ and $\widetilde{\Theta}(\cdot,0)\circ\widetilde g_A$ lift the same map and agree at $\widetilde{\infty_\partial}$, they agree everywhere. For any lift $\widetilde z$ of $\pi(z)$, summing the angle changes along the first $n$ iterates of $f^m$ gives
\begin{equation}\label{eq:corrected-angle-winding}
 \widetilde{\Theta}\bigl(\widetilde g_A^{\,n}(\widetilde z),0\bigr) -\widetilde{\Theta}(\widetilde z,0) =W_{I^{mn}}(p,z)-W_{I^{mn}}(p',z)+B(f^{mn}(z))-B(z).
\end{equation}

The function $\widetilde{\Theta}(\cdot,0)$ is a real lift of the corrected relative angle $\bar{\Theta}(\cdot,0)$, given by
\[
 \bar{\Theta}(\pi(z),0)=\theta_z(0)+B(z) =\arg\frac{z-p}{z-p'}+B(z)\quad\text{in }\mathbb R/\mathbb Z.
\]
On a small positively oriented circle around $p$, the relative angle makes one positive turn and $B$ is single-valued. Thus $\bar{\Theta}(\cdot,0)$ has degree one, and its real lift differs from the lifted angular coordinate for positive winding about $\pi(p)$ by a continuous function on $A$. Along returns to any fixed compact subset of $A$, the two angular displacements therefore differ by a bounded amount.

We now prove the asserted limit for $\omega$-almost every $z$. Since $f^m$ fixes $p$ and $p'$, additivity of winding gives
\[
 \frac{W_{I^{mn}}(p,z)-W_{I^{mn}}(p',z)}{n} =\frac{1}{n}\sum_{k=0}^{n-1}d\bigl(f^{mk}(z)\bigr).
\]
By~\eqref{eq:class-winding-bound}, $|d|\leq 2mM$. Thus, for $\omega$-almost every $z\in\operatorname{int}D\setminus\{p,p'\}$, Poincar\'e recurrence and Birkhoff's ergodic theorem imply that $z$ is recurrent under $f^m$ and that this average converges. Fix such a point $z$. Since $B$ is bounded, \eqref{eq:corrected-angle-winding} shows that the corrected angular displacement divided by $n$ converges to the same limit. By the comparison along returns, this limit equals the annular rotation number $\rho_{\widetilde g_A}(\pi(z))$. The two ends $\pi(p)$ and $\pi(p')$ belong to the same Birkhoff recurrence class of $\bar f^{\,m}$, so the annulus result stated before the lemma gives
\[
 \rho_{\widetilde g_A}(\pi(z))=\rho_{\widetilde g_A}(\infty_\partial)=0,
\]
where the last equality follows because $\widetilde g_A$ fixes $\widetilde{\infty_\partial}$. This proves the almost-everywhere limit.

Finally, since $f^m$ preserves $\omega$, each Birkhoff average of $d$ has integral $\int_D d(z)\,\mathrm{d}\omega(z)$. These averages are bounded by $2mM$ and converge to zero almost everywhere. Dominated convergence gives $\int_D d(z)\,\mathrm{d}\omega(z)=0$, which proves the equality of the two winding integrals.
\end{proof}

For the comparison with a boundary measure, we use the same annulus theorem with $\infty_\partial$ as one of the two ends.

\begin{lemma}
\label{lem:fixed-boundary-action}
Suppose that $f^m(p)=p$ for some $p\in\operatorname{int}D$ and $m\geq 1$, and that $\pi(p)$ and $\infty_\partial$ belong to the same Birkhoff recurrence class of $\bar f^{\,m}$. Then there is an identity isotopy $J$ of $f^m$ such that $p$ is fixed by $J$ and $J$ agrees with $I^m$ on $\partial D$ at every time. The rotation number satisfies
\[
 \rho_{J,p}(z)=m\beta \qquad\text{for every }z\in D.
\]
\end{lemma}

\begin{proof}
By Lemma~\ref{lem:isotopy-fixing}, we can choose $J$ so that $p$ is fixed by $J$ and its boundary restriction agrees with that of $I^m$. By Section~\ref{sec:disk-rotation}, $\rho_{J,p}$ is continuous on $D$, and its value on $\partial D$ is the boundary rotation number of $I^m$, namely $m\beta$.

The quotient map $\pi$ identifies $\operatorname{int}D\setminus\{p\}$ with the open annulus $S^2\setminus\{\pi(p),\infty_\partial\}$. For the lift determined by $J$, the annular rotation number of each recurrent point $z$ is $\rho_{J,p}(z)$, with positive winding about $p$. Since the two ends belong to the same Birkhoff recurrence class of $\bar f^{\,m}$ and $\bar f^{\,m}$ has no topological horseshoe, these rotation numbers all agree by the same annulus result. Area preservation makes the recurrent points of the punctured disk dense in $D$. Thus $\rho_{J,p}$ is constant on $D$, and its boundary value gives $\rho_{J,p}\equiv m\beta$.
\end{proof}

We now combine Lemmas~\ref{lem:fixed-pair-action} and \ref{lem:fixed-boundary-action} with the action--winding identity \eqref{eq:class-action-winding} to compare mean actions within a Birkhoff recurrence class.

\begin{proof}[Proof of Proposition~\ref{prop:periodic-class-action}]
Let $m$ be a common multiple of $q$ and $q'$. By \eqref{eq:class-functoriality}, $\pi(p)$ and $\pi(p')$ belong to the same $\bar f$-class. By the cyclic decomposition in Section~\ref{sec:birkhoff-classes}, there exists an integer $j$ with $0\le j<m$ such that $\pi(p)$ and $\pi(f^j(p'))$ belong to the same $\bar f^{\,m}$-class. Both $p$ and $f^j(p')$ are fixed by $f^m$. Applying \eqref{eq:class-action-winding} to their point masses and using Lemma~\ref{lem:fixed-pair-action}, we obtain $a_m(p)=a_m(f^j(p'))$. Since the average of $a$ over a full period is independent of the starting point on the orbit, we have
\[
 \frac{a_q(p)}{q}=\frac{a_m(p)}{m} =\frac{a_m(f^j(p'))}{m}=\frac{a_{q'}(p')}{q'}.
\]

Suppose now that $\mathcal B$ intersects $\partial D$. The $\bar f$-class of $\pi(p)$ contains the fixed point $\infty_\partial$ and hence remains a single class under $\bar f^{\,q}$ by the same cyclic decomposition. Lemma~\ref{lem:fixed-boundary-action} gives an identity isotopy $J$ of $f^q$ such that $p$ is fixed by $J$, $J$ agrees with $I^q$ on the boundary, and $\rho_{J,p}\equiv q\beta$. The boundary agreement gives $a_J=a_q$. Since $f^q$ preserves area, the integral of $W_J(p,\cdot)$ equals the integral of each of its time averages. These averages are uniformly bounded and converge to $\rho_{J,p}$ away from $p$. The action--winding identity and dominated convergence therefore give
\[
 a_q(p)=\int_D W_J(p,z)\,\mathrm{d}\omega(z) =\int_D\rho_{J,p}(z)\,\mathrm{d}\omega(z)=q\beta,
\]
and hence $a_q(p)/q=\beta$.
\end{proof}

\subsection{Rational-type case}

To treat the rational-type case as in Proposition~\ref{prop:disk-class-reduction}, we first compare the mean action of an invariant measure carried by a cycle of disks with that of a periodic orbit in the same cycle.

\begin{proposition}
\label{prop:rational-type-action}
Let $U\subset\operatorname{int}D$ be an open topological disk and $q\geq 1$ an integer. Suppose that $f^q(U)=U$ and that the disks $U,f(U),\ldots,f^{q-1}(U)$ are pairwise disjoint. If $p\in U$ is fixed by $f^q$, then every $f$-invariant Borel probability measure $\mu$ giving full mass to the union of these disks satisfies
\begin{equation}
 \left|\int_D a\,\mathrm{d}\mu-\frac{a_q(p)}{q}\right| \leq 2M\omega(U)\leq\frac{2M}{q},
 \label{eq:periodic-disk-action-bound}
\end{equation}
where $M$ is the winding bound in \eqref{eq:class-winding-bound}.
\end{proposition}

The key to obtaining the factor $\omega(U)$ in \eqref{eq:periodic-disk-action-bound} is the following lemma, which shows that the winding integral over $D\setminus U$ is independent of the choice of invariant probability measure giving full mass to $U$.

\begin{lemma}
\label{lem:exterior-winding}
Let $J=(g_t)_{0\le t\le1}$ be an identity isotopy of $g\in\operatorname{Diff}^1_\omega(D)$. Suppose that $g$ preserves an open topological disk $U\subset\operatorname{int}D$ and fixes a point $p\in U$. For every $g$-invariant probability measure $\mu$ with $\mu(U)=1$, we have
\begin{equation}\label{eq:exterior-winding-contribution}
 \int_U\int_{D\setminus U}W_J(z,z')\,\mathrm{d}\omega(z')\,\mathrm{d}\mu(z) =\int_{D\setminus U}W_J(p,z')\,\mathrm{d}\omega(z').
\end{equation}
\end{lemma}

\begin{proof}
Fix $z'\in D\setminus U$. For $z\in U$ and $t\in[0,1]$, let
\[
 \theta(z,t)=\frac{g_t(z)-g_t(z')}{|g_t(z)-g_t(z')|}\in\{w\in\mathbb C:|w|=1\}.
\]
Under the identification $\vartheta\mapsto e^{2\pi i\vartheta}$ of $\mathbb R/\mathbb Z$ with the unit circle, $\theta(z,t)/\theta(p,t)$ represents the oriented angle from $g_t(p)-g_t(z')$ to $g_t(z)-g_t(z')$. Since $U\times[0,1]$ is simply connected, this relative angle has a continuous real lift $\eta_{z'}(z,t)$ in turns, normalized by $\eta_{z'}(p,t)=0$ for every $t$. The definition of winding now gives
\[
 W_J(z,z')-W_J(p,z')=\eta_{z'}(z,1)-\eta_{z'}(z,0).
\]

Denote the initial value $\eta_{z'}(z,0)$ by $\eta(z,z')$. This function is continuous in both variables. Since $g(p)=p$ and $g(U)=U$, the functions $z\mapsto \eta_{z'}(z,1)$ and $z\mapsto \eta(g(z),g(z'))$ lift the same relative direction on $U$ and both vanish at $p$, so they agree on $U$. It follows that
\begin{equation}\label{eq:exterior-winding-coboundary}
 W_J(z,z')-W_J(p,z')=\eta(g(z),g(z'))-\eta(z,z').
\end{equation}

The measure $\mu\otimes\omega|_{D\setminus U}$ is finite and invariant under $g\times g$. Since $W_J$ is bounded off the diagonal, the difference on the right is bounded and has integral zero by Lemma~\ref{lem:coboundary}. Since $\mu(U)=1$, integrating the left-hand side gives \eqref{eq:exterior-winding-contribution}.
\end{proof}

We now apply Lemma~\ref{lem:exterior-winding} with $g=f^q$ and $J=I^q$ to reduce the proof of Proposition~\ref{prop:rational-type-action} to estimating the winding integral over $U\times U$.

\begin{proof}[Proof of Proposition~\ref{prop:rational-type-action}]
The $q$ disks have equal $\mu$-measure and their union has full $\mu$-measure. Thus $\mu(U)=1/q$, and $\mu_0=q\,\mu|_U$ is an $f^q$-invariant probability measure. Since the measures $(f^j)_*\mu_0$, $0\leq j<q$, average to $\mu$, \eqref{eq:iterate-action} gives
\[
 q\int_D a\,\mathrm{d}\mu =\sum_{j=0}^{q-1}\int_U a\circ f^j\,\mathrm{d}\mu_0 =\int_U a_q\,\mathrm{d}\mu_0.
\]
It therefore suffices to compare $\int_U a_q\,\mathrm{d}\mu_0$ with $a_q(p)$.

Apply the action--winding identity~\eqref{eq:class-action-winding} to $\mu_0$ and $\delta_p$ with the isotopy $I^q$. By Lemma~\ref{lem:exterior-winding}, the contributions from $D\setminus U$ cancel, leaving
\[
 \int_U a_q\,\mathrm{d}\mu_0-a_q(p) =\int_U\int_U \bigl(W_{I^q}(z,z')-W_{I^q}(p,z')\bigr) \,\mathrm{d}\omega(z')\,\mathrm{d}\mu_0(z).
\]
Since area has no atoms, the pairs on which either winding is undefined have product measure zero. Each winding has absolute value at most $qM$ by \eqref{eq:class-winding-bound}, so the absolute value of the integral is at most $2qM\omega(U)$. Dividing by $q$ gives the first inequality in \eqref{eq:periodic-disk-action-bound}. The second follows from $q\omega(U)\leq 1$, since the $q$ disks are disjoint and have equal area.
\end{proof}

Suppose now that $\mathcal B_{S^2}$ contains a recurrent nonperiodic point of rational type. By Proposition~\ref{prop:disk-class-reduction}, there are periodic open disks $D_n\subset\operatorname{int}D$ whose periods $q_n$ tend to infinity. Each $D_n$ contains a point $p_n$ of least period $q_n$. The disks $f^j(D_n)$, $0\leq j<q_n$, are pairwise disjoint, and their union $U_n=\bigcup_{j=0}^{q_n-1}f^j(D_n)$ contains $\mathcal B$. If $\mu,\mu'\in\mathcal M_f(\mathcal B)$, then $\mu(U_n)=\mu'(U_n)=1$ for every $n$. Applying Proposition~\ref{prop:rational-type-action} to both measures and comparing their mean actions with the same periodic mean $a_{q_n}(p_n)/q_n$, we obtain
\[
 \left|\int_D a\,\mathrm{d}\mu-\int_D a\,\mathrm{d}\mu'\right| \leq\frac{4M}{q_n}\longrightarrow 0.
\]
This proves the rational-type case of Proposition~\ref{prop:class-rigidity}.

\subsection{Irrational-type case}
\label{sec:irrational-type}

To treat the irrational-type case as in Proposition~\ref{prop:disk-class-reduction}, we first show that all invariant probability measures supported on the same connected component of an irrational rotation level have the same mean action.

\begin{proposition}
\label{prop:irrational-level-rigidity}
Suppose that $g\in\operatorname{Diff}^1_\omega(D)$ has no topological horseshoe. Let $J$ be an identity isotopy of $g$, and assume that $p\in\operatorname{int}D$ is fixed by $J$. For each irrational $\alpha$ and each connected component $K$ of $\rho_{J,p}^{-1}(\alpha)$, there is a constant $c_K$ such that
\[
 \int_D a_J\,\mathrm{d}\mu=c_K
\]
for every $g$-invariant probability measure $\mu$ supported on $K$. In particular, if $p\in K$, then $c_K=a_J(p)$.
\end{proposition}

Here $\rho_J$ denotes the rotation function $\rho_{J,p}$ of $g$ about $p$ determined by the isotopy $J$, as in Section~\ref{sec:disk-rotation}. For sufficiently small $\varepsilon>0$, let $V=V_\varepsilon$ be the invariant open annulus from Proposition~\ref{prop:disk-rotation-bands}, and let $\nu_\varepsilon=\omega|_V/\omega(V)$. By Proposition~\ref{prop:action-winding}, the mean action of an invariant probability measure $\mu$ supported on $K$ is
\[
 \int_D a_J\,\mathrm{d}\mu =\int_K\int_D W_J(z,z')\,\mathrm{d}\omega(z')\,\mathrm{d}\mu(z).
\]
We split the integral in $z'$ over $V$ and its complement. Lemma~\ref{lem:band-splitting} computes the contributions from the complement. To estimate the contribution from $V$, we use a uniform estimate for the mean winding, which we state and prove in Section~\ref{sec:uniform-estimate} (Proposition~\ref{prop:local-linking}).

We denote the mean winding and the bound on pairwise winding by
\[
 \mathcal W_J(\mu,\nu)=\int W_J(z,z')\,\mathrm{d}\mu(z)\,\mathrm{d}\nu(z'), \qquad M_J=\sup_{z\ne z'}|W_J(z,z')|.
\]
The integral is over distinct pairs in $D\times D$ and can be restricted to
$K\times V$ when $\mu(K)=\nu(V)=1$.
The bound $M_J$ is finite. The diagonal has zero product measure in the integrals below since area has no atoms.

\begin{lemma}
\label{lem:band-splitting}
Suppose that $\mu$ is a $g$-invariant probability measure supported on $K$.
\begin{enumerate}
\item\label{item:band-excludes-p} Suppose $p\notin K$. Denote by $C_-$ the bounded connected component of $\mathbb R^2\setminus V$ and set $C_+=D\setminus(C_-\cup V)$. Then
\begin{equation}\label{eq:band-splitting}
 \int_D a_J\,\mathrm{d}\mu =\alpha\omega(C_-)+\omega(V)\mathcal W_J(\mu,\nu_\varepsilon) +\int_{C_+} W_J(p,z')\,\mathrm{d}\omega(z').
\end{equation}

\item\label{item:band-contains-p} Suppose $p\in K$, $K\ne\{p\}$ and $\mu(\{p\})=0$. Then
\begin{equation}\label{eq:filled-band-splitting}
 \int_D a_J\,\mathrm{d}\mu-a_J(p) =\omega(V)\bigl(\mathcal W_J(\mu,\nu_\varepsilon) -\mathcal W_J(\delta_p,\nu_\varepsilon)\bigr).
\end{equation}
Moreover, $\bigl|\mathcal W_J(\delta_p,\nu_\varepsilon)-\alpha\bigr| \leq\varepsilon$.
\end{enumerate}
\end{lemma}

\begin{proof}
Suppose first that $p\notin K$. By Section~\ref{sec:disk-rotation}, the connected component $U$ of $\mathbb R^2\setminus K$ containing $p$ is a $g$-invariant open topological disk. The inner complementary component $C_-$ of $V$ is also $g$-invariant and lies in $U$, so it is disjoint from $K$.

To compute the contribution from $C_-$, we apply \eqref{eq:exterior-winding-coboundary} to $(z',z)\in C_-\times K$ and obtain
\[
 W_J(z',z)-W_J(p,z)=\eta(g(z'),g(z))-\eta(z',z),
\]
where $\eta$ is continuous on $U\times(D\setminus U)$. On the compact set $C_-\times K$, $\eta$ is bounded, so the two terms on the right have the same integral with respect to the invariant measure $\omega|_{C_-}\times\mu$. The time averages of $W_J(p,z)$ on $K$ converge to $\rho_J(z)=\alpha$ and are bounded by $M_J$. Invariance of $\mu$ and bounded convergence therefore give $\int_K W_J(p,z)\,\mathrm{d}\mu(z)=\alpha$. Since $W_J(z,z')=W_J(z',z)$, we obtain
\[
 \int_K\int_{C_-}W_J(z,z')\,\mathrm{d}\omega(z')\,\mathrm{d}\mu(z) =\omega(C_-)\int_K W_J(p,z)\,\mathrm{d}\mu(z) =\alpha\omega(C_-).
\]

For the outer contribution, fill $V$ with $C_-$ to obtain the invariant open disk $\widehat V=C_-\cup V$. Its complement in $D$ is $C_+$. If $K$ is disjoint from $\partial D$, then $K\subset V$, so we may apply Lemma~\ref{lem:exterior-winding} with $U=\widehat V$. If $K$ intersects $\partial D$, then $V$ contains an interior collar of $\partial D$ by Proposition~\ref{prop:disk-rotation-bands}, so $C_+=\partial D$ has zero area. In either case,
\[
 \int_K\int_{C_+}W_J(z,z')\,\mathrm{d}\omega(z')\,\mathrm{d}\mu(z) =\int_{C_+}W_J(p,z')\,\mathrm{d}\omega(z').
\]

Since $\nu_\varepsilon=\omega|_V/\omega(V)$, the contribution from $V$ is
\[
 \int_K\int_V W_J(z,z')\,\mathrm{d}\omega(z')\,\mathrm{d}\mu(z) =\omega(V)\mathcal W_J(\mu,\nu_\varepsilon).
\]
Adding the three contributions in the action--winding identity proves \eqref{eq:band-splitting}.

Now suppose that $p\in K$, $K\ne\{p\}$ and $\mu(\{p\})=0$. By Proposition~\ref{prop:disk-rotation-bands}, $W=V\cup\{p\}$ is an invariant open disk. If $K$ is disjoint from $\partial D$, then $K\subset W$, so we can apply Lemma~\ref{lem:exterior-winding} with $U=W$. Otherwise, $K=D$ by Section~\ref{sec:disk-rotation}, so $D\setminus W=\partial D$ has zero area. In either case,
\[
 \int_K\int_{D\setminus W} W_J(z,z')\,\mathrm{d}\omega(z')\,\mathrm{d}\mu(z) =\int_{D\setminus W} W_J(p,z')\,\mathrm{d}\omega(z').
\]
Subtracting the action--winding identities for $\mu$ and $\delta_p$ therefore gives
\[
 \int_D a_J\,\mathrm{d}\mu-a_J(p) =\int_K\int_W \bigl(W_J(z,z')-W_J(p,z')\bigr)\,\mathrm{d}\omega(z')\,\mathrm{d}\mu(z).
\]
Since $W\setminus V=\{p\}$ has zero area and $\omega|_V=\omega(V)\nu_\varepsilon$, we obtain \eqref{eq:filled-band-splitting}.

Finally, on $V$ the time averages of $W_J(p,z')$ converge to $\rho_J(z')$ and are bounded by $M_J$. Invariance of $\nu_\varepsilon$ and bounded convergence give $\mathcal W_J(\delta_p,\nu_\varepsilon) =\int_V\rho_J\,\mathrm{d}\nu_\varepsilon$. Since $|\rho_J-\alpha|\leq\varepsilon$ on $V$, this mean differs from $\alpha$ by at most $\varepsilon$.
\end{proof}

It now remains to compare the contributions from $V_\varepsilon$ to the mean actions on $K$. To complete the proof of Proposition~\ref{prop:irrational-level-rigidity}, we approximate $\alpha$ from above by rational numbers and choose $\varepsilon$ for each approximation such that the error term in the mean winding estimate of Proposition~\ref{prop:local-linking} tends to zero.

\begin{proof}[Proof of Proposition~\ref{prop:irrational-level-rigidity}]
If $K=\{p\}$, the assertion follows from $g(p)=p$. Otherwise, take continued-fraction convergents $r/q$ to $\alpha$ from above, and let
\[
 \delta=r-q\alpha,\qquad \varepsilon=\frac{\delta}{8q}.
\]
As $q\to\infty$, $\delta$ is positive and tends to zero, so \eqref{eq:local-band-gap} holds for all sufficiently large $q$. By Proposition~\ref{prop:disk-rotation-bands}, $K\subset\overline V$ and $|\rho_J-\alpha|\leq\varepsilon$ on $\overline V$. If $p\notin K$, $p\notin\overline V$ for sufficiently small $\varepsilon$. If $p\in K$, $V\cup\{p\}$ is an invariant open disk. Thus Proposition~\ref{prop:local-linking} applies in both cases and gives
\begin{equation}\label{eq:irrational-band-linking}
 |\mathcal W_J(\mu,\nu_\varepsilon)-\alpha|\leq C(\delta+q\varepsilon)
\end{equation}
for every invariant probability measure $\mu$ on $K$ with $\mu(\{p\})=0$. The same constant $C$ works for all these annuli and measures.

If $p\notin K$, fix two invariant probability measures $\mu,\mu'$ on $K$. The two complementary terms in \eqref{eq:band-splitting} are the same for both measures. Subtracting and applying \eqref{eq:irrational-band-linking} gives
\[
 \begin{aligned}
 \left|\int_D a_J\,\mathrm{d}\mu-\int_D a_J\,\mathrm{d}\mu'\right| &=\omega(V)\left|\mathcal W_J(\mu,\nu_\varepsilon) -\mathcal W_J(\mu',\nu_\varepsilon)\right|\\
 &\leq 2C\omega(V)(\delta+q\varepsilon).
 \end{aligned}
\]
Since $\omega(V)\leq1$ and $q\varepsilon=\delta/8$, the right-hand side tends to zero. Thus the two mean actions agree.

If $p\in K$, compare $\mu$ with $\delta_p$. For $\mu(\{p\})=0$, part~\textup{(\ref{item:band-contains-p})} of Lemma~\ref{lem:band-splitting} and \eqref{eq:irrational-band-linking} give
\[
 \left|\int_D a_J\,\mathrm{d}\mu-a_J(p)\right| \leq\omega(V)\bigl(C(\delta+q\varepsilon)+\varepsilon\bigr) \longrightarrow 0.
\]
Thus $\mu$ has mean action $a_J(p)$. The same holds for $\delta_p$ itself. Any other invariant probability measure with positive mass at $p$ is a convex combination of $\delta_p$ and an invariant probability measure giving zero mass to $p$. It therefore has the same mean action.
\end{proof}

Finally, suppose that $\mathcal B$ is in the irrational-type case of Proposition~\ref{prop:disk-class-reduction}. That proposition gives an iterate $g=f^m$, an identity isotopy $J$ of $g$ with $a_J=a_m$, a point $p$ fixed by $J$, and a connected component $K$ of an irrational rotation level, all independent of the measure. For every $\mu\in\mathcal M_f(\mathcal B)$, there is a $g$-invariant probability measure $\nu$ supported on $K$ such that
\[
 \mu=\frac1m\sum_{j=0}^{m-1}(f^j)_*\nu.
\]
By \eqref{eq:iterate-action} and Proposition~\ref{prop:irrational-level-rigidity},
\[
 \int_D a\,\mathrm{d}\mu=\frac1m\int_K a_J\,\mathrm{d}\nu=\frac{c_K}{m}.
\]
Thus the mean action is the same for every measure in $\mathcal M_f(\mathcal B)$ in the irrational-type case as well. This completes the proof of Proposition~\ref{prop:class-rigidity}.

\section{A uniform estimate for mean winding}
\label{sec:uniform-estimate}

In this section, we prove Proposition~\ref{prop:local-linking}, which gives a uniform estimate for mean winding. This estimate controls the contribution of an invariant annulus to the mean action in the proofs of Proposition~\ref{prop:irrational-level-rigidity} and Lemma~\ref{lem:rotation-action-strictness}. In both applications, the annulus varies as we approximate the irrational rotation number $\alpha$ by rational numbers $r/q$ from above. The key point is that the constant in the estimate is independent of both the annulus and the choice of $r/q$.

Recall from Section~\ref{sec:irrational-type} that
\[
 \mathcal W_J(\mu,\nu)=\int W_J(z,z')\,\mathrm{d}\mu(z)\,\mathrm{d}\nu(z'), \qquad M_J=\sup_{z\ne z'}|W_J(z,z')|<\infty.
\]

\begin{proposition}\label{prop:local-linking}
Fix $g\in\operatorname{Diff}^1_\omega(D)$, an identity isotopy $J$ of $g$, and a point $p\in\operatorname{int}D$ fixed by $J$. Assume that the real rotation function $\rho_J$ about $p$ is defined on $D\setminus\{p\}$. Let $K\subseteq D$ be a compact $g$-invariant set such that $\rho_J=\alpha$ on $K\setminus\{p\}$ for some irrational number $\alpha$. Then there exists a constant $C>0$, depending only on $g,J,\alpha$, with the following property.

Let $V\subset\operatorname{int}D\setminus\{p\}$ be a $g$-invariant open annulus essential about $p$ whose closure contains $K$. If $p\in\overline V$, assume that $V\cup\{p\}$ is an open topological disk. The closure $\overline V$ may meet $\partial D$. Suppose that, for some $\varepsilon>0$,
\[
 |\rho_J-\alpha|\leq\varepsilon\quad\text{on }\overline V\setminus\{p\}.
\]
Let $\nu=\omega|_V/\omega(V)$ be the normalized area measure on $V$. For integers $q\ge1$ and $r$ satisfying
\begin{equation}\label{eq:local-band-gap}
 \delta=r-q\alpha,\qquad q\varepsilon<\delta<1-q\varepsilon,
\end{equation}
every $g$-invariant probability measure $\mu$ supported on $K$ with $\mu(\{p\})=0$ satisfies
\begin{equation}\label{eq:local-linking-estimate}
 \bigl|\mathcal W_J(\mu,\nu)-\alpha\bigr|\le C(\delta+q\varepsilon).
\end{equation}
\end{proposition}

To prove Proposition~\ref{prop:local-linking}, we proceed in two steps. In Section~\ref{sec:isotopy-foliation}, we use the construction in Appendix~\ref{sec:transverse-isotopy} to obtain an identity isotopy, compare its winding with that of \(J\), and construct a radial foliation. In Section~\ref{sec:abstract-angle}, we obtain the desired estimate by applying Le Calvez's theory of abstract angles to the isotopy and the foliation.

\subsection{Construction of the isotopy and the radial foliation}
\label{sec:isotopy-foliation}

We work under the hypotheses of Proposition~\ref{prop:local-linking} and choose coordinates on the plane with \(p\) as the origin. By Lemma~\ref{lem:anchored-extension}, we extend \(J\) to an area-preserving identity isotopy of the plane whose maps are supported in a common compact set. We still denote the extended isotopy by \(J\) and its time-one map by \(g\).

Choose a compactly supported radial Hamiltonian isotopy \((R_t)_{0\le t\le1}\) such that \(R_t(z)=e^{2\pi it}z\) on a disk centered at the origin and containing \(D\). We construct an identity isotopy \(J_{q,r}\) by following \(q\) copies of \(J\) and then making \(-r\) full turns about the origin using the radial isotopy. Let \(h\) denote the time-one map of \(J_{q,r}\). Since \(R_1\) fixes \(D\) pointwise, we have
\[
 h=R_1^{-r}\circ g^q,\qquad h|_D=g^q|_D.
\]

Subdivide \(J\) and both directions of \(R_t\) into at least two subintervals each. Choose the subdivision points such that, on each subinterval, the derivative of the map from its beginning to its end is within \(1/4\) of \(\mathrm{Id}\) in the uniform norm. Each of these maps preserves area, fixes \(0\), and is the identity outside a common disk \(B_{R_0}\). Number the resulting subintervals of \(J_{q,r}\) from \(0\) to \(n-1\). On subinterval \(i\), write the corresponding map as \(f_{2i+1}\circ f_{2i}\), taking \(f_{2i}\) to be the shear \(\mathsf A(x,y)=(x+y,y)\). This gives the alternating twist decomposition
\[
 h=f_{N-1}\circ\cdots\circ f_0,\qquad N=2n\ge4.
\]
Let \(m_J\) be the number of subintervals for \(J\), and let \(m_R\) be the larger of the two counts for the radial isotopy. The same subdivisions work for all \(q\) and \(r\). Since \(|r-q\alpha|<1\) and \(q\ge1\),
\begin{equation}\label{eq:local-factor-count}
 N\le2(qm_J+|r|m_R)\le C_*q, \qquad C_*=2\bigl(m_J+(|\alpha|+1)m_R\bigr).
\end{equation}
Here \(C_*\) depends only on \(g,J,\alpha\). Although the constants in Appendix~\ref{sec:transverse-isotopy} may depend on \(N\), only the uniform bound on \(N/q\) enters the final estimate.

Apply Appendix~\ref{sec:transverse-isotopy} to this decomposition of \(h\). Theorem~\ref{thm:invariant-plane} gives a plane \(\mathcal P\subset E\) invariant under the gradient flow. In the coordinates \(Q_0\) on \(\mathcal P\), the restricted flow induces a complete \(C^1\) flow \(\bar\varphi^t\) on \(\mathbb R^2\) with generator \(\bar\xi\). Its singular set \(Z=\{\bar\xi=0\}\) contains all common fixed points of the maps \(f_{2i+1}\circ f_{2i}\), including the origin and every point outside \(B_{R_0}\).

Proposition~\ref{prop:transverse-isotopy} gives a second identity isotopy \(\mathcal I=(h_t)_{0\le t\le1}\) of \(h\), continuous in the \(C^1\) topology, with fixed point set \(Z\). On the \(i\)-th of the \(N\) subintervals, each trajectory in the chart \(\Psi_i=Q_i\circ Q_0^{-1}\) follows a vertical segment from \((x,y)\) to \((x,c_i(x,y))\), where \(c_i(x,\cdot)\) is strictly increasing. Along every nonconstant segment, the second coordinate varies strictly monotonically in time, and the trajectory crosses the leaves oriented by \(-\bar\xi\) from left to right.

We first compare the winding along \(\mathcal I\) with the winding along \(J\).

\begin{proposition}\label{prop:winding-comparison}
For any two distinct points \(z,z'\in D\), the isotopy \(\mathcal I\) of \(h\) satisfies
\[
 W_{\mathcal I}(z,z') =\sum_{i=0}^{q-1}W_J(g^i(z),g^i(z'))-r .
\]
\end{proposition}

\begin{proof}
For \(R_0\) sufficiently large, the restrictions of \(\mathcal I\) and \(J_{q,r}\) to \(\overline{B_{R_0}}\) are identity isotopies of \(h|_{\overline{B_{R_0}}}\) in the group of homeomorphisms of this disk fixing its boundary pointwise. By the Alexander trick, this group is contractible, so the two paths are homotopic relative to their endpoints. By homotopy invariance of winding and the construction of \(J_{q,r}\), for any distinct \(z,z'\in D\) we have
\[
 W_{\mathcal I}(z,z') = W_{J_{q,r}}(z,z') = \sum_{i=0}^{q-1} W_J\bigl(g^i(z),g^i(z')\bigr)-r . \qedhere
\]
\end{proof}

In particular, \(\lvert W_{\mathcal I}(z,z')\rvert\le qM_J+|r|\) for distinct \(z,z'\in D\), including pairs with \(z=0\).

Although \(h(V)=V\), the isotopy trajectory from \(z\in V\) to \(h(z)\) may leave \(V\) at intermediate times. Since \(K\) may also intersect \(\partial V\), we seek an annulus containing the entire trajectory of every point in \(\overline V\setminus Z\). The following proposition shows that the union of the leaves intersecting \(V\) is such an annulus. Here a path is positively transverse if it crosses the oriented leaves locally from left to right.

\begin{proposition}\label{prop:track-product}
Let \(\mathcal F\) be an oriented foliation of the plane with singular set \(Z\) and \((h_t)_{0\le t\le1}\) an identity isotopy in \(\operatorname{Homeo}(\mathbb R^2)\) such that each \(h_t\) fixes \(Z\) pointwise. Suppose that the time-one map \(h=h_1\) is area preserving and preserves a bounded open annulus \(V\subset\mathbb R^2\setminus Z\) whose bounded complementary component \(K_-\) intersects \(Z\).

For each \(z\in\overline V\setminus Z\), suppose that the trajectory \(t\mapsto h_t(z)\) is nonconstant and, after collapsing its constant segments, positively transverse to \(\mathcal F\). Then the following hold.
\begin{enumerate}
\item The union \(\Omega\) of the leaves intersecting \(V\) is an open annulus, and \(\bigcup_{0\le t\le1}h_t(\overline V\setminus Z)\subset\Omega\).
\item The annulus \(\Omega\) contains a simple closed curve \(\Sigma\) transverse to \(\mathcal F\) and enclosing precisely the singularities in \(K_-\). There exists a homeomorphism \(\Sigma\times\mathbb R\to\Omega\) that, for each \(z\in\Sigma\), sends \((z,0)\) to \(z\) and maps \(\{z\}\times\mathbb R\) onto the leaf containing \(z\).
\end{enumerate}
\end{proposition}

\begin{proof}
Let \(\widetilde M\) be the universal cover of the connected component \(M\) of \(\mathbb R^2\setminus Z\) containing \(V\), with projection \(\pi:\widetilde M\to M\). Denote the lifted foliation by \(\widetilde{\mathcal F}\). Let \((\widetilde h_t)_{0\le t\le1}\) be the lift of \((h_t)_{0\le t\le1}\) to \(\widetilde M\) starting at the identity, and set \(\widetilde h=\widetilde h_1\). Let \(\widetilde V\) be a connected component of \(\pi^{-1}(V)\).

We first show that \(\widetilde h(\widetilde V)=\widetilde V\). Since \(h(V)=V\), it suffices to show that these two connected components of \(\pi^{-1}(V)\) intersect. Choose an essential simple closed curve \(c\subset V\) and an arc \(\gamma\) crossing \(c\) just once, at \(z_0\), with interior in \(M\) and endpoints in \(Z\cup\{\infty\}\) on opposite sides of \(c\). Choose an isotopy \((c_s)_{0\le s\le1}\) in \(V\) from \(c_0=c\) to \(c_1=h(c)\), and lift it to a family of lines \(\widetilde c_s\subset\widetilde V\). Lift the interior of \(\gamma\) so that it crosses \(\widetilde c_0\) at a lift \(\widetilde z_0\) of \(z_0\). The curves \(c_s\) lie in a common compact subset of \(M\), and each \(h_t\) fixes the endpoints of \(\gamma\) on the one-point compactification of the plane. Thus we can choose two points of \(\gamma\), one near each endpoint, whose images under \(h_t\) avoid every \(c_s\) for all \(t\in[0,1]\). Their lifted trajectories stay on opposite sides of \(\widetilde c_0\). As \(s\) varies, no \(\widetilde c_s\) meets either final point, so \(\widetilde c_1\) still separates them. Hence the final lifted arc intersects \(\widetilde c_1\). Since \(h(\gamma)\) intersects \(h(c)\) only at \(h(z_0)\), the lifted intersection is \(\widetilde h(\widetilde z_0)\). This point belongs to both \(\widetilde h(\widetilde V)\) and \(\widetilde V\).

Let \(\widetilde\Omega\) be the union of the leaves of \(\widetilde{\mathcal F}\) intersecting \(\widetilde V\). By construction, \(\pi(\widetilde\Omega)=\Omega\). Any lifted leaf disjoint from \(\widetilde V\) is a proper line with \(\widetilde V\) on one side. Since both endpoints of every trajectory from \(\widetilde V\) lie in \(\widetilde V\), positive transversality prevents the trajectory from crossing this line and returning to the same side. Thus \(\widetilde h_t(\widetilde V)\subset\widetilde\Omega\) and hence \(h_t(V)\subset\Omega\) for every \(t\in[0,1]\).

Now take \(z\in\partial V\setminus Z\) and concatenate the isotopy trajectories starting at \(h^{-1}(z)\), \(z\), and \(h(z)\). For each point of the original trajectory, including its endpoints, the extended path crosses the local leaf containing that point. By continuity, the extended trajectory of a sufficiently nearby point of \(V\) crosses the same local leaf. Since \(h(V)=V\), this nearby trajectory lies in \(\Omega\), so the entire leaf belongs to \(\Omega\). Thus \(h_t(\overline V\setminus Z)\subset\Omega\) for every \(t\in[0,1]\).

To establish the product structure of \(\Omega\), we now construct a simple closed transverse curve \(\Sigma\) meeting each leaf of \(\Omega\) exactly once.

For each \(z\in V\), we construct a positively transverse loop based at \(z\) whose lift extends to a periodic transverse line in \(\widetilde\Omega\). Choose a foliation rectangle about \(z\) contained in \(V\). Since \(h\) preserves finite area on \(V\), there are arbitrarily long orbit segments with both endpoints arbitrarily close to \(z\). As in the proof of Le Calvez's Proposition~8.2(i)~\cite{LC05}, we trim the corresponding isotopy trajectory inside the rectangle so that it starts to the right of the local leaf containing \(z\) and ends to its left. We can then close it by a positively transverse arc containing \(z\) (Figure~\ref{fig:closing-trajectory}). Denote by \(T_c\) the deck transformation corresponding to one turn around \(c\) in \(\widetilde V\). Since \(\widetilde h(\widetilde V)=\widetilde V\) and the closing arc lies in the rectangle, the lift of the loop starting at \(\widetilde z\in\widetilde V\) ends at \(T_c^m\widetilde z\) for some integer \(m\). The lift cannot close, since it crosses the leaf containing \(\widetilde z\) in only one direction. Thus \(m\ne0\), and the \(T_c^m\)-translates of the lifted arc form a transverse line in \(\widetilde\Omega\).

We claim that all the transverse lines constructed above cross the same leaves. Suppose two of them cross a common leaf \(\widetilde\ell\). Choose \(k>0\) so that \(T_c^k\) preserves both lines. Both lines then cross \(T_c^k\widetilde\ell\). Consider the segment of each line from \(\widetilde\ell\) to \(T_c^k\widetilde\ell\). The interior of each segment crosses precisely the leaves that separate these two leaves. The \(T_c^{kn}\)-translates of these segments, for \(n\in\mathbb Z\), cover the two lines, so the lines cross the same leaves. For each line, the union of the leaves it crosses is open. Any two of these open sets are therefore equal or disjoint. Since each intersects \(\widetilde V\) and together they cover \(\widetilde V\), the connectedness of \(\widetilde V\) implies that they all coincide. Their common union lies in \(\widetilde\Omega\) and contains every leaf intersecting \(\widetilde V\), so it equals \(\widetilde\Omega\).

\begin{figure}[htbp]
\centering
\setlength{\captionindent}{0pt}
\setlength{\abovecaptionskip}{4pt}
\begin{minipage}[b]{0.5\linewidth}
\centering
\resizebox{!}{4.3cm}{%
\begin{tikzpicture}[line cap=round,line join=round]
\tikzset{
  along/.style={postaction={decorate},decoration={markings,
    mark=at position #1 with {\arrow{Stealth[length=5.3pt,width=4.2pt]}}}},
  upright/.style={postaction={decorate},decoration={markings,
    mark=at position .904 with {\arrow{Stealth[length=4.2pt,width=3.25pt]}}}},
  plaque/.style={draw=black!50,line width=.43pt,upright},
  central plaque/.style={draw=black!85,line width=.61pt,upright},
  retained/.style={draw=black,line width=.88pt},
  new arc/.style={draw=black,line width=1.22pt},
  trimmed/.style={draw=black!76,line width=.76pt,dash pattern=on 2.9pt off 2pt},
  filled point/.style={circle,fill=black,inner sep=0pt,minimum size=4pt},
  open point/.style={filled point,draw=black,fill=white,line width=.65pt,minimum size=4.1pt},
  rectangle chart/.style={draw=black!46,line width=.4pt,fill=black!3}
}
  \begin{scope}[x=1.14cm,y=1.11cm,font=\Large]
    \draw[rectangle chart] (.65,0) rectangle (6.55,3.14);
    \foreach \pos in {1.42,2.50,4.70,5.78}
      \draw[plaque] (\pos,0) -- (\pos,3.14);
    \draw[central plaque] (3.60,0) -- (3.60,3.14);
    \node at (1.025,2.79) {$R$};
    \coordinate (cutstart) at (5.22,2.26);
    \coordinate (cutend) at (1.98,.94);
    \coordinate (z) at (3.60,1.60);
    \draw[retained,along=.73] (cutstart)
      .. controls (5.75,2.28) and (6.09,2.31) .. (6.55,2.46);
    \draw[retained] (6.55,2.46)
      .. controls (6.95,2.59) and (7.11,2.85) .. (7.11,3.17)
      .. controls (7.11,4.07) and (5.56,4.5) .. (3.94,4.5);
    \foreach \pos in {3.46,3.60,3.74} \fill (\pos,4.5) circle (.63pt);
    \draw[retained,along=.27] (3.26,4.5)
      .. controls (1.48,4.5) and (.09,4.02) .. (.09,2.42);
    \draw[retained,along=.705] (.09,2.42)
      .. controls (.09,1.34) and (.52,.94) .. (cutend);
    \draw[trimmed,along=.50] (3.16,2.22)
      .. controls (3.78,2.32) and (4.60,2.24) .. (cutstart);
    \draw[trimmed,along=.56] (cutend)
      .. controls (2.61,.94) and (3.42,.88) .. (4.04,.98);
    \draw[new arc,along=.68] (cutend) -- (z);
    \draw[new arc,along=.40] (z) -- (cutstart);
    \foreach \pt in {cutstart,cutend,z} \node[filled point] at (\pt) {};
    \node[open point] at (3.16,2.22) {};
    \node[open point] at (4.04,.98) {};
    \node at (3.16,2.54) {$z'$};
    \node at (4.14,.58) {$h^n(z')$};
    \node at (3.88,1.43) {$z$};
  \end{scope}%
\end{tikzpicture}}
\caption{Closing the loop at \(z\).}
\label{fig:closing-trajectory}
\end{minipage}%
\hspace{0.04\linewidth}%
\begin{minipage}[b]{0.4\linewidth}
\centering
\resizebox{!}{4.3cm}{%
\begin{tikzpicture}[line cap=round,line join=round]
\tikzset{
  along/.style={postaction={decorate},decoration={markings,
    mark=at position #1 with {\arrow{Stealth[length=5.3pt,width=4.2pt]}}}},
  upright/.style={postaction={decorate},decoration={markings,
    mark=at position .904 with {\arrow{Stealth[length=4.2pt,width=3.25pt]}}}},
  plaque/.style={draw=black!50,line width=.43pt,upright},
  central plaque/.style={draw=black!85,line width=.61pt,upright},
  retained/.style={draw=black,line width=.88pt},
  new arc/.style={draw=black,line width=1.22pt},
  trimmed/.style={draw=black!76,line width=.76pt,dash pattern=on 2.9pt off 2pt},
  filled point/.style={circle,fill=black,inner sep=0pt,minimum size=4pt},
  open point/.style={filled point,draw=black,fill=white,line width=.65pt,minimum size=4.1pt},
  rectangle chart/.style={draw=black!46,line width=.4pt,fill=black!3}
}
  \draw[rectangle chart] (0,0) rectangle (2.03,4.995);
  \foreach \pos in {.59,1.12}
     \draw[plaque] (\pos,0) -- (\pos,4.995);
  \draw[central plaque] (1.65,0) -- (1.65,4.995);
  \node at (.285,4.59) {$R$};
  \draw[retained,along=.49] (-1.43,2.76)
    .. controls (-.79,2.65) and (-.27,2.02) .. (.31,1.57);
  \draw[trimmed,along=.52] (.31,1.57)
    .. controls (.82,1.17) and (1.22,.80) .. (1.65,.80);
  \draw[new arc,along=.45] (.31,1.57) -- (1.65,4.10);
  \node[filled point] at (.31,1.57) {};
  \node[open point] at (1.65,.80) {};
  \node[filled point] at (1.65,4.10) {};
  \node[anchor=west] at (2.045,4.10) {$T_c\widetilde z_0$};
  \node[anchor=west] at (2.045,.80) {$\widetilde z'$};
\end{tikzpicture}}
\caption{Adjusting the endpoint.}
\label{fig:adjusting-endpoint}
\end{minipage}
\end{figure}

We now construct a transverse loop in the free homotopy class of \(c\), up to orientation. Consider the transverse line containing \(\widetilde z_0\) and choose \(T_c\) so that \(m>0\). The line orders the leaves of \(\widetilde\Omega\). Since \(T_c\) preserves this order and \(T_c^m\) moves the leaves forward, the line crosses the leaf containing \(T_c\widetilde z_0\) after it crosses the leaf containing \(\widetilde z_0\). Follow the line from \(\widetilde z_0\) to this intersection. In a thin foliated rectangle along the leaf arc from the intersection to \(T_c\widetilde z_0\), adjust the end of the transverse arc so that it ends at \(T_c\widetilde z_0\) and remains positively transverse (Figure~\ref{fig:adjusting-endpoint}). Its projection is a transverse loop \(\Sigma\) in the required homotopy class. The \(T_c\)-translates of the adjusted arc form a line containing \(\widetilde z_0\) that, like the original line, is invariant under \(T_c^m\). By the preceding paragraph, the two lines cross the same leaves. Hence the union of the leaves intersecting \(\Sigma\) is \(\Omega\).

Now, we show that \(\Sigma\) is simple and crosses each leaf of \(\Omega\) exactly once. Since \(\Sigma\) is freely homotopic to \(c\) up to orientation, we may choose the sign of its winding number so that it is \(1\) on \(Z\cap K_-\) and \(0\) at every other singularity, including \(\infty\). Follow a leaf of \(\Omega\) in the direction in which the winding number decreases by one for each branch of \(\Sigma\) crossed. The winding number is bounded, since the compact transverse loop has only finitely many branches near each point. Thus there are only finitely many crossings, and neither end can accumulate on \(\Sigma\), for this would force further crossings in a foliation chart. The limit set at either end is compact and connected, so it lies in a single component \(U\) of \(S^2\setminus\Sigma\). We claim that \(U\) contains a singularity. Indeed, \(U\) is an open disk because the image of \(\Sigma\) is connected. If \(U\) contained no singularity, each leaf of the restricted foliation would be a properly embedded line in \(U\). Yet if \(z\) belongs to the limit set, then by invariance so does the entire leaf containing \(z\), which is impossible for a compact subset of \(U\). The winding number is constant on \(U\), so its value at the corresponding end is either \(0\) or \(1\). Since the leaf crosses \(\Sigma\) at least once, the winding number must decrease from \(1\) to \(0\) at a single crossing. A double point of \(\Sigma\) would give two crossings on the leaf containing that point. Hence \(\Sigma\) is simple, and its bounded complementary component contains precisely the singularities in \(K_-\).

Every leaf of \(\Omega\) passes from one side of \(\Sigma\) to the other at its unique crossing, so none is closed. Parametrize the oriented leaves by a complete flow. Flowing for time \(s\) from \(z\in\Sigma\) gives a bijection \(\Sigma\times\mathbb R\to\Omega\). By transversality, this map is a local homeomorphism and hence a homeomorphism.
\end{proof}

We now apply Proposition~\ref{prop:track-product} to the foliation given by the flow lines of \(-\bar\xi\) to construct a radial foliation of a punctured disk.

\begin{proposition}\label{prop:radial-foliation}
There exist a closed round disk \(\mathbb D\) centered at \(p\), with \(\overline{B_{R_0}}\subset\operatorname{int}\mathbb D\), and an outward-oriented radial foliation \(\mathcal F\) of
\[
 U=\operatorname{int}\mathbb D\setminus\{p\}
\]
such that, for every \(z\in\overline V\setminus\{p\}\), the trajectory \(t\mapsto h_t(z)\) is nonconstant and, after collapsing its constant segments, positively transverse to \(\mathcal F\).
\end{proposition}

\begin{proof}

By the hypotheses of Proposition~\ref{prop:local-linking}, we have \(-1<q\rho_J(z)-r<0\) for every \(z\in\overline V\setminus\{p\}\). Thus \(h(z)=g^q(z)\ne z\). By Proposition~\ref{prop:transverse-isotopy}, the trajectory of each such point along \(\mathcal I\) is nonconstant, and becomes positively transverse to the flow lines oriented by \(-\bar\xi\) after its constant segments are collapsed. The area-preserving map \(h\) leaves \(V\) invariant, and the singularity \(p\) lies in the bounded complementary component of \(V\). Proposition~\ref{prop:track-product} therefore gives a transverse circle \(\Sigma\) enclosing \(p\) and a product annulus \(\Omega\) containing all these trajectories.

Choose product coordinates \((\theta,s)\in\mathbb S^1\times\mathbb R\) on \(\Omega\) so that \(\theta\) is constant on each leaf and \(s\) increases towards the outer end. On each section of constant height, \(\theta\) increases counterclockwise about \(p\). The section at height \(s\) bounds a closed disk \(D_s\) containing \(p\), with \(D_s\subset\operatorname{int}D_t\) for \(s<t\).

If \(p\notin\overline V\), the height is bounded on the compact set \(\bigcup_th_t(\overline V)\subset\Omega\). Two sections, one below and one above this range, bound a closed annulus containing all these trajectories in its interior.

If  \(p\in\overline V\),  then \(V\cup\{p\}\) is an open topological disk by hypothesis. Hence \(\Omega\) contains a punctured neighborhood of \(p\). Every sufficiently small circle centered at \(p\) lies in \(\Omega\) and encloses \(D_s\) whenever \(s\) is below the minimum height of the circle. Thus the disks \(D_s\) form a neighborhood basis at \(p\). Taking \(e^s\) as the radial coordinate, the product parametrization therefore extends to a homeomorphism from \(\mathbb R^2\) onto \(\Omega\cup\{p\}\) sending \(0\) to \(p\). As \(s\) increases, the interiors of the disks \(D_s\) form an increasing family whose union is \(\Omega\cup\{p\}\). By compactness, one of these interiors contains \(\bigcup_th_t(\overline V)\).

In either case, choose a closed round disk \(\mathbb D\) centered at \(p=0\) whose interior contains both \(\overline B_{R_0}\) and the closed annulus or disk chosen above. The isotopy \(\mathcal I\) restricts to \(\mathbb D\) and fixes \(p\) and a neighborhood of \(\partial\mathbb D\) pointwise. In the annular case, extend the product parametrization across the inner disk by the Schoenflies theorem, sending the center to \(p\). In both cases, extend it from the outer section to \(\partial\mathbb D\) by the annular Schoenflies theorem. The images of the outward rays define a radial foliation \(\mathcal F\) of \(U=\operatorname{int}\mathbb D\setminus\{p\}\). On the chosen region away from \(p\), each leaf of \(\mathcal F\) is a flow arc along which \(\theta\) is constant and \(s\) increases outward.

It remains to show that the trajectories of \(z\in\overline V\setminus\{p\}\) along \(\mathcal{I}\) cross the outward-oriented leaves of \(\mathcal F\) from left to right. Since \(\Omega\) is connected, the orientation given by \(-\bar\xi\) either agrees everywhere with the outward orientation of the product leaves or is everywhere opposite to it. Thus all nonconstant segments of these trajectories cross the leaves in the same direction. By Poincar\'e recurrence, choose \(z\in V\) and \(n_j\to\infty\) such that \(h^{n_j}(z)\to z\). Since both \(\theta\) and the polar angle in turns have degree one on \(U\), the difference of their lifts descends to a continuous function on \(U\). Along these returns, their displacements therefore differ by a quantity tending to zero. By Proposition~\ref{prop:winding-comparison}, both displacements divided by \(n_j\) converge to \(q\rho_J(z)-r<0\). Hence the lifted \(\theta\)-coordinate decreases strictly along every nonconstant segment, as desired.
\end{proof}

\subsection{Abstract angles and the mean winding estimate}
\label{sec:abstract-angle}

To prove Proposition~\ref{prop:local-linking}, we first express \(q\bigl(\mathcal W_J(\mu,\nu)-\alpha\bigr)\) as a mean relative winding along \(\mathcal I\). Here \(\mu\) is a \(g\)-invariant probability measure supported on \(K\) with \(\mu(\{p\})=0\), and \(\nu=\omega|_V/\omega(V)\) is the normalized area measure on \(V\). Denote the mean angular displacements of \(\mu\) and \(\nu\) about \(p=0\) by
\[
 \Delta_\mu=\int W_{\mathcal I}(0,z)\,\mathrm{d}\mu(z),\qquad \Delta_\nu=\int W_{\mathcal I}(0,z)\,\mathrm{d}\nu(z).
\]
Since \(\nu\) has no atoms, the diagonal has zero \((\mu\times\nu)\)-measure. Integrating the identity in Proposition~\ref{prop:winding-comparison} with respect to \(\mu\times\nu\) and using the \(g\)-invariance of both measures, we obtain
\[
 \int W_{\mathcal I}\,\mathrm{d}(\mu\times\nu)=q\mathcal W_J(\mu,\nu)-r.
\]

Now we apply the same identity to the pair \((0,z)\). Since \(W_J(0,\cdot)\) is bounded and its time averages converge to \(\rho_J\) away from \(0\), invariance and bounded convergence imply that \(W_J(0,\cdot)\) and \(\rho_J\) have the same integral with respect to either measure. Since \(\rho_J=\alpha\) on \(K\setminus\{p\}\), we have
\[
 \Delta_\mu=q\int\rho_J\,\mathrm{d}\mu-r=q\alpha-r=-\delta.
\]
Similarly, the rotation bound on \(\overline V\setminus\{p\}\) gives
\[
 \Delta_\nu=q\int\rho_J\,\mathrm{d}\nu-r\in[-\delta-q\varepsilon,-\delta+q\varepsilon].
\]

Both mean displacements are strictly negative since \(q\varepsilon<\delta\). Subtracting \(\Delta_\mu\) from the mean winding along \(\mathcal I\), we obtain
\begin{equation}\label{eq:local-relative-winding}
 q\bigl(\mathcal W_J(\mu,\nu)-\alpha\bigr) =\int \bigl(W_{\mathcal I}(z,z')-W_{\mathcal I}(0,z)\bigr) \,\mathrm{d}\mu(z)\,\mathrm{d}\nu(z').
\end{equation}
To estimate the right-hand side of \eqref{eq:local-relative-winding}, we use Le Calvez's theory of abstract angles for radial foliations~\cite[Section~2]{LC23}.

As \(z\) and \(z'\) move along \(\mathcal I\), consider the angle from the vector \(z\) to the vector \(z'-z\). Its change in turns is the difference of the two winding numbers in \eqref{eq:local-relative-winding}. This angle is zero modulo one turn precisely when \(z'\) lies beyond \(z\) on the ray from \(0\) to \(z\).

For the radial foliation \(\mathcal F\) of Proposition~\ref{prop:radial-foliation}, we consider the analogous position in which \(z\) and \(z'\) lie on the same leaf with \(z'\) farther out than \(z\). We will show that the algebraic number of passages through this position has the same average as the relative winding in \eqref{eq:local-relative-winding}. The advantage of using \(\mathcal F\) is that both trajectories cross its leaves from left to right.

\smallskip
\nointerlineskip
\noindent\begin{minipage}[t]{\linewidth}
\vspace{0pt}%
\hangindent=-0.43\linewidth
\hangafter=1
\noindent\strut\hspace*{1em}%
To define this algebraic count, we recall Le Calvez's notion of abstract angle. On the universal cover \(\widetilde U\) of the punctured disk \(U\), the first product coordinate \(a\in\mathbb R\) labels the leaves of the lifted foliation \(\widetilde{\mathcal F}\). Denote the leaf with label \(a\) by \(\widetilde\varphi_a\). The deck transformation \(T\) corresponding to one counterclockwise turn about \(0\) sends \(\widetilde\varphi_a\) to \(\widetilde\varphi_{a+1}\). For distinct points \(\widetilde z\in\widetilde\varphi_a\) and \(\widetilde z'\in\widetilde\varphi_{a'}\), Le Calvez's abstract angle \(\dot\theta_{\widetilde z,\widetilde z'}(\mathcal F)\) takes values in \(\mathbb Z/4\mathbb Z\), where \(\dot j\) denotes the class of \(j\). If the leaf labels differ, the angle is \(\dot1\) for \(a'>a\) and \(\dot3\) for \(a'<a\). If the two points lie on the same leaf, the angle is \(\dot0\) when \(\widetilde z'\) lies farther out than \(\widetilde z\), and \(\dot2\) when it lies farther in (see Figure~\ref{fig:abstract-angle-positions}).
\end{minipage}%
\hspace*{-0.4\linewidth}%
\begin{minipage}[t]{0.4\linewidth}
\vspace{2.35\baselineskip}%
\makeatletter
\def\@captype{figure}
\makeatother
\setlength{\captionindent}{0pt}
\setlength{\abovecaptionskip}{4pt}
\centering
\setlength{\unitlength}{0.97pt}
\scalebox{1.2}{\begin{picture}(156,72)(0,0)
  \thinlines
  \multiput(21,59)(112,0){2}{\line(0,-1){25}}
  \multiput(21,28)(112,0){2}{\vector(0,-1){26}}
  \put(77,59){\line(0,-1){11}}
  \put(77,42){\line(0,-1){22}}
  \put(77,14){\vector(0,-1){12}}
  \put(77,31){\circle*{4.5}}
  \put(77,17){\circle{6}}\put(84,17){\makebox(0,0)[l]{\(\dot0\)}}
  \put(133,31){\circle{6}}\put(140,31){\makebox(0,0)[l]{\(\dot1\)}}
  \put(77,45){\circle{6}}\put(84,45){\makebox(0,0)[l]{\(\dot2\)}}
  \put(21,31){\circle{6}}\put(28,31){\makebox(0,0)[l]{\(\dot3\)}}
  \put(21,67){\makebox(0,0){\(a'<a\)}}
  \put(77,67){\makebox(0,0){\(a'=a\)}}
  \put(133,67){\makebox(0,0){\(a'>a\)}}
\end{picture}}
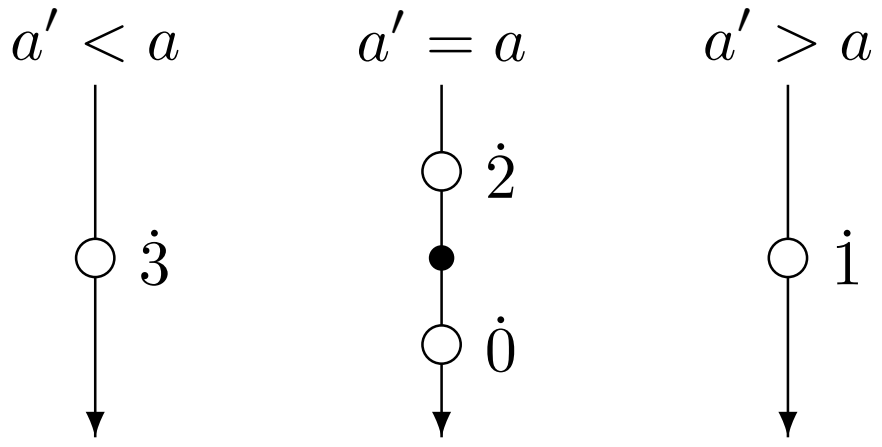
\caption{The positions of \(\widetilde z'\) (open) relative to \(\widetilde z\) (solid).}
\label{fig:abstract-angle-positions}
\end{minipage}\par
\smallskip

To measure how the abstract angle changes with the foliation, we lift it from \(\mathbb Z/4\mathbb Z\) to \(\mathbb Z\). Give \(\mathbb Z\) the topology generated by the odd singletons and the triples \(\{2j-1,2j,2j+1\}\), and give \(\mathbb Z/4\mathbb Z\) the quotient topology. For a fixed pair \(\widetilde z,\widetilde z'\), the abstract angle is continuous on the simply connected space of outward radial foliations of \(U\), so it admits a continuous integer lift \(\widehat\theta_{\widetilde z,\widetilde z'}\). For two such foliations \(\mathcal F_0,\mathcal F_1\), denote the change in this lift by
\[
 \tau(\widetilde z,\widetilde z';\mathcal F_0,\mathcal F_1) =\widehat\theta_{\widetilde z,\widetilde z'}(\mathcal F_1) -\widehat\theta_{\widetilde z,\widetilde z'}(\mathcal F_0).
\]
Any other lift adds the same multiple of four to both values, so their difference is independent of the choice of lift.

Let \((\widetilde h_t)_{0\le t\le1}\) be the lift of \(\mathcal I\) starting at the identity, and write \(\widetilde h=\widetilde h_1\). Since
\[
 \dot\theta_{\widetilde h_t(\widetilde z),\widetilde h_t(\widetilde z')}(\mathcal F) = \dot\theta_{\widetilde z,\widetilde z'}\bigl(h_t^{-1}(\mathcal F)\bigr),
\]
the change in the lifted abstract angle along \(\mathcal I\) is \(\tau(\widetilde z,\widetilde z';\mathcal F,h^{-1}(\mathcal F))\). We first estimate this change for a single pair of lifts.

\begin{lemma}\label{lem:abstract-angle-bound}
Choose lifts \(\widetilde z,\widetilde z'\in\widetilde U\) of two distinct points \(z,z'\in\overline V\setminus\{p\}\). The change in the lifted abstract angle satisfies
\[
 \bigl|\tau(\widetilde z,T^k\widetilde z';\mathcal F,h^{-1}(\mathcal F))\bigr| \le 2N \qquad\text{for every } k\in\mathbb Z.
\]
\end{lemma}
\begin{proof}
Fix \(k\in\mathbb Z\) and consider the lifted trajectories starting at \(\widetilde z\) and \(T^k\widetilde z'\). We show that on each of the \(N\) subintervals of the isotopy described in Section~\ref{sec:isotopy-foliation}, the abstract angle omits at least one of the values \(\dot 0\) and \(\dot 2\).

On the \(i\)-th subinterval, the projection of each lifted trajectory, expressed in the chart \(\Psi_i\), follows the vertical segment from its position \((x,y)\) at the start of the subinterval to \((x,c_i(x,y))\). By Proposition~\ref{prop:radial-foliation}, the leaf label decreases strictly along every nonconstant lifted segment. If just one trajectory is constant on this subinterval, the other intersects its leaf at most once, so at most one of the two values \(\dot 0\) and \(\dot 2\) occurs. If both trajectories are constant, the angle is constant. It remains to consider two nonconstant segments.

Suppose first that the lifted segments intersect. Their projections share a point and hence lie on the same vertical line in \(\Psi_i\). For this fixed \(x\), the map \(y\mapsto c_i(x,y)\) is strictly increasing, so no fixed point lies between \(y\) and its image. Thus \(c_i(x,y)-y\) has constant nonzero sign on each segment. Since the segments intersect, the sign is the same on both. They are therefore traversed in the same direction, and the leaf label is strictly monotone on their lifted union. At each time \(t\), the two moving points are distinct because \(h_t\) is injective. Their leaf labels are consequently distinct and, by continuity, remain in the same order throughout the subinterval. The abstract angle is therefore constant, equal to either \(\dot 1\) or \(\dot 3\).

Suppose now that the lifted segments are disjoint. The intersection of the two intervals of leaf labels is an interval, possibly empty. For each label \(a\) in this interval, each segment intersects \(\widetilde\varphi_a\) in exactly one point. The heights of these two points vary continuously with \(a\) and are never equal, since the segments are disjoint. Their order along the leaf is therefore the same for every common label. In particular, whenever the two moving points lie on the same leaf at the same time, their outward order is always the same. Hence the abstract angle takes at most one of the values \(\dot 0\) and \(\dot 2\).

On each subinterval, then, the abstract angle omits one of the two even values. The other three values lift to connected components of three consecutive integers. The continuous integer lift stays in one such component, so its values at the two endpoints differ by at most two. Taking the same lift throughout and summing its changes over the \(N\) subintervals gives
\[
 \bigl|\tau(\widetilde z,T^k\widetilde z';\mathcal F,h^{-1}(\mathcal F))\bigr| \le 2N. \qedhere
\]
\end{proof}

Whenever \(z\) and \(z'\) lie on the same leaf in \(U\), exactly one translate \(T^k\widetilde z'\) lies on the leaf containing \(\widetilde z\). Whenever the two moving points lie on the same leaf with the second farther out than the first, there is exactly one \(k\in\mathbb Z\) for which the corresponding lifted pair has abstract angle \(\dot 0\).

The abstract angle equals \(\dot 0\) precisely when its integer lift is a multiple of four. For integers \(i<j\), let \(\ell(i,j)\) count the multiples of four in \([i,j]\), with weight one in the interior and half weight at either endpoint. For the reverse order, let \(\ell(j,i)=-\ell(i,j)\), and let \(\ell(i,i)=0\). For two outward radial foliations \(\mathcal F_0,\mathcal F_1\) and distinct points \(z,z'\in U\), define
\[
 \Lambda(z,z';\mathcal F_0,\mathcal F_1) =\sum_{k\in\mathbb Z}\ell\bigl( \widehat\theta_{\widetilde{z},T^k\widetilde{z}'}(\mathcal F_0), \widehat\theta_{\widetilde{z},T^k\widetilde{z}'}(\mathcal F_1)\bigr).
\]
In each summand we use the same integer lift for both foliations. Choosing a different integer lift adds the same multiple of four to both arguments of \(\ell\) and leaves its value unchanged, while choosing different lifts of \(z\) and \(z'\) merely shifts the summation index \(k\). For each pair of points only finitely many terms are nonzero, and \(\Lambda\) is Borel measurable.

We recall two properties of \(\Lambda\) that will be used below (see~\cite[Section~2.3]{LC23}). For any three outward radial foliations \(\mathcal F_0,\mathcal F_1,\mathcal F_2\), we have
\[
 \Lambda(z,z';\mathcal F_0,\mathcal F_2)=\Lambda(z,z';\mathcal F_0,\mathcal F_1)+\Lambda(z,z';\mathcal F_1,\mathcal F_2).
\]
Since \(h\) preserves the orientation and both ends of \(U\), we also have
\[
 \Lambda(z,z';h^{-1}(\mathcal F_0),h^{-1}(\mathcal F_1))=\Lambda(h(z),h(z');\mathcal F_0,\mathcal F_1).
\]
For every \(n\ge1\), write
\[
 \Lambda_{h^n,\mathcal F_0}(z,z')=\Lambda(z,z';\mathcal F_0,h^{-n}(\mathcal F_0))\qquad(z\ne z').
\]

For distinct \(z,z'\in\overline V\setminus\{p\}\), Lemma~\ref{lem:abstract-angle-bound} and the inequality \(\lvert\ell(i,j)\rvert\leq\lvert j-i\rvert\) bound each summand in \(\Lambda_{h,\mathcal F}(z,z')\) in absolute value by \(2N\). The \(k\)-th summand can be nonzero only if the trajectories starting at \(\widetilde z\) and \(T^k\widetilde z'\) both intersect the same lifted leaf. In the next lemma, we estimate \(\int |\Lambda_{h,\mathcal F}|\,\mathrm d(\mu\times\nu)\) by bounding the average number of such integers \(k\).

\begin{lemma}\label{lem:local-integrated-angle}
For the foliation \(\mathcal F\) of Proposition~\ref{prop:radial-foliation},
\[
 \int |\Lambda_{h,\mathcal F}|\,\mathrm{d}(\mu\times\nu) \le 4N\bigl(|\Delta_\mu|+|\Delta_\nu|\bigr).
\]
\end{lemma}
\begin{proof}
For \(z\in\overline V\setminus\{p\}\), choose a lift \(\widetilde z\) and denote the leaf labels of \(\widetilde z\) and \(\widetilde h(\widetilde z)\) by \(a_0\) and \(a_1\), respectively. By Proposition~\ref{prop:radial-foliation}, each trajectory has a nonconstant segment, and every such segment crosses the outward-oriented leaves from left to right. The leaf label is therefore nonincreasing along the trajectory and strictly decreasing on each nonconstant segment, so \(a_1<a_0\). If the intervals of leaf labels for the trajectories from \(\widetilde z\) and \(T^k\widetilde z'\) are disjoint, their angle is constant. If the intervals overlap, one contains the initial leaf label of the other, since both are traversed in the same direction.

For a leaf \(\varphi\) of \(\mathcal F\), let \(n_\varphi(z)\) count the lifts of \(\varphi\) intersected by the trajectory from \(\widetilde z\), including both endpoints. Given distinct \(z,z'\in\overline V\setminus\{p\}\), let \(\varphi\) and \(\varphi'\) be the leaves containing \(z\) and \(z'\), respectively. By the interval argument above, at most \(n_\varphi(z')+n_{\varphi'}(z)\) integers \(k\) give a nonzero term in the sum defining \(\Lambda_{h,\mathcal F}(z,z')\). Since \(\lvert\ell(i,j)\rvert\le\lvert j-i\rvert\), Lemma~\ref{lem:abstract-angle-bound} gives
\[
 |\Lambda_{h,\mathcal F}(z,z')| \le 2N\bigl(n_\varphi(z')+n_{\varphi'}(z)\bigr) \qquad (z,z'\in\overline V\setminus\{p\},\ z\ne z').
\]

Fix a leaf \(\varphi\), and let \(m_\varphi(z)\) count its lifts with labels in \((a_1,a_0]\). A lift omitted at the final point is counted at the start of the next step, so \(n_\varphi(z)\le m_\varphi(z)+m_\varphi(h(z))\). Choose a continuous branch \(b\) of the polar angle in turns on \(U\setminus\varphi\), taking the smaller one-sided value on \(\varphi\). With this convention, \(b\) jumps up by one turn at each crossing counted by \(m_\varphi\), and hence
\[
 m_\varphi(z)=b(h(z))-b(z)-W_{\mathcal I}(0,z).
\]
Since \(m_\varphi\ge0\), the negative part of \(b\circ h-b\) is bounded by the integrable function \(\lvert W_{\mathcal I}(0,\cdot)\rvert\). By \(h\)-invariance and Lemma~\ref{lem:coboundary},
\[
 \int n_\varphi\,\mathrm d\mu \le 2\int m_\varphi\,\mathrm d\mu=-2\Delta_\mu=2|\Delta_\mu|.
\]
The same argument gives \(\int n_\varphi\,\mathrm d\nu\le 2|\Delta_\nu|\).

The two counts are jointly Borel, and the diagonal has zero \((\mu\times\nu)\)-measure since \(\nu\) has no atoms. Integrating the pointwise estimate with respect to \(\mu\times\nu\) and applying the bounds above gives the claimed inequality.
\end{proof}

We now turn to the proof of Proposition~\ref{prop:local-linking}. Recall from \eqref{eq:local-relative-winding} that \(q\bigl(\mathcal W_J(\mu,\nu)-\alpha\bigr)\) equals the mean relative winding. In view of Lemma~\ref{lem:local-integrated-angle}, it therefore suffices to prove that
\[
 \int \bigl(W_{\mathcal I}(z,z')-W_{\mathcal I}(0,z)\bigr) \,\mathrm{d}\mu(z)\,\mathrm{d}\nu(z') =\int\Lambda_{h,\mathcal F}\,\mathrm{d}(\mu\times\nu).
\]

\begin{proof}[Proof of Proposition~\ref{prop:local-linking}]
Let \(\mathcal F_*\) be the foliation by Euclidean rays from \(0\). For every \(n\ge1\) and all distinct \(z,z'\in U\), we have
\[
 \left|W_{\mathcal I^n}(z,z')-W_{\mathcal I^n}(0,z) -\Lambda_{h^n,\mathcal F_*}(z,z')\right|<1.
\]
Indeed, subtracting \(\Lambda_{h^n,\mathcal F_*}\) from the relative winding leaves only the change in the fractional part of the relative angle, whose values lie in \((0,1)\) once we assign \(1/2\) at integer turns to account for the half weight in \(\ell\).

For \(n=1\), the winding terms are bounded, so the inequality above shows that \(\Lambda_{h,\mathcal F_*}\) is integrable with respect to \(\mu\times\nu\). By additivity under iteration and \(h\times h\)-invariance of \(\mu\times\nu\), integrating the inequality and dividing by \(n\) gives
\[
 \left| \int \bigl(W_{\mathcal I}(z,z')-W_{\mathcal I}(0,z)\bigr) \,\mathrm{d}(\mu\times\nu) -\int \Lambda_{h,\mathcal F_*}\,\mathrm{d}(\mu\times\nu) \right| \le \frac{1}{n}.
\]
Since this holds for every \(n\ge1\), the two integrals are equal.

For distinct \(z,z'\in U\), let \(b(z,z')=\Lambda(z,z';\mathcal F,\mathcal F_*)\). By additivity and invariance under homeomorphisms, we have
\[
 \Lambda_{h,\mathcal F}(z,z')-\Lambda_{h,\mathcal F_*}(z,z') =b(z,z')-b(h(z),h(z')).
\]
By Lemma~\ref{lem:local-integrated-angle}, \(\Lambda_{h,\mathcal F}\) is also integrable. The difference on the left is thus an integrable coboundary of the finite Borel function \(b\) and has integral zero by Lemma~\ref{lem:coboundary}. This proves the required equality.

By Lemma~\ref{lem:local-integrated-angle} and \eqref{eq:local-relative-winding},
\[
 q\bigl|\mathcal W_J(\mu,\nu)-\alpha\bigr| \le \int |\Lambda_{h,\mathcal F}|\,\mathrm{d}(\mu\times\nu) \le 4N\bigl(|\Delta_\mu|+|\Delta_\nu|\bigr) \le 4N(2\delta+q\varepsilon).
\]
Since \(N\le C_*q\) by \eqref{eq:local-factor-count}, division by \(q\) gives \eqref{eq:local-linking-estimate} with \(C=8C_*\).
\end{proof}

\section{Constant asymptotic mean action}\label{sec:global-rigidity}

In this section we prove Theorem~\ref{thm:global-rigidity} by relating asymptotic mean action to rotation about an interior fixed point. First, we show that a nonconstant rotation function about an interior fixed point forces the asymptotic mean action to be nonconstant. Second, we use this fact to show that a map with constant asymptotic mean action and two distinct interior periodic points must have finite order. Finally, we show that if $f$ has exactly one interior periodic point, then it is an irrational pseudo-rotation, and we combine this conclusion with the finite-order case to finish the proof.

\begin{lemma}
\label{lem:rotation-action-strictness}
Suppose $f\in\operatorname{Diff}^1_\omega(D)$ has no topological horseshoe. Let $I$ be an identity isotopy of $f$ fixing a point $p\in\operatorname{int}D$. If $\rho_{I,p}$ is nonconstant, there is an $f$-invariant probability measure $\mu$ such that
\[
 \int_D a_I\,\mathrm{d}\mu\ne a_I(p).
\]
Consequently, $a_I^\infty$ is nonconstant.
\end{lemma}

\begin{proof}
Denote the rotation function $\rho_{I,p}$ by $\rho$. By Section~\ref{sec:disk-rotation}, $\rho$ is continuous on $D$ and equals $\beta$ on $\partial D$. Since its range is a nondegenerate interval, we may choose an irrational $\alpha\in\rho(D)\setminus\{\rho(p),\beta\}$. Choose a path from $p$ to $\rho^{-1}(\alpha)$ and let $K$ be the connected component containing the first point where the path intersects this closed level set. By Section~\ref{sec:disk-rotation}, $K$ is compact and $f$-invariant. Fix $\mu\in\mathcal M(f)$ with $\operatorname{supp}\mu\subset K$. We compare its mean action with $a_I(p)$.

For all sufficiently small $\varepsilon>0$, Proposition~\ref{prop:disk-rotation-bands} gives an invariant open annulus $V_\varepsilon$ containing $K$ and surrounding $p$, with $p\notin\overline{V_\varepsilon}$ and $|\rho-\alpha|\le\varepsilon$ on $\overline{V_\varepsilon}$. Let $C_-^\varepsilon$ be the bounded connected component of $\mathbb R^2\setminus V_\varepsilon$ and let $\nu_\varepsilon=\omega|_{V_\varepsilon}/\omega(V_\varepsilon)$. By Proposition~\ref{prop:action-winding}, $a_I(p)=\int_D W_I(p,z')\,\mathrm{d}\omega(z')$. Subtracting this integral from the formula in Lemma~\ref{lem:band-splitting}\textup{(\ref{item:band-excludes-p})} cancels the outer contribution and gives
\[
 \int_D a_I\,\mathrm{d}\mu-a_I(p) =\alpha\,\omega(C_-^\varepsilon)+\omega(V_\varepsilon)\mathcal W_I(\mu,\nu_\varepsilon) -\int_{C_-^\varepsilon}W_I(p,z')\,\mathrm{d}\omega(z') -\int_{V_\varepsilon}W_I(p,z')\,\mathrm{d}\omega(z').
\]
The time averages of $W_I(p,\cdot)$ are uniformly bounded and converge to $\rho$ away from $p$, which has zero area. Since $C_-^\varepsilon$ and $V_\varepsilon$ are invariant, area preservation and bounded convergence allow us to replace $W_I(p,\cdot)$ by $\rho$ in both integrals on the right. Thus
\begin{equation}\label{eq:strictness-band-difference}
 \int_D a_I\,\mathrm{d}\mu-a_I(p)=\int_{C_-^\varepsilon}(\alpha-\rho)\,\mathrm{d}\omega+\omega(V_\varepsilon)\left(\mathcal W_I(\mu,\nu_\varepsilon)-\int_D\rho\,\mathrm{d}\nu_\varepsilon\right).
\end{equation}
We will show that the first term stays bounded away from zero, while the second tends to zero along a suitable sequence of annuli.

Let $U_K$ be the bounded connected component of $\mathbb R^2\setminus K$ containing $p$. The choice of $K$ ensures that $\alpha-\rho$ has the same strict sign throughout $U_K$. Choose a closed disk $B\subset U_K$ centered at $p$ and $\eta>0$ such that $|\alpha-\rho|\ge\eta$ on $B$. For $0<\varepsilon<\eta$, the disk $B$ is disjoint from $V_\varepsilon$ and contains $p$, so $B\subset C_-^\varepsilon\subset U_K$. Hence
\[
 \left|\int_{C_-^\varepsilon}(\alpha-\rho)\,\mathrm{d}\omega\right| =\int_{C_-^\varepsilon}|\alpha-\rho|\,\mathrm{d}\omega \ge\eta\,\omega(B)>0.
\]
This lower bound is independent of $\varepsilon$.

For the annular term, take continued-fraction convergents $r/q$ to $\alpha$ from above and set $\delta=r-q\alpha$ and $\varepsilon=\delta/(8q)$. Then $\delta\to0$, and \eqref{eq:local-band-gap} holds for all large $q$. By Proposition~\ref{prop:local-linking}, $|\mathcal W_I(\mu,\nu_\varepsilon)-\alpha|\le C(\delta+q\varepsilon)$. Also, $|\int_D\rho\,\mathrm{d}\nu_\varepsilon-\alpha|\le\varepsilon$. Since $\omega(V_\varepsilon)\le1$, the second term in \eqref{eq:strictness-band-difference} tends to zero. The left-hand side is independent of $\varepsilon$, so the lower bound for the first term gives $|\int_D a_I\,\mathrm{d}\mu-a_I(p)|\ge\eta\,\omega(B)>0$. Thus $\mu$ and $\delta_p$ have different mean actions. It follows from Theorem~\ref{thm:main}(3) that $a_I^\infty$ is nonconstant.
\end{proof}

We now use the rotation criterion in Lemma~\ref{lem:rotation-action-strictness} to study an iterate of $f$ that fixes two given interior periodic points.

\begin{lemma}
\label{lem:constant-action-two-periodic}
Suppose $f\in\operatorname{Diff}^1_\omega(D)$ has no topological horseshoe and $a_I^\infty$ is constant. If $f$ has two distinct interior periodic points, then $f^m=\id$ for every common return time $m$ of these points.
\end{lemma}

\begin{proof}
Fix a common return time $m$ and let $g=f^m$. Suppose $g\ne\id$. Collapsing $\partial D$ to a point gives a nonidentity orientation-preserving sphere homeomorphism with at least three fixed points. It preserves the pushforward of the area measure. By Le Calvez~\cite[Theorem~\(0.3'\)]{LC06-periodic}, it has a periodic point $z$ of least period greater than one. Since the collapsed point is fixed, $z$ lies in $\operatorname{int}D$. Applied to the plane homeomorphism $g|_{\operatorname{int}D}$, Le Calvez's linking theorem~\cite[Theorem~B]{LC08-linking} gives a fixed point $p$ about which the rotation number of $z$ is nonzero in $\mathbb R/\mathbb Z$.

Choose another interior fixed point $p'$ of $g$. By Lemma~\ref{lem:isotopy-fixing}, choose a representative $J$ of $I^m$ that fixes $p$. Then $\rho_{J,p}(z)\notin\mathbb Z$ and $\rho_{J,p}(p')\in\mathbb Z$, so $\rho_{J,p}$ is nonconstant. By Lemma~\ref{lem:rotation-action-strictness}, $a_J^\infty$ is nonconstant, and hence so is $a_I^\infty=a_J^\infty/m$. This contradicts the hypothesis.
\end{proof}

We now prove Theorem~\ref{thm:global-rigidity}. We first show that $a_I^\infty\equiv\beta$ when $f$ has finite order or is an irrational pseudo-rotation. For the converse, Lemma~\ref{lem:constant-action-two-periodic} settles the case of at least two interior periodic points.

\begin{proof}[Proof of Theorem~\ref{thm:global-rigidity}]
If $f^q=\id$ for some $q\ge1$, then $\mathrm{d}a_{I^q}=(f^q)^*\lambda-\lambda=0$. Hence $a_{I^q}$ is constant on $D$. Every point returns after $q$ iterates, so its asymptotic mean action is $a_{I^q}/q$, which equals the boundary rotation number $\beta$ by Theorem~\ref{thm:main}(2).

Suppose next that $f$ is an irrational pseudo-rotation with unique periodic point $p$. By Lemma~\ref{lem:isotopy-fixing}, choose a representative $J$ of $I$ that fixes $p$ and agrees with $I$ on $\partial D$. The invariant open annulus $\operatorname{int}D\setminus\{p\}$ contains no periodic points, so Lemma~\ref{lem:periodic-free-annulus} gives an irrational constant value for $\rho_{J,p}$ on this annulus. By continuity, $\rho_{J,p}$ has the same value on all of $D$, namely its boundary value $\beta$. Applying Proposition~\ref{prop:irrational-level-rigidity} with $K=D$, we obtain $\int_D a_J\,\mathrm{d}\mu=a_J(p)$ for every $\mu\in\mathcal M(f)$. Since $a_J=a_I$, Theorem~\ref{thm:main}(3) implies that $a_I^\infty$ is constant, and its boundary value gives $a_I^\infty\equiv\beta$.

Conversely, suppose that $a_I^\infty$ is constant. If $f$ has at least two interior periodic points, then $f$ has finite order by Lemma~\ref{lem:constant-action-two-periodic}. Otherwise, $f$ has exactly one interior periodic point $p$. Indeed, area preservation gives a recurrent point in $\operatorname{int}D$, so Brouwer's plane translation theorem gives an interior fixed point. Applying Lemma~\ref{lem:periodic-free-annulus} to $\operatorname{int}D\setminus\{p\}$ as above, we see that the boundary rotation number $\beta$ is irrational. Thus $\partial D$ contains no periodic points, and $f$ is an irrational pseudo-rotation.
\end{proof}

\section{Periodic approximation of asymptotic mean action values}
\label{sec:periodic-approximation}

In this section we prove Theorem~\ref{thm:periodic-approximation}. Suppose that $f$ is a $C^1$ area-preserving diffeomorphism of the closed disk $D$ with no topological horseshoe. We first show that the mean actions of interior periodic orbits are dense in $a_I^\infty(D)$. If, in addition, $f$ has infinite order and is not an irrational pseudo-rotation, then $a_I^\infty(D)$ is a nondegenerate closed interval by Theorems~\ref{thm:global-rigidity} and~\ref{thm:main}(3). We then show that, for each $N\geq1$, the mean actions of orbits of least period at most $N$ form a closed set of measure zero. It follows that every value in the nondegenerate interval is a limit of mean actions of interior periodic orbits whose least periods tend to infinity.

As in Section~\ref{sec:class-mean-action}, let $a=a_I$, $a_q=a_{I^q}$, and $M=\sup_{z\ne z'}|W_I(z,z')|$. Whenever $f^q(p)=p$, the mean action of the orbit of $p$ is $a_q(p)/q=a_I^\infty(p)$. We begin by showing how to find interior periodic points near a connected component of an irrational rotation level that does not contain the chosen fixed point.

\begin{lemma}
\label{lem:periodic-near-level}
Suppose that $g\in\operatorname{Diff}^1_\omega(D)$ has no topological horseshoe. Fix an identity isotopy $J$ of $g$ and a point $p\in\operatorname{int}D$ fixed by $J$. Write $\rho=\rho_{J,p}$ for its rotation function about $p$. Let $K$ be a connected component of $\rho^{-1}(\alpha)$ for some irrational $\alpha$. If $p\notin K$, then every neighborhood of $K$ in $D$ contains an interior periodic point of $g$.
\end{lemma}

\begin{proof}
By Proposition~\ref{prop:disk-rotation-bands} and the construction preceding it, the invariant open annuli $V_\varepsilon$ satisfy
\[
 K\cap\operatorname{int}D\subset V_\varepsilon,\qquad K\subset\overline{V_\varepsilon}\subset C_\varepsilon
\]
for all sufficiently small $\varepsilon>0$, where the compact sets $C_\varepsilon$ decrease to $K$. It suffices to find a periodic point in each such annulus.

Suppose that $V_\varepsilon$ contains no periodic point. By Lemma~\ref{lem:periodic-free-annulus}, $\rho$ is constant on $V_\varepsilon$. Since $K\subset\overline{V_\varepsilon}$ and $\rho=\alpha$ on $K$, continuity gives $\rho=\alpha$ on $\overline{V_\varepsilon}$. The open neighborhood $O_\varepsilon$ of $K$ from Section~\ref{sec:disk-rotation} satisfies $K\subsetneq O_\varepsilon\subset\overline{V_\varepsilon}$, since $K$ is a proper closed subset of the connected disk $D$. Thus $\overline{V_\varepsilon}$ is a connected subset of $\rho^{-1}(\alpha)$ strictly containing $K$, contradicting the choice of $K$ as a connected component.
\end{proof}

\begin{proposition}
\label{prop:periodic-density}
Suppose that $f$ is a $C^1$ area-preserving diffeomorphism of the closed disk $D$ with no topological horseshoe. For every identity isotopy $I$ of $f$, the periodic mean action spectra satisfy
\[
 \overline{\mathcal S_{\mathrm{int}}(I)} =\overline{\mathcal S(I)} =a_I^\infty(D) =\left[\min_D a_I^\infty,\max_D a_I^\infty\right].
\]
\end{proposition}

\begin{proof}
By Poincar\'e recurrence and full support of area, the recurrent points in $\operatorname{int}D$ are dense in $D$. Since $a_I^\infty$ is continuous, it suffices to approximate $a_I^\infty(z)$ for each such point $z$. If $z$ is periodic, its own orbit realizes this value. For nonperiodic $z$, we use the rotation type of $\pi(z)$ for the sphere map $\bar f$ of Section~\ref{sec:birkhoff-classes}.

Suppose first that $\pi(z)$ is of rational type. By Proposition~\ref{prop:disk-class-reduction}, the Birkhoff recurrence class of $z$ lies in $\bigcup_{j=0}^{q_n-1}f^j(D_n)$ for each $n$, where $D_n$ contains a point $p_n$ of least period $q_n$ and $q_n\to\infty$. Let $\mu$ be a weak limit of the empirical measures of $z$ along a subsequence. By Lemma~\ref{lem:empirical-support}, $\mu$ is $f$-invariant and supported on this class. Since $\int_D a\,\mathrm{d}\mu=a_I^\infty(z)$, Proposition~\ref{prop:rational-type-action} applied to $D_n$ gives
\[
 \left|a_I^\infty(z)-\frac{a_{q_n}(p_n)}{q_n}\right| \leq\frac{2M}{q_n}\longrightarrow 0.
\]

Now suppose that $\pi(z)$ is of irrational type. By Lemma~\ref{lem:irrational-class-reduction}, we can choose an iterate $g=f^m$, an interior fixed point $p$ of $g$, and an identity isotopy $J$ of $g$ so that $p$ is fixed by $J$, $a_J=a_m$, and $z$ belongs to a $g$-invariant connected component $K$ of an irrational level of $\rho_{J,p}$. We first show that $a_I^\infty$ is constant on $K$. Fix $z'\in K$ and choose a subsequence $n_j\to\infty$ along which the empirical measures of $z'$ under $g$ converge weakly to $\mu$. Then $\mu$ is a $g$-invariant probability measure supported on $K$. By Proposition~\ref{prop:irrational-level-rigidity}, all such measures have the same mean action $c_K$, so
\[
 \int_K a_J\,\mathrm{d}\mu=c_K.
\]
By weak convergence, the integral is the limit of $A_{J,n_j}(z')=mA_{I,mn_j}(z')$. Thus $a_I^\infty(z')=c_K/m$ for every $z'\in K$.

If $p\in K$, the interior periodic point $p$ realizes $a_I^\infty(z)$. If $p\notin K$, Lemma~\ref{lem:periodic-near-level} gives a sequence of interior periodic points of $g$ whose distances to $K$ tend to zero. Each is periodic for $f$. Since $K$ is compact and $a_I^\infty$ is continuous and constant on $K$, their mean actions  converge to $a_I^\infty(z)$.

This proves $a_I^\infty(D)\subset\overline{\mathcal S_{\mathrm{int}}(I)}$. Conversely, $\mathcal S_{\mathrm{int}}(I)\subset\mathcal S(I)\subset a_I^\infty(D)$, and $a_I^\infty(D)$ is a closed interval by Theorem~\ref{thm:main}(3).
\end{proof}

To strengthen Proposition~\ref{prop:periodic-density} when $a_I^\infty$ is nonconstant, we consider the mean actions of periodic orbits of bounded least period. Since a point of least period $q$ is fixed by $f^q$, we will apply the following lemma to the iterates of $f$. For smooth Hamiltonians, the corresponding measure-zero property for the action values of contractible one-periodic orbits is given by Humili\`ere, Le Roux and Seyfaddini~\cite[Section~2.3]{HLS16}.

\begin{lemma}
\label{lem:fixed-action-spectrum}
Let $g$ be a $C^1$ area-preserving diffeomorphism of the closed disk $D$, and let $a_J$ be the action function associated with an identity isotopy $J$ of $g$. Then the set of fixed-point action values $a_J(\operatorname{Fix}(g))$ is compact and has Lebesgue measure zero in $\mathbb R$.
\end{lemma}

\begin{proof}
Since $\operatorname{Fix}(g)$ is compact and $a_J$ is continuous, $a_J(\operatorname{Fix}(g))$ is compact. For $p,p'\in\operatorname{Fix}(g)$, let $\gamma(t)=p+t(p'-p)$, $0\leq t\leq1$. Integrating $\mathrm{d}a_J=g^*\lambda-\lambda$ along $\gamma$ gives
\[
 a_J(p')-a_J(p)=\int_{g\circ\gamma}\lambda-\int_\gamma\lambda.
\]
Both $\gamma$ and $g\circ\gamma$ join $p$ to $p'$, so we may replace $\lambda$ in this difference by $\lambda_p=\det(z-p,\mathrm{d}z)/(2\pi)$, since the two primitives differ by an exact form. As $\gamma^*\lambda_p=0$, we have $\int_\gamma\lambda_p=0$.

With $L=\sup_D\|Dg\|$, we have $|(g\circ\gamma)'(t)|\leq L|p'-p|$ and $|g(\gamma(t))-p|\leq tL|p'-p|$. Hence
\[
 |a_J(p')-a_J(p)| =\left|\int_{g\circ\gamma}\lambda_p\right| \leq\frac{L^2|p'-p|^2}{2\pi}\int_0^1 t\,\mathrm{d}t =\frac{L^2}{4\pi}|p'-p|^2.
\]
By Ferry's Lemma~\cite[Theorem~2.1]{Ferry76}, this quadratic bound on $\operatorname{Fix}(g)\subset\mathbb R^2$ implies that $a_J(\operatorname{Fix}(g))$ has Lebesgue measure zero.
\end{proof}

For each integer $N\geq1$, let $\mathcal S_{\leq N}(I)$ be the set of mean actions of periodic orbits of least period at most $N$. Since $a_I^\infty(p)=a_q(p)/q$ whenever $f^q(p)=p$, we have
\[
 \mathcal S_{\leq N}(I) =\bigcup_{q=1}^{N}\frac{1}{q}\,a_q\bigl(\operatorname{Fix}(f^q)\bigr).
\]
Applying Lemma~\ref{lem:fixed-action-spectrum} to $f^q$ with isotopy $I^q$ shows that each set in this finite union is compact and has Lebesgue measure zero. The same holds for $\mathcal S_{\leq N}(I)$. The full periodic mean action spectrum $\mathcal S(I)=\bigcup_{N\geq1}\mathcal S_{\leq N}(I)$ also has measure zero. This argument applies to every $C^1$ area-preserving disk diffeomorphism.

The nonconstancy assumption in the following proposition is necessary, since an irrational pseudo-rotation has constant asymptotic mean action and no periodic orbit of least period greater than one.

\begin{proposition}
Suppose that $f\in\operatorname{Diff}^1_\omega(D)$ has no topological horseshoe, and fix an identity isotopy $I$ of $f$. If $a_I^\infty$ is nonconstant, then for every integer $N\geq1$, the mean actions of interior periodic orbits of least period greater than $N$ are dense in $a_I^\infty(D)$. In particular, for each $c\in a_I^\infty(D)$, there is a sequence of interior periodic points $p_k$ such that
\[
 a_I^\infty(p_k)\longrightarrow c \qquad\text{and}\qquad \operatorname{per}_f(p_k)\longrightarrow\infty.
\]
\end{proposition}

\begin{proof}
Fix $N\geq1$. Every open subinterval of $a_I^\infty(D)$ contains a smaller open interval disjoint from $\mathcal S_{\leq N}(I)$, since this set is closed and has empty interior. By Proposition~\ref{prop:periodic-density}, the smaller interval contains the mean action of an interior periodic orbit. The orbit has least period greater than $N$, since its mean action lies outside $\mathcal S_{\leq N}(I)$. These mean actions are therefore dense in the interior of $a_I^\infty(D)$ and hence in the entire nondegenerate closed interval. For any $c$ in this interval, take $N=k$ and choose an interior periodic point $p_k$ of least period greater than $k$ with $|a_I^\infty(p_k)-c|<1/k$.
\end{proof}

This completes the proof of Theorem~\ref{thm:periodic-approximation}.

\section{Entropy and nonconvergence of action averages}
\label{sec:entropy-nonconvergence}

We first consider an interior hyperbolic full-shift horseshoe $\Lambda$ for $f\in\operatorname{Diff}^1_\omega(D)$. Recall that $\Lambda\subset\operatorname{int}D$ is a compact, locally maximal, uniformly hyperbolic set for some iterate $f^m$, $m\ge1$, and that $f^m|_\Lambda$ is conjugate to the two-sided full shift on at least two symbols. We write $E_I$ for the set of points in $D$ at which the action averages $A_{I,n}$ converge. We show that $a_I^\infty$ is nowhere continuous on $E_I\cap\Lambda$ and that the action averages fail to converge at some point of $\Lambda$. We then use the latter conclusion to prove Theorem~\ref{thm:entropy-convergence}.

\begin{lemma}\label{lem:horseshoe-periodic-actions}
Every interior hyperbolic full-shift horseshoe $\Lambda$ for $f\in\operatorname{Diff}^1_\omega(D)$ contains two periodic points $p,q$ of $f$ with $a_I^\infty(p)\ne a_I^\infty(q)$.
\end{lemma}

\begin{proof}
Choose $m\ge1$ so that $f^m|_\Lambda$ is conjugate to the full shift, and write $g=f^m$. Since $a_m=\sum_{j=0}^{m-1}a_I\circ f^j$, grouping the iterates of $f$ into blocks of length $m$ gives
\[
 A_{I,mN}(x)=\frac{1}{mN}\sum_{k=0}^{N-1}a_m(g^k x) \qquad (x\in D,\ N\ge1).
\]
At a $g$-periodic point, taking $N$ to be a period shows that its mean action for $f$ is its $g$-orbit average of $a_m$ divided by $m$. It therefore suffices to find two $g$-periodic orbits in $\Lambda$ with different averages of $a_m$.

Suppose that $a_m$ has the same average $c$ on every $g$-periodic orbit in $\Lambda$. Then $a_m-c$ sums to zero on each such orbit. Since $\Lambda$ is a transitive locally maximal hyperbolic set for $g$ and $a_m|_\Lambda$ is Lipschitz, the Liv\v{s}ic theorem~\cite[Theorem~19.2.1]{KH95} gives a H\"older continuous function $u:\Lambda\to\mathbb R$ satisfying
\begin{equation}\label{eq:horseshoe-action-coboundary}
 a_m-c=u\circ g-u\quad\text{on }\Lambda.
\end{equation}

Let $\ell$ be a local stable or unstable arc from $z$ to $z'$, with both endpoints in $\Lambda$. Integrating $\mathrm{d}a_m=g^*\lambda-\lambda$ along $\ell$ and using \eqref{eq:horseshoe-action-coboundary}, we obtain
\[
 \int_{g (\ell)}\lambda-\int_\ell\lambda=a_m(z')-a_m(z)=\bigl(u(gz')-u(gz)\bigr)-\bigl(u(z')-u(z)\bigr).
\]
Thus the difference $\int_\ell\lambda-\bigl(u(z')-u(z)\bigr)$ is invariant under iteration by $g$. A stable arc shrinks to zero length under forward iteration, and an unstable arc does so under backward iteration. In the corresponding direction the integral tends to zero, and so does the endpoint difference by continuity of $u$. Hence
\begin{equation}\label{eq:horseshoe-arc-transfer}
 \int_\ell\lambda=u(z')-u(z).
\end{equation}

We now construct a rectangle whose four vertices lie in $\Lambda$. Choose two symbols, $0$ and $1$, and fix a central block long enough  that all sequences agreeing on this block code points in a single local product chart. Extend the block in each direction by either all $0$'s or all $1$'s. This gives four points of $\Lambda$. The two points with the same future lie on the same local stable curve, since their codes continue to agree on a central block of the same length under every forward shift. The two choices of future give distinct stable curves because their forward orbits converge to different fixed points. Similarly, the two choices of past give distinct local unstable curves. The arcs joining the four points along these curves bound a rectangle $R$ of positive area.

Orient the boundary of $R$ positively. By the preceding identity~\eqref{eq:horseshoe-arc-transfer}, the integral of $\lambda$ along each edge equals the value of $u$ at its terminal vertex minus its value at its initial vertex. These differences cancel when we sum over the four edges. Since $\mathrm{d}\lambda=\omega$, Stokes' theorem gives the contradiction
\[
 0=\int_{\partial R}\lambda=\int_R\omega>0. \qedhere
\]
\end{proof}

We now consider the continuity of the asymptotic mean action $a_I^\infty$ on $E_I\cap\Lambda$.

\begin{corollary}
For every interior hyperbolic full-shift horseshoe $\Lambda$ for $f\in\operatorname{Diff}^1_\omega(D)$, the restriction of $a_I^\infty$ to $E_I\cap\Lambda$ is nowhere continuous.
\end{corollary}

\begin{proof}
By Lemma~\ref{lem:horseshoe-periodic-actions}, there exist periodic points $p,q\in\Lambda$ with distinct mean actions. Points whose codes agree with that of $p$ at all sufficiently large indices are dense in $\Lambda$, since any finite central block can be followed by the corresponding tail of $p$. For each such point $z$, we have $\lVert f^{mn}(z)-f^{mn}(p)\rVert\to0$. Applying $f^r$ for $0\le r<m$ gives $\lVert f^n (z)-f^n (p)\rVert\to0$ as well. By continuity of $a_I$, the action averages of $z$ converge to $a_I^\infty(p)$.

Applying the same argument to $q$, we see that $a_I^\infty$ attains each of the two distinct values $a_I^\infty(p)$ and $a_I^\infty(q)$ on a dense subset of $\Lambda$. Thus both values occur in every neighborhood of every point of $E_I\cap\Lambda$, so the restriction of $a_I^\infty$ to $E_I\cap\Lambda$ is nowhere continuous.
\end{proof}

We now construct a single orbit whose action averages have both periodic mean actions as subsequential limits.

\begin{proposition}\label{prop:hyperbolic-historic}
Every interior hyperbolic full-shift horseshoe $\Lambda$ for $f\in\operatorname{Diff}^1_\omega(D)$ contains a point $z$ at which the action averages $A_{I,n}(z)$ fail to converge.
\end{proposition}

\begin{proof}
By Lemma~\ref{lem:horseshoe-periodic-actions}, there exist periodic points $p,q\in\Lambda$ with $a_I^\infty(p)<a_I^\infty(q)$. In every nonempty open subset of $\Lambda$, the asymptotic mean action takes both values $a_I^\infty(p)$ and $a_I^\infty(q)$, since any finite central block can be extended to a code that agrees with the code of either \(p\) or \(q\) at all sufficiently large indices.

The cylinders defined by fixing finitely many symbols form a basis of compact open sets for the topology of $\Lambda$. Start with $C_0=\Lambda$ and $n_0=0$. At step $j\ge1$, choose $z_j\in C_{j-1}$ with $a_I^\infty(z_j)=a_I^\infty(p)$ if $j$ is odd and $a_I^\infty(z_j)=a_I^\infty(q)$ if $j$ is even. Choose $n_j>n_{j-1}$ so that $|A_{I,n_j}(z_j)-a_I^\infty(z_j)|<1/j$. By continuity of $A_{I,n_j}$, there is a cylinder $C_j\subset C_{j-1}$ containing $z_j$ such that $|A_{I,n_j}(z)-a_I^\infty(z_j)|<1/j$ for every $z\in C_j$.

By compactness, choose $z\in\bigcap_{j\ge1}C_j$. Then $A_{I,n_j}(z)$ tends to $a_I^\infty(p)$ along odd $j$ and to $a_I^\infty(q)$ along even $j$. Since these values differ, $A_{I,n}(z)$ does not converge.
\end{proof}

We now return to Theorem~\ref{thm:entropy-convergence}.
\begin{proof}[Proof of Theorem~\ref{thm:entropy-convergence}]
A map with zero topological entropy has no topological horseshoe~\cite[Introduction]{LCT19}. In the absence of a topological horseshoe, Theorem~\ref{thm:main} gives uniform convergence of the action averages on $D$, and hence convergence at every point of $D$. This proves $(1)\Rightarrow(2)\Rightarrow(3)\Rightarrow(4)$.

It remains to prove $(4)\Rightarrow(1)$. Suppose, for a contradiction, that  $h_{\mathrm{top}}(f)>0$. By Katok's theorem~\cite[Corollary~(4.3)]{Kat80}, applied to the disk as in~\cite[Section~3]{ABGM93}, $f$ has a hyperbolic periodic point with a transverse homoclinic point. The Smale--Birkhoff homoclinic theorem then gives an iterate $g=f^r$ with a locally maximal hyperbolic horseshoe $\Lambda_0\subset D$ on which $g$ is conjugate to the full two-shift via $\pi:\Sigma_2\to\Lambda_0$. Since the circle map $g|_{\partial D}$ has zero entropy, $B=\pi^{-1}(\Lambda_0\cap\partial D)$ is a proper closed invariant subset of $\Sigma_2$.

To apply Proposition~\ref{prop:hyperbolic-historic}, we need a horseshoe contained in $\operatorname{int}D$. Choose a finite word $w$ that does not occur in $B$. Appending the symbols $0$ and $1$ of the full two-shift to $w$ gives the words $w0$ and $w1$, both of length $L=|w|+1$. Let $C=[w0]\cup[w1]$, where both cylinders start at position zero. The set $K=\bigcap_{j\in\mathbb Z}\sigma^{-jL}(C)$ consists of all concatenations of $w0$ and $w1$ with blocks starting at multiples of $L$. Its image $\Lambda=\pi(K)\subset\operatorname{int}D$ inherits uniform hyperbolicity, and $g^L|_\Lambda$ is conjugate to the full two-shift. Take an isolating neighborhood $U$ of $\Lambda_0$ for $g$ and an open set $W$ with $W\cap\Lambda_0=\pi(C)$. Then $W\cap\bigcap_{i=0}^{L-1}g^{-i}(U)$ isolates $\Lambda$ for $g^L=f^{rL}$.

Proposition~\ref{prop:hyperbolic-historic} now gives a point $z\in\Lambda$ at which the action averages fail to converge, contradicting (4).
\end{proof}

\appendix

\section{Construction of a transverse isotopy using generating functions}\label{sec:transverse-isotopy}

In this section, we construct an identity isotopy of a compactly supported $C^1$ area-preserving diffeomorphism $F$ of the plane. Every nonconstant isotopy trajectory is positively transverse to an oriented singular foliation after its constant segments are collapsed. We follow the generating-function construction of Le Calvez for torus diffeomorphisms~\cite{LC99}. His method carries over to our planar case. In his paper, the torus diffeomorphisms are isotopic to the identity, so their lifts commute with integer translations, while in our paper the maps \(F_i\) in the decomposition of \(F\) are all equal to the identity outside a common disk \(B_R=\{z\in\mathbb{R}^2:|z|<R\}\). The twist inequalities give the same cone estimates, and the exterior equilibria provide common fixed points for the graphs used in the compactness argument. To make the paper self-contained, we will give a simplified proof for the planar case.

\subsection{The invariant plane and the transverse isotopy}

We fix a decomposition of $F$
\[
 F=F_{n-1}\circ\cdots\circ F_0,\qquad n\ge2,
\]
where the $F_i$ are $C^1$ area-preserving diffeomorphisms that are the identity outside $B_R$ and satisfy
\[
 \|DF_i-\mathrm{Id}\|_\infty\le\frac14 \qquad(0\le i<n).
\]
Here \(\|\cdot\|_\infty\) denotes the supremum of the pointwise Euclidean operator norms.

With the fixed shear $\mathsf A(x,y)=(x+y,y)$, decompose each $F_i$ as
\[
 F_i=(F_i\mathsf A^{-1})\mathsf A.
\]
This gives the alternating twist decomposition
\[
 F=f_{N-1}\circ\cdots\circ f_0,\qquad f_{2i}=\mathsf A,\quad f_{2i+1}=F_i\mathsf A^{-1}, \qquad N=2n\ge4.
\]
We keep this alternating decomposition fixed in the appendix.

The maps $f_{2i}$ and $f_{2i+1}$ are global positive and negative twist maps, respectively. Since they preserve area, each $f_i$ admits a global $C^2$ generating function $g_i:\mathbb R^2\to\mathbb R$ such that
\[
 f_i(x,y)=(x',y')\quad\Longleftrightarrow\quad y=-\partial_1g_i(x,x'),\qquad y'=\partial_2g_i(x,x').
\]
The twist and derivative bounds give a common bound for the second derivatives of the generating functions $g_i$. In particular,
\[
 0<c_0\le(-1)^{i+1}\partial_{12}g_i\le C_0.
\]
The bound \(1/4\) and the fixed shear \(\mathsf A\) determine a choice of \(c_0,C_0\) that works for every decomposition and every \(N\).

Let
\[
 E=\left\{\mathbf{x}=(x_i)_{i\in\mathbb Z}\in\mathbb R^{\mathbb Z}: x_{i+N}=x_i\text{ for all }i\in\mathbb Z\right\} \cong\mathbb R^{2n}
 \]
 be the vector space of $N$-periodic real sequences. We identify \(E\) with \(\mathbb R^N\) by \(\mathbf{x}\mapsto(x_0,\ldots,x_{N-1})\) and equip it with the Euclidean inner product and norm. For the rest of this section, indices that label positions in the alternating twist decomposition are taken modulo \(N\). The generating functions $g_i$ determine $G:E\to\mathbb R$ by
\[
 G(\mathbf{x})=\sum_{i=0}^{N-1}g_i(x_i,x_{i+1}).
\]
Then $G$ is $C^2$, and its gradient $\xi=\nabla G$ satisfies
\[
 \xi_i(\mathbf{x})=\frac{\partial G}{\partial x_i}(\mathbf{x}) =\partial_2g_{i-1}(x_{i-1},x_i)+\partial_1g_i(x_i,x_{i+1}).
\]
For each \(\mathbf{x}\in E\), the matrix \(D\xi(\mathbf{x})\) is cyclic tridiagonal. Increasing \(C_0\) if necessary, we obtain the following bounds for every \(i\)
\begin{equation}\label{eq:jacobian-bounds}
 c_0 \le (-1)^i\partial_{i-1}\xi_i \le C_0, \qquad  c_0 \le (-1)^{i+1}\partial_{i+1}\xi_i \le C_0, \qquad |\partial_i\xi_i| \le C_0.
\end{equation}
 Hence \(\|D\xi\|_\infty\le 3C_0\). The vector field \(\xi\) is therefore globally Lipschitz and has a complete flow, which we denote by \(\varphi^t\).

Define the linear vector field $\xi^*$ on $E$ by
\[
 \xi_i^*(\mathbf{x})=(-1)^i(x_{i-1}-x_{i+1}).
\]
Its derivative $D\xi^*$ is the constant symmetric matrix determined by
\[
 (D\xi^*\mathbf{v})_i=(-1)^i(v_{i-1}-v_{i+1}).
\]
Its kernel is the two-dimensional plane
\[
 E_0^*:=\ker D\xi^*=\{\mathbf{x}\in E:x_{i+2}=x_i\text{ for all }i\}.
\]
For $(x,y)\in\mathbb R^2$, let
\[
 \iota(x,y)=(x,x+y,x,x+y,\ldots)\in E_0^*.
\]
Let \(Z_0:=\bigcap_{i=0}^{n-1}\operatorname{Fix}(F_i)\) be the set of common fixed points of the maps \(F_i\), and denote the zero set of \(\xi\) by \(\operatorname{Sing}(\xi)\). For \(p=(x,y)\in Z_0\), the map \(f_{2i}\) sends \(p\) to \(\mathsf A p=(x+y,y)\), and \(f_{2i+1}\) sends it back to \(p\). The generating-function equations give \(\partial_2g_{i-1}=-\partial_1g_i=y\) at every index \(i\), so \(\xi(\iota(p))=0\). Hence
\begin{equation}\label{eq:common-equilibria}
 \mathcal Z_0:=\iota(Z_0) \subset E_0^*\cap\operatorname{Sing}(\xi).
\end{equation}
Since every \(F_i\) is the identity outside \(B_R\), we have \(\mathbb R^2\setminus B_R\subset Z_0\) and hence \(\iota(\mathbb R^2\setminus B_R)\subset\mathcal Z_0\).

For $\mathbf{x}$ with $x_i\ne0$ for every $i$, define
\[
 L(\mathbf{x})=\frac14\sum_{i=0}^{N-1}(-1)^i\operatorname{sgn}(x_i) \operatorname{sgn}(x_{i+1}).
\]
Geometrically, \(L(\mathbf{x})\) is the winding number about the origin of the closed polygonal curve obtained by following \((x_{2i},x_{2i+1})\to(x_{2i+2},x_{2i+1})\to(x_{2i+2},x_{2i+3})\) for \(i=0,\ldots,n-1\), alternating horizontal and vertical segments. The function \(L\) extends continuously to the open set
\[
 W=\{\mathbf{x}\in E:\text{for every }i,\ x_i=0\Longrightarrow x_{i-1}x_{i+1}>0\}.
\]
Let $W_k=L^{-1}(k)$ on $W$, for $k\in\mathbb Z$. In particular, \(W_0\) is the zero level of \(L\).

We seek a plane invariant under the gradient flow whose nonzero secants belong to \(W_0\) and on which each pair of adjacent coordinates gives a global chart. For \(0\le i<N\), let \(r_i\colon E\to\mathbb R^2\) denote the adjacent-coordinate projection given by \(r_i(\mathbf{x})=(x_i,x_{i+1})\).

\begin{theorem}
\label{thm:invariant-plane}
There exists a closed embedded \(C^1\) plane \(\mathcal P\subset E\) that contains \(\mathcal Z_0\) and is invariant under the gradient flow \((\varphi^t)_{t\in\mathbb R}\). This plane has the following two properties.
\begin{enumerate}
\item For any distinct \(\mathbf{x},\mathbf{x}'\in\mathcal P\), we have \(\mathbf{x}'-\mathbf{x}\in W_0\).
\item Each \(r_i\) restricts to a bi-Lipschitz \(C^1\) diffeomorphism from \(\mathcal P\) onto \(\mathbb R^2\).
\end{enumerate}
\end{theorem}

For readability, we defer the proof of Theorem~\ref{thm:invariant-plane} to Section~\ref{sec:invariant-plane-proof} and turn first to the construction of the transverse isotopy.

Since \(\mathcal P\) is invariant under the gradient flow, we may restrict the flow to \(\mathcal P\). To describe it in planar coordinates, define
\[
 Q_i(\mathbf{x})=(x_i,-\partial_1g_i(x_i,x_{i+1}))\qquad(\mathbf{x}\in\mathcal P).
\]
By Theorem~\ref{thm:invariant-plane}(2) and the twist bounds, each \(Q_i\) is a global \(C^1\) bi-Lipschitz diffeomorphism onto \(\mathbb R^2\). In the coordinates defined by \(Q_0\), the restricted flow and its vector field are
\[
 \bar\varphi^t=Q_0\varphi^t|_{\mathcal P}Q_0^{-1},\qquad \bar\xi=(DQ_0\cdot\xi)Q_0^{-1}.
\]
The projected flow is complete, and the map \((t,z)\mapsto\bar\varphi^t(z)\) is \(C^1\) on \(\mathbb R\times\mathbb R^2\). Its generator \(\bar\xi\) is therefore continuous. The singular set \(Z=Q_0(\mathcal P\cap\operatorname{Sing}(\xi))\) is closed and contains \(Q_0(\mathcal Z_0)=Z_0\). The regular orbits of \(\bar\varphi^t\) form a foliation of \(\mathbb R^2\setminus Z\). The function \(G\circ Q_0^{-1}\) increases strictly along every regular orbit. Set \(\Psi_i=Q_i\circ Q_0^{-1}\).

\begin{proposition}\label{prop:transverse-isotopy}
There exist an identity isotopy $I=(h_t)_{t\in[0,1]}$ of $F$ in $\operatorname{Diff}^1(\mathbb R^2)$, continuous in the $C^1$ topology, and a subdivision of $[0,1]$ into $N$ subintervals with the following properties.
\begin{enumerate}
\item The fixed point set of the isotopy is \(\displaystyle Z=\bigcap_{t\in[0,1]}\operatorname{Fix}(h_t). \) Since $\mathbb R^2\setminus B_R\subset Z_0\subset Z$, each $h_t$ fixes $Z_0$ pointwise and is the identity outside $B_R$.
\item For every $z\notin Z$, the trajectory $t\mapsto h_t(z)$ is nonconstant. On the $i$-th subinterval, its first coordinate in the chart $\Psi_i$ is constant, while its second coordinate is either constant or strictly monotone in time. Every nonconstant segment crosses the leaves oriented by $-\bar\xi$ from left to right.
\end{enumerate}
\end{proposition}

\begin{proof}
To construct the \(i\)-th part of the isotopy, we compare \(Q_i\) with the coordinate map
\[
 Q'_i(\mathbf{x})=(x_i,\partial_2g_{i-1}(x_{i-1},x_i)).
\]
As for \(Q_i\), Theorem~\ref{thm:invariant-plane}(2) and the twist bounds imply that \(Q'_i\) is a global \(C^1\) bi-Lipschitz diffeomorphism. By the construction of the generating functions and the gradient vector field \(\xi\), we have
\[
 f_i\bigl(Q_i(\mathbf{x})\bigr)=Q'_{i+1}(\mathbf{x}),\qquad Q'_i(\mathbf{x})-Q_i(\mathbf{x})=(0,\xi_i(\mathbf{x})).
\]
For any \(\mathbf{x}\in\mathcal P\),  \(Q_i(\mathbf{x})\) and \(Q_i'(\mathbf{x})\) have the same first coordinate. Thus the plane diffeomorphism \(Q_i'Q_i^{-1}\) maps each vertical line homeomorphically onto itself and has the form
\[
 Q'_iQ_i^{-1}(x,y)=(x,c_i(x,y)).
\]
For \(|z|\ge R\), both \(Q_i\) and \(Q_i'\) send \(\iota(z)\) to \(z\) if \(i\) is even and to \(\mathsf A z\) if \(i\) is odd. Thus \(\Psi_i\) preserves orientation, since outside \(B_R\) it agrees with either the identity or the shear \(\mathsf A\). The map \(Q_i'Q_i^{-1}\) is the identity outside \(B_R\) for even \(i\) and outside \(\mathsf A(B_R)\) for odd \(i\), so its Jacobian determinant equals \(1\) outside a sufficiently large disk. This determinant is continuous and nowhere zero on \(\mathbb R^2\), so \(\partial_y c_i=\det D(Q_i'Q_i^{-1})>0\) everywhere. The global Lipschitz bounds for \(Q_i'Q_i^{-1}\) and its inverse give
\[
 0<m_i\le\partial_yc_i\le M_i<\infty.
\]

For $0\le s\le1$, let
\[
 b_{i,s}(x,y)=(x,(1-s)y+s\,c_i(x,y)),\qquad h_{i,s}=\Psi_i^{-1}b_{i,s}\Psi_i.
\]
On each vertical line the derivative of the second component of $b_{i,s}$ is at least $\min\{1,m_i\}>0$. Thus $b_{i,s}$ is a global $C^1$ diffeomorphism. For \(z\in Z\), the point \(\mathbf{x}=Q_0^{-1}(z)\) satisfies \(\xi(\mathbf{x})=0\), so \(Q_i'(\mathbf{x})=Q_i(\mathbf{x})=\Psi_i(z)\). The vertical segment starting at \(\Psi_i(z)\) therefore reduces to a point, and \(h_{i,s}(z)=z\) for every \(s\in[0,1]\).

We concatenate the paths \(s\mapsto h_{i,s}\) in order to obtain the isotopy \(I=(h_t)_{t\in[0,1]}\). Starting with \(h_0=\mathrm{id}\), we define \(h_t\) successively on the \(N\) subintervals by
\[
 h_{(i-1+s)/N}=h_{i,s}\circ h_{(i-1)/N},\qquad 0\le s\le1,\quad i=1,\ldots,N.
\]
Since \(h_{i,0}=\mathrm{id}\), the definitions agree at each common endpoint. At \(s=1\), the identity \(Q_i'=f_{i-1}\circ Q_{i-1}\) gives \(h_{i,1}=\Psi_i^{-1}\circ f_{i-1}\circ \Psi_{i-1}\). Since \(\Psi_0=\Psi_N=\mathrm{id}\), composing these maps gives \(h_1=f_{N-1}\circ\cdots\circ f_0=F\).

By the construction of \(b_{i,s}\), \(h_t(z)=z\) for every \(t\in[0,1]\) if and only if \(\xi_i(Q_0^{-1}(z))=0\) for every \(i\), so \(Z=\bigcap_{t\in[0,1]}\operatorname{Fix}(h_t)\). On each subinterval, the interpolation formula shows that the restriction of \(h_t\) to \(\overline{B}_R\) depends continuously on \(t\) in the \(C^1\) topology. The pieces agree at their common endpoints. Since every \(h_t\) is the identity outside \(B_R\), the path is continuous in the \(C^1\) topology on \(\operatorname{Diff}^1(\mathbb R^2)\).

For a nonconstant trajectory on the \(i\)-th subinterval, denote its initial point in the coordinates \(\Psi_i\) by \((x,y)\). The trajectory is a segment parametrized by \((x,y_s)\), where \(y_s=(1-s)y+s\,c_i(x,y)\) and \(c_i(x,y)\ne y\). Since the first coordinate of \(Q_i(\mathbf{x})\) is \(x_i\), the horizontal component of \((\Psi_i)_*\bar\xi\) at \((x,y_s)\) is \(\xi_i(Q_i^{-1}(x,y_s))=c_i(x,y_s)-y_s\). Thus
\[
 \det\bigl((\Psi_i)_*\bar\xi(x,y_s),(0,\dot y_s)\bigr)=\bigl(c_i(x,y_s)-y_s\bigr)\bigl(c_i(x,y)-y\bigr).
\]
The point \(y_s\) lies between \(y\) and \(c_i(x,y)\). Since \(c_i(x,\cdot)\) is strictly increasing and \(c_i(x,y)\ne y\), the two factors have the same strict sign. Hence the determinant is positive along the whole segment. Since \(\Psi_i\) preserves orientation, the segment crosses the leaves oriented by \(-\bar\xi\) from left to right.
\end{proof}

\subsection{Proof of the invariant plane theorem}\label{sec:invariant-plane-proof}

First, we use $L$ to obtain a dominated splitting with a two-dimensional center bundle. Second, we intersect two families of graphs transversely to obtain planes tangent to this bundle. Finally, we use the gradient structure to show that one of these planes is invariant under $\varphi^t$.

For $k=-1,0$, define the closed cones by
\[
 \mathcal{C}_{\le k}=\overline{\bigcup_{j\le k}W_j},\qquad \mathcal{C}_{\ge k+1}=\overline{\bigcup_{j\ge k+1}W_j}.
\]
All closures and interiors are taken in $E$. The function $L$ is locally constant on $W$, so each cone intersects $W$ exactly in its defining linking levels. In particular,
\begin{equation}\label{eq:cone-intersection}
 \operatorname{Int}(\mathcal{C}_{\le0})\cap\operatorname{Int}(\mathcal{C}_{\ge0}) =W_0.
\end{equation}
Clearly, the left-hand side contains $W_0$. For the reverse inclusion, any $\mathbf{u}\notin W$ in both interiors admits two small perturbations with no zero coordinates and $L$-values differing by one: choose opposite signs at the neighbors of a zero coordinate and flip its sign. Both perturbations must have $L=0$, so $\mathbf{u}\in W_0$.

Along a trajectory $\mathbf{x}(t)$ of the gradient flow, a tangent vector transported by the flow satisfies $\dot{\mathbf{v}}=M(t)\mathbf{v}$ with $M(t)=D\xi(\mathbf{x}(t))$. For two distinct trajectories $\mathbf{x}(t)$ and $\mathbf{y}(t)$, their difference $\mathbf{v}(t)=\mathbf{y}(t)-\mathbf{x}(t)$ also satisfies an equation of this form, with
\[
 M(t)=\int_0^1D\xi(\mathbf{x}(t)+s(\mathbf{y}(t)-\mathbf{x}(t)))\,\mathrm{d}s.
\]
In both cases, $M(t)$ depends continuously on $t$ and is cyclic tridiagonal. It satisfies the bounds in \eqref{eq:jacobian-bounds}, since these hold for $D\xi$ and are preserved under averaging.

We use Smith's theorem~\cite[p.~347]{Smith90} in dimension $N$, with edge signs $\delta_i=(-1)^i$. His counting function becomes $N/2+2L$, and his regular set is $W$. In this notation, his theorem gives the following statement. Let $M(t)$ be a continuous cyclic tridiagonal matrix satisfying
\[
 (-1)^iM_{i,i-1}(t)>0,\qquad (-1)^{i+1}M_{i,i+1}(t)>0
\]
for every $i$ and $t$. Every nonzero solution $\mathbf{v}(t)$ of
\[
 \dot{\mathbf{v}}(t)=M(t)\mathbf{v}(t)
\]
belongs to $W$ except at isolated times. The function $L(\mathbf{v}(t))$ is nonincreasing on $\{t:\mathbf{v}(t)\in W\}$ and is constant on each connected component of this set. For every $t_0$ such that $\mathbf{v}(t_0)\notin W$,
\[
 L(\mathbf{v}(t_0+))<L(\mathbf{v}(t_0-)).
\]
As a corollary, we have the following lemma.

\begin{lemma}
\label{lem:cone-invariance}
Let $M(t)$ be continuous and cyclic tridiagonal with the strict signs above, and let $\mathbf{v}(t)$ be a nonzero solution of $\dot{\mathbf{v}}=M(t)\mathbf{v}$. For $k=-1,0$,
\[
 \begin{aligned}
 \mathbf{v}(0)\in \mathcal{C}_{\le k}\setminus\{0\} &\Longrightarrow \mathbf{v}(t)\in\operatorname{Int}(\mathcal{C}_{\le k}) &&(t>0),\\
 \mathbf{v}(0)\in \mathcal{C}_{\ge k+1}\setminus\{0\} &\Longrightarrow \mathbf{v}(t)\in\operatorname{Int}(\mathcal{C}_{\ge k+1}) &&(t<0).
 \end{aligned}
\]
\end{lemma}

\begin{proof}
If $\mathbf{v}(0)\in W$ and $L(\mathbf{v}(0))\le k$, Smith's theorem gives $L(\mathbf{v}(t))\le k$ at every positive regular time. Since these times are dense, $\mathbf{v}(t)\in\mathcal C_{\le k}$ for every $t\ge0$. By definition, $\bigcup_{j\le k}W_j$ is dense in $\mathcal C_{\le k}$, so continuous dependence on the initial point gives forward invariance of the whole cone.

Now suppose $\mathbf{v}(0)\in\mathcal C_{\le k}\setminus\{0\}$ and fix $t>0$. Choose a regular time $s\in(0,t)$. Then $\mathbf{v}(s)$ lies in the open set $\bigcup_{j\le k}W_j$. Solving the linear equation from time $s$ to time $t$ defines a linear isomorphism of $E$. It maps this open set to an open neighborhood of $\mathbf{v}(t)$. By forward invariance, this neighborhood is contained in $\mathcal C_{\le k}$.

The same argument in backward time for $\mathcal C_{\ge k+1}$ proves the second assertion.
\end{proof}

In the following Lemmas~\ref{lem:zero-blocks} and~\ref{lem:uniform-cone-margins}, we consider continuous cyclic tridiagonal matrices $M(t)$ whose entries satisfy \eqref{eq:jacobian-bounds} for every $t$. Since each row and each column has at most three nonzero entries, $\|M(t)\|\le 3C_0$.

To measure how far a solution moves from a cone boundary, we use the angle between lines. Denote by $\mathbb P(E)$ the real projective space of \(E\), i.e. the space of lines through the origin in $E$, equipped with the angle metric induced by the Euclidean inner product. For a cone $\mathcal C\subset E$, write $\mathbb P(\mathcal C)=\{[\mathbf{v}]\in\mathbb P(E):\mathbf{v}\in\mathcal C\setminus\{0\}\}$. For $k\in\{-1,0\}$, let
\[
 \Sigma_k=\partial\mathbb P(\mathcal C_{\le k}) =\partial\mathbb P(\mathcal C_{\ge k+1})
\]
denote the common boundary of the two projectivized cones.

\begin{lemma}
\label{lem:zero-blocks}
Fix $k\in\{-1,0\}$ and $[\mathbf{u}]\in\Sigma_k$. There exist $\varepsilon_u\in(0,1]$ and $d_u>0$, depending only on $[\mathbf{u}]$, $N$, $c_0$, and $C_0$, such that whenever a solution $\mathbf{v}(t)$ of $\dot{\mathbf{v}}=M(t)\mathbf{v}$ satisfies $[\mathbf{v}(s)]=[\mathbf{u}]$ at some time $s$, we have
\[
 \begin{aligned}
 \operatorname{dist}_{\mathbb P}\bigl([\mathbf{v}(s-\varepsilon_u)], \mathbb P(\mathcal C_{\le k})\bigr)&\ge d_u,\\
 \operatorname{dist}_{\mathbb P}\bigl([\mathbf{v}(s+\varepsilon_u)], \mathbb P(\mathcal C_{\ge k+1})\bigr)&\ge d_u.
 \end{aligned}
\]
\end{lemma}

\begin{proof}
Time translation preserves the bounds on $M(t)$, so we may assume $s=0$. Rescaling $\mathbf{v}$, we may also assume that $\mathbf{u}=\mathbf{v}(0)$ has unit norm. By Lemma~\ref{lem:cone-invariance}, $\mathbf{v}(-t)\notin\mathcal C_{\le k}$ and $\mathbf{v}(t)\notin\mathcal C_{\ge k+1}$ for $t>0$. We seek a time $\tau>0$ such that a ball of fixed positive radius around each of the unit vectors $\mathbf{v}(\pm\tau)/\|\mathbf{v}(\pm\tau)\|$ lies in $W$, with both the time and the radius independent of $M$.

Let $t=\sigma\tau$, where $\sigma=\pm1$ and $0\le\tau\le1$. Integrating the equation from $0$ to $\sigma\tau$ and repeatedly substituting the resulting expression for the solution under the integral gives, for every integer $d\ge0$,
\[
 \mathbf{v}(\sigma\tau)=\mathbf{u}+ \sum_{m=1}^{d}\sigma^m \int_{0<s_m<\cdots<s_1<\tau} M(\sigma s_1)\cdots M(\sigma s_m)\mathbf{u}\,\mathrm{d}s_m\cdots \mathrm{d}s_1+\mathbf{R}_{d+1}(\tau),
\]
where the sum is empty when $d=0$ and
\[
 \mathbf{R}_{d+1}(\tau) =\sigma^{d+1} \int_{0<s_{d+1}<\cdots<s_1<\tau} M(\sigma s_1)\cdots M(\sigma s_{d+1}) \mathbf{v}(\sigma s_{d+1})\,\mathrm{d}s_{d+1}\cdots \mathrm{d}s_1.
\]
The bound $\|M(t)\|\le3C_0$, Gronwall's inequality, and the volume of the ordered integration region give
\[
 \|\mathbf{R}_{d+1}(\tau)\| \le e^{3C_0}\frac{(3C_0)^{d+1}\tau^{d+1}}{(d+1)!}, \qquad d\ge0,
\]
uniformly in $M$ and $\sigma$.

If $u_i\ne0$, the leading term is $u_i$ itself, and the bound on $\mathbf{R}_1(\tau)$ controls the change in this coordinate. Now fix an index $i$ with $u_i=0$, and let $d\ge1$ be its cyclic distance from $\{j:u_j\ne0\}$. Since $M(t)$ is cyclic tridiagonal, all terms with fewer than $d$ matrices vanish at $i$, and only shortest paths contribute to the term with $d$ matrices. For each choice of $\sigma$ and each shortest path from an index $j$ with $u_j\ne0$ to $i$, the integrand has constant sign. The absolute value of this path's contribution is therefore at least
\[
 |u_j|\frac{c_0^d\tau^d}{d!}.
\]

If the shortest path to $i$ is unique, this estimate already gives a lower bound for the absolute value of the term of order $d$. There are two shortest paths to $i$ precisely when both $u_{i-d}$ and $u_{i+d}$ are nonzero. This occurs exactly when $i$ is the middle index of a maximal block of zeros of odd length. The two paths then reach $i$ from opposite sides, even if $\mathbf{u}$ has only one nonzero entry and both paths start there. Since both paths carry the same factor $\sigma^d$, whether their contributions have the same sign depends only on the signs of the starting entries and the signs of the matrix entries along the two paths, as prescribed by \eqref{eq:jacobian-bounds}. If the signs agree, the same lower bound holds for the absolute value of their sum. Only the middle indices where the two contributions have opposite signs require separate consideration.

Let $\alpha_u=\min_{u_i\ne0}|u_i|>0$. If $u_i\ne0$, take $d=0$. At every index except a middle index where the two contributions have opposite signs, the leading term has absolute value at least $\alpha_uc_0^d\tau^d/d!$. Indeed, for $d\ge1$ there is either a unique shortest path or two contributions of the same sign. To make the remainder at most half this lower bound at all such indices, it suffices to choose
\[
 0<\varepsilon_u\le \min\left\{1,\min_{0\le d\le N/2} \frac{\alpha_uc_0^d(d+1)}{2e^{3C_0}(3C_0)^{d+1}}\right\}.
\]
For $0<\tau\le\varepsilon_u$ and every such $i$, the coordinate $v_i(\sigma\tau)$ therefore has the sign of its leading term and absolute value at least $\alpha_uc_0^d\tau^d/(2d!)$. For the unit vector $\mathbf{z}=\mathbf{v}(\sigma\varepsilon_u)/\|\mathbf{v}(\sigma\varepsilon_u)\|$ and each such $i$, Gronwall's inequality gives
\[
 |z_i|\ge b_u:=\min_{0\le d\le N/2} \frac{\alpha_uc_0^d\varepsilon_u^d}{2e^{3C_0}d!}>0.
\]
For fixed $\mathbf{u}$, the same $\varepsilon_u$ and $b_u$ work for every such $M$ in both time directions.

It remains to check the middle indices where the two shortest-path contributions may cancel. By the definition of $W$, it suffices to show that, at time $\sigma\varepsilon_u$, the two coordinates adjacent to each such middle index are both positive or both negative. At such a middle index $i$, each neighbor has a unique shorter path. The two contributions at $i$ are obtained by multiplying the corresponding leading terms at its neighbors by $\sigma M_{i,i-1}$ and $\sigma M_{i,i+1}$, respectively, and integrating. These multipliers have opposite signs. Since the two contributions at $i$ also have opposite signs, the leading terms at its neighbors have the same sign. By the preceding estimate, $z_{i-1}$ and $z_{i+1}$ have the same sign and both have absolute value at least $b_u$.

To obtain the lower bound on the projective distance, we first show that
\[
 B(\mathbf{z},b_u/2)\subset W.
\]
Indeed, suppose that $\|\mathbf{w}-\mathbf{z}\|<b_u/2$. At every index $i$ for which $|z_i|\ge b_u$, the coordinate $w_i$ has the same sign as $z_i$ and satisfies $|w_i|>b_u/2$. Each initial zero block can therefore contain a zero of $\mathbf{w}$ only at its middle index, where the two neighbors have the same nonzero sign. Thus $\mathbf{w}\in W$.

Since $L$ is locally constant on $W$, it is constant on this ball. Each closed cone intersects $W$ exactly in its defining linking levels, so the ball lies outside the same cone as $\mathbf{z}$: $\mathcal C_{\le k}$ for $\sigma=-1$ and $\mathcal C_{\ge k+1}$ for $\sigma=1$. Since the cone is invariant under scaling and sign reversal, each of its projective directions has a unit representative $\mathbf{w}$ in the cone whose angle with $\mathbf{z}$ equals the projective angle $\theta$. As $\mathbf{w}$ lies outside $B(\mathbf{z},b_u/2)$, we have $b_u/2\le \|\mathbf{w}-\mathbf{z}\|=2\sin(\theta/2)\le\theta$, so we may take $d_u=b_u/2$.
\end{proof}

In Lemma~\ref{lem:zero-blocks}, the time $\varepsilon_u$ and the distance bound $d_u$ may depend on the boundary direction $[\mathbf{u}]\in\Sigma_k$. We now use the compactness of $\Sigma_k$ and the cone invariance from Lemma~\ref{lem:cone-invariance} to obtain a uniform estimate after one unit of time.

\begin{lemma}
\label{lem:uniform-cone-margins}
There exists $\eta_0=\eta_0(N,c_0,C_0)>0$ such that, for every $M(t)$ as above, every nonzero solution $\mathbf{v}(t)$ of $\dot{\mathbf{v}}=M(t)\mathbf{v}$, and each $k\in\{-1,0\}$,
\[
 \begin{aligned}
 \mathbf{v}(0)\in\mathcal{C}_{\le k} &\quad\Longrightarrow\quad \operatorname{dist}_{\mathbb P}\bigl([\mathbf{v}(1)],\Sigma_k\bigr)\ge\eta_0,\\
 \mathbf{v}(0)\in\mathcal{C}_{\ge k+1} &\quad\Longrightarrow\quad \operatorname{dist}_{\mathbb P}\bigl([\mathbf{v}(-1)],\Sigma_k\bigr)\ge\eta_0.
 \end{aligned}
\]
\end{lemma}

\begin{proof}
Fix $k\in\{-1,0\}$. We first prove the estimate for $\mathcal C_{\le k}$. The common boundary $\Sigma_k$ is a closed subset of the finite-dimensional projective space $\mathbb P(E)$, hence compact. For every solution, Gronwall's inequality gives
\[
 e^{-3C_0|t-s|}\|\mathbf{v}(s)\|\le\|\mathbf{v}(t)\| \le e^{3C_0|t-s|}\|\mathbf{v}(s)\|.
\]
Linear dependence on initial values gives the corresponding bound on lengths of curves of normalized directions, hence on projective distance. For any two nonzero solutions $\mathbf{v},\mathbf{w}$ of the same equation,
\[
 \operatorname{dist}_{\mathbb P}([\mathbf{v}(t)],[\mathbf{w}(t)]) \le e^{6C_0|t-s|} \operatorname{dist}_{\mathbb P}([\mathbf{v}(s)],[\mathbf{w}(s)]).
\]
For each $[\mathbf{u}]\in\Sigma_k$, let $U_u$ be the projective ball about $[\mathbf{u}]$ of radius $\tfrac12 d_u e^{-6C_0}$, where $\varepsilon_u$ and $d_u$ are given by Lemma~\ref{lem:zero-blocks}. Since $\varepsilon_u\le1$, the angle estimate gives
\[
 [\mathbf{v}(s)]\in U_u \quad\Longrightarrow\quad \operatorname{dist}_{\mathbb P}\bigl([\mathbf{v}(s-\varepsilon_u)],\mathbb P(\mathcal C_{\le k})\bigr)\ge d_u/2.
\]
By compactness of $\Sigma_k$, finitely many of these balls cover $\Sigma_k$, and their union contains its $\delta_k$-neighborhood for some $\delta_k>0$.

To bound the distance from $[\mathbf{v}(1)]$ to $\Sigma_k$, we apply the preceding estimate backward from time $1$. Suppose $\mathbf{v}(0)\in\mathcal C_{\le k}\setminus\{0\}$. If $[\mathbf{v}(1)]$ were within distance $\delta_k$ of $\Sigma_k$, it would lie in one of the balls $U_u$. Taking $s=1$ in the estimate would then give $\mathbf{v}(1-\varepsilon_u)\notin\mathcal C_{\le k}$. Since $1-\varepsilon_u\in[0,1]$, this contradicts the forward invariance of $\mathcal C_{\le k}$ in Lemma~\ref{lem:cone-invariance}. Thus $\operatorname{dist}_{\mathbb P}([\mathbf{v}(1)],\Sigma_k)\ge\delta_k$. Taking $\eta_0=\min\{\delta_{-1},\delta_0\}$ proves the first estimate for both values of $k$.

 For the second estimate, we use the same balls, apply the forward-time bound of Lemma~\ref{lem:zero-blocks} at time $-1$, and invoke the backward invariance of $\mathcal C_{\ge k+1}$ from Lemma~\ref{lem:cone-invariance}.
\end{proof}

 To construct the invariant splitting of the tangent flow, we start with the spectral subspaces of the linear vector field $\xi^*$. Le Calvez's ordering of these subspaces by linking number~\cite[Lemmas~3.2.2--3.2.3]{LC99} gives the orthogonal splitting
\[
 E=\bigoplus_{j=-\lfloor n/2\rfloor}^{\lfloor n/2\rfloor}E_j^*, \qquad E_j^*\setminus\{0\}\subset W_j .
\]
Each $E_j^*$ is invariant under $D\xi^*$. Each has dimension two, except that the two endpoint summands have dimension one when $n$ is even. Let
\[
 E_-^*=\bigoplus_{j<0}E_j^*,\qquad E_+^*=\bigoplus_{j>0}E_j^* .
\]
This gives the orthogonal splitting
\[
 E=E_-^*\oplus E_0^*\oplus E_+^* .
\]
Here $E_-^*$ and $E_+^*$ are the positive and negative spectral subspaces of $D\xi^*$, respectively, and $E_0^*=\ker D\xi^*$. The three summands have dimensions $n-1$, $2$, and $n-1$, in that order.

For $k\in\{-1,0\}$, write
\[
 E_{\le k}^*=\bigoplus_{j\le k}E_j^*,\qquad E_{\ge k+1}^*=\bigoplus_{j\ge k+1}E_j^* ,
\]
where the sums run over $|j|\le\lfloor n/2\rfloor$. By Le Calvez's characterization of these partial sums, we have
\[
 E_{\le k}^*\setminus\{0\}\subset\operatorname{Int}(\mathcal C_{\le k}),\qquad E_{\ge k+1}^*\setminus\{0\}\subset\operatorname{Int}(\mathcal C_{\ge k+1}).
\]

We now use these spectral subspaces and the uniform cone estimates of Lemma~\ref{lem:uniform-cone-margins} to construct a dominated splitting for the tangent flow.

\begin{lemma}
\label{lem:dominated-splitting}
The tangent flow has a continuous invariant splitting
\[
 E=E_-(\mathbf{x})\oplus E_0(\mathbf{x})\oplus E_+(\mathbf{x}),\qquad \mathbf{x}\in E,
\]
with
\[
 \dim E_-(\mathbf{x})=\dim E_+(\mathbf{x})=n-1,\qquad \dim E_0(\mathbf{x})=2.
\]
At each $\mathbf{x}\in E$, the subspace $E_-(\mathbf{x})$ (respectively, $E_+(\mathbf{x})$, $E_-(\mathbf{x})\oplus E_0(\mathbf{x})$, and $E_0(\mathbf{x})\oplus E_+(\mathbf{x})$) consists precisely of the vectors whose entire tangent orbits lie in $\mathcal C_{\le -1}$ (respectively, $\mathcal C_{\ge 1}$, $\mathcal C_{\le 0}$, and $\mathcal C_{\ge 0}$).

Moreover, there are constants $C>0$ and $0<\kappa<1$, depending only on the fixed decomposition, such that
\[
 \frac{\|D(\varphi^t)_{\mathbf{x}}|_{E_0(\mathbf{x})}\|}{m(D(\varphi^t)_{\mathbf{x}}|_{E_-(\mathbf{x})})}\le C\kappa^t,\qquad \frac{\|D(\varphi^t)_{\mathbf{x}}|_{E_+(\mathbf{x})}\|}{m(D(\varphi^t)_{\mathbf{x}}|_{E_0(\mathbf{x})})}\le C\kappa^t \qquad(\mathbf{x}\in E,\ t\ge0),
\]
where $m(B)=\inf_{\|\mathbf{v}\|=1}\|B\mathbf{v}\|$ denotes the conorm.
\end{lemma}

\begin{proof}
For each $k\in\{-1,0\}$, we first construct two complementary subspaces and use the angle bound from Lemma~\ref{lem:uniform-cone-margins} to prove that one dominates the other. We then combine the two splittings to obtain $E_-$, $E_0$, and $E_+$.

Fix $\mathbf{x}\in E$ and $k\in\{-1,0\}$. For integers $j\ge1$, let
\[
\begin{aligned}
U^{(j)}&=D(\varphi^j)_{\varphi^{-j}(\mathbf{x})}E_{\le k}^*,\\
V^{(j)}&=D(\varphi^{-j})_{\varphi^j(\mathbf{x})}E_{\ge k+1}^*.
\end{aligned}
\]
Thus $U^{(j)}$ is obtained by transporting $E_{\le k}^*$ forward to $\mathbf{x}$, and $V^{(j)}$ by transporting $E_{\ge k+1}^*$ backward to the same point. By compactness of the two Grassmannians, we may take a common subsequence along which $U^{(j)}\to U$ and $V^{(j)}\to V$, with $\dim U=\dim E_{\le k}^*$ and $\dim V=\dim E_{\ge k+1}^*$. For every fixed $t\in\mathbb R$,
\[
\begin{aligned}
D(\varphi^t)_{\mathbf{x}}U^{(j)} &=D(\varphi^{j+t})_{\varphi^{-j}(\mathbf{x})}E_{\le k}^*,\\
D(\varphi^t)_{\mathbf{x}}V^{(j)} &=D(\varphi^{t-j})_{\varphi^j(\mathbf{x})}E_{\ge k+1}^*.
\end{aligned}
\]
For large $j$, the times $j+t$ and $t-j$ have opposite signs. Cone invariance and closedness therefore give
\[
D(\varphi^t)_{\mathbf{x}}U\subset\mathcal C_{\le k},\qquad D(\varphi^t)_{\mathbf{x}}V\subset\mathcal C_{\ge k+1} \quad(t\in\mathbb R).
\]
Applying Lemma~\ref{lem:cone-invariance} from times $-1$ and $1$ shows that the nonzero vectors of $U$ and $V$ lie in the disjoint cone interiors. Since their dimensions add to $N$, we have $E=U\oplus V$.

We next compare any unit vectors $\mathbf{u},\mathbf{w}$ whose entire tangent orbits lie in $\mathcal C_{\le k}$ and $\mathcal C_{\ge k+1}$, respectively. For $t\in\mathbb R$, write
\[
\mathbf{u}(t)=D(\varphi^t)_{\mathbf{x}}\mathbf{u},\qquad \mathbf{w}(t)=D(\varphi^t)_{\mathbf{x}}\mathbf{w}.
\]
The directions $[\mathbf{u}(t)]$ and $[\mathbf{w}(t)]$ lie in opposite cone interiors. By Lemma~\ref{lem:uniform-cone-margins}, each is at projective distance at least $\eta_0$ from $\Sigma_k$. Hence their projective angle is at least $\eta_0$.

To compare the lengths of $\mathbf{u}(t)$ and $\mathbf{w}(t)$, consider the arc $\ell_t(s)=[\mathbf{u}(t)+e^s \mathbf{w}(t)]$, $s\in\mathbb R$, and let $s_t$ be the first value of $s$ at which it meets $\Sigma_k$. We will show that $e^{s_t}$ is comparable to $\|\mathbf{u}(t)\|/\|\mathbf{w}(t)\|$ and that $s_t$ increases by at least a fixed amount in each unit of time. Linearity and the chain rule give
\[
D(\varphi^1)_{\varphi^t(\mathbf{x})} \bigl(\mathbf{u}(t)+e^s \mathbf{w}(t)\bigr)=\mathbf{u}(t+1)+e^s \mathbf{w}(t+1),
\]
so the tangent flow preserves $s$. The first intersection exists because the endpoints $[\mathbf{u}(t)]$ and $[\mathbf{w}(t)]$ lie in opposite cone interiors. For $s\le s_t$, the arc lies in $\mathbb P(\mathcal C_{\le k})$. By Lemma~\ref{lem:uniform-cone-margins}, for every $s\le s_t$, the direction $\ell_{t+1}(s)$ lies in the interior of $\mathbb P(\mathcal C_{\le k})$ at distance at least $\eta_0$ from $\Sigma_k$. Hence
\[
s_{t+1}>s_t,\qquad \operatorname{dist}_{\mathbb P} \bigl(\ell_{t+1}(s_t),\ell_{t+1}(s_{t+1})\bigr)\ge\eta_0.
\]
Differentiating the normalized representative projects $e^s \mathbf{w}(t)$ onto $(\mathbf{u}(t)+e^s \mathbf{w}(t))^\perp$ and divides by $\|\mathbf{u}(t)+e^s \mathbf{w}(t)\|$. Thus
\[
\left\|\frac{\partial}{\partial s} \frac{\mathbf{u}(t)+e^s \mathbf{w}(t)}{\|\mathbf{u}(t)+e^s \mathbf{w}(t)\|}\right\| \le\frac{e^s\|\mathbf{w}(t)\|}{\|\mathbf{u}(t)+e^s \mathbf{w}(t)\|} \le\frac1{\sin\eta_0}.
\]
The last inequality follows by projecting $\mathbf{u}(t)+e^s \mathbf{w}(t)$ onto $\mathbf{u}(t)^\perp$: that component has norm at least $e^s\|\mathbf{w}(t)\|\sin\eta_0$. Comparing distance with arc length now gives
\[
\eta_0\le\frac{s_{t+1}-s_t}{\sin\eta_0},\qquad s_{t+1}-s_t\ge\delta:=\eta_0\sin\eta_0>0.
\]

The boundary direction $\ell_t(s_t)$ is also at projective distance at least $\eta_0$ from both endpoints. Applying the law of sines to the triangle with vertices $0$, $\mathbf{u}(t)$, and $\mathbf{u}(t)+e^{s_t}\mathbf{w}(t)$, we obtain
\[
\sin\eta_0\le e^{s_t}\frac{\|\mathbf{w}(t)\|}{\|\mathbf{u}(t)\|} \le\frac1{\sin\eta_0}.
\]
Since $\mathbf{u},\mathbf{w}$ are unit vectors, $e^{s_0}\ge\sin\eta_0$. Also, $s_j\ge s_0+j\delta$ for every integer $j\ge0$. Consequently,
\[
\frac{\|\mathbf{w}(j)\|}{\|\mathbf{u}(j)\|} \le\frac{e^{-s_j}}{\sin\eta_0} \le\frac{e^{-j\delta}}{\sin^2\eta_0}.
\]

To extend the estimate to every real $t\ge0$, apply the two-sided Gronwall bound from the proof of Lemma~\ref{lem:uniform-cone-margins} between $\lfloor t\rfloor$ and $t$. Using the upper bound for $\mathbf{w}$ and the lower bound for $\mathbf{u}$, we obtain
\[
\frac{\|\mathbf{w}(t)\|}{\|\mathbf{u}(t)\|} \le e^{6C_0} \frac{\|\mathbf{w}(\lfloor t\rfloor)\|} {\|\mathbf{u}(\lfloor t\rfloor)\|}.
\]
Since $\lfloor t\rfloor\ge t-1$, the integer-time estimate gives
\[
\frac{\|\mathbf{w}(t)\|}{\|\mathbf{u}(t)\|} \le \frac{e^{6C_0+\delta}}{\sin^2\eta_0}e^{-\delta t}.
\]
Thus, with $\kappa=e^{-\delta}\in(0,1)$ and $C=e^{6C_0+\delta}/\sin^2\eta_0$,
\begin{equation}\label{eq:domination-estimate}
\frac{\|D(\varphi^t)_{\mathbf{x}}\mathbf{w}\|} {\|D(\varphi^t)_{\mathbf{x}}\mathbf{u}\|} \le C\kappa^t\qquad(t\ge0).
\end{equation}

We now show that $U,V$ do not depend on the chosen subsequence. We already know that the tangent orbit of every vector in $U$ stays in $\mathcal C_{\le k}$ for all time. Conversely, suppose that the tangent orbit of $\mathbf{v}\in E$ stays in $\mathcal C_{\le k}$ for all time. We claim that $\mathbf{v}\in U$. Write $\mathbf{v}=\mathbf{u}+\mathbf{w}$, with $\mathbf{u}\in U$ and $\mathbf{w}\in V$, so that $\mathbf{v}(t)=\mathbf{u}(t)+\mathbf{w}(t)$ along the orbit. Suppose $\mathbf{w}\ne0$. If $\mathbf{u}=0$, then the nonzero vector $\mathbf{v}=\mathbf{w}$ lies in both cone interiors by Lemma~\ref{lem:cone-invariance}, which is impossible. We may therefore compare the two nonzero components at time $-t$. Applying \eqref{eq:domination-estimate} forward from time $-t$ to time $0$ and rescaling gives
\[
\frac{\|\mathbf{u}(-t)\|}{\|\mathbf{w}(-t)\|} \le C\kappa^t\frac{\|\mathbf{u}\|}{\|\mathbf{w}\|} \longrightarrow 0 \qquad(t\to\infty).
\]
It follows from $\mathbf{v}(-t)=\mathbf{u}(-t)+\mathbf{w}(-t)$ that the projective distance between $[\mathbf{v}(-t)]$ and $[\mathbf{w}(-t)]$ tends to zero. On the other hand, the orbits of $\mathbf{v}$ and $\mathbf{w}$ stay in $\mathcal C_{\le k}$ and $\mathcal C_{\ge k+1}$, respectively, so Lemma~\ref{lem:uniform-cone-margins} gives a lower bound of $\eta_0$ for this distance at every time. This contradiction shows that $\mathbf{w}=0$, hence $\mathbf{v}\in U$.

The same argument in forward time shows that every vector whose entire tangent orbit lies in $\mathcal C_{\ge k+1}$ belongs to $V$. Thus the two subspaces are uniquely determined by
\[
\begin{aligned}
U_{\le k}(\mathbf{x}) &=\{\mathbf{v}\in E:D(\varphi^t)_{\mathbf{x}}\mathbf{v}\in\mathcal C_{\le k} \text{ for all }t\in\mathbb R\},\\
V_{\ge k+1}(\mathbf{x}) &=\{\mathbf{v}\in E:D(\varphi^t)_{\mathbf{x}}\mathbf{v}\in\mathcal C_{\ge k+1} \text{ for all }t\in\mathbb R\}.
\end{aligned}
\]

Both families of subspaces are invariant under the tangent flow. For continuity, let $\mathbf{x}^{(j)}\to\mathbf{x}$ and take any convergent subsequence of the corresponding subspaces. For every vector $\mathbf{v}$ in the limiting subspace and every $t\in\mathbb R$, the image $D(\varphi^t)_{\mathbf{x}}\mathbf{v}$ lies in the corresponding cone because the tangent flow is continuous and the cone is closed. The limiting subspace is therefore contained in the corresponding subspace at $\mathbf{x}$. Their dimensions agree, so the spaces are equal. Since the Grassmannian is compact and every convergent subsequence has the same limit, the full sequence converges.

We now combine the splittings for $k=-1$ and $k=0$. Let
\[
E_-=U_{\le-1},\qquad E_+=V_{\ge1},\qquad E_0=U_{\le0}\cap V_{\ge0},
\]
where we omit the common base point $\mathbf{x}$. The cone inclusions and the descriptions above give $U_{\le-1}\subset U_{\le0}$ and $V_{\ge1}\subset V_{\ge0}$. Since $U_{\le-1}\oplus V_{\ge0}=E$, we have $U_{\le0}+V_{\ge0}=E$. The latter two spaces both have dimension $n+1$, so their intersection has dimension two. It follows that
\[
U_{\le0}=E_-\oplus E_0,\qquad V_{\ge0}=E_0\oplus E_+, \qquad E=E_-\oplus E_0\oplus E_+.
\]
The intersection is invariant and, since its dimension is constant, continuous.

For $k=-1$, apply \eqref{eq:domination-estimate} to unit vectors $\mathbf{u}\in E_-$ and $\mathbf{w}\in E_0$; for $k=0$, apply it to unit vectors $\mathbf{u}\in E_0$ and $\mathbf{w}\in E_+$. Taking the supremum in $\mathbf{w}$ and the infimum in $\mathbf{u}$ gives the two stated estimates. Both estimates hold with the same constants.
\end{proof}

Define
\[
 \begin{aligned}
 E_{\le0}(\mathbf{x})&:=E_-(\mathbf{x})\oplus E_0(\mathbf{x}),\\
 E_{\ge0}(\mathbf{x})&:=E_0(\mathbf{x})\oplus E_+(\mathbf{x}).
 \end{aligned}
\]
These two intermediate invariant subspaces have dimension $n+1$ and satisfy
\[
 E_{\le0}(\mathbf{x})\cap E_{\ge0}(\mathbf{x})=E_0(\mathbf{x}),\qquad E_{\le0}(\mathbf{x})+E_{\ge0}(\mathbf{x})=E.
\]

Let $\mathcal G^+$ (resp.\ $\mathcal G^-$) consist of the graphs of globally Lipschitz maps $h^+:E_{\ge 0}^*\to E_-^*$ (resp.\ $h^-:E_{\le 0}^*\to E_+^*$) whose nonzero secants lie in $\mathcal C_{\ge0}$ (resp.\ $\mathcal C_{\le 0}$). Let
\[
 \widehat{\mathcal G}^\pm :=\{\Gamma\in\mathcal G^\pm: \varphi^t(\Gamma)\in\mathcal G^\pm \text{ for every }t\in\mathbb{R}\}.
\]

\begin{lemma}
\label{lem:graph-regularity}
Every graph in $\widehat{\mathcal G}^-\cup\widehat{\mathcal G}^+$ is a closed embedded $C^1$ submanifold of $E$. For $\Gamma_-\in\widehat{\mathcal G}^-$ and $\Gamma_+\in\widehat{\mathcal G}^+$, the tangent spaces are
\[
 \begin{aligned}
 T_{\mathbf{x}}\Gamma_-&=E_{\le0}(\mathbf{x}) &&(\mathbf{x}\in\Gamma_-),\qquad T_{\mathbf{x}}\Gamma_+&=E_{\ge0}(\mathbf{x}) &&(\mathbf{x}\in\Gamma_+).
 \end{aligned}
\]
\end{lemma}

\begin{proof}
We first consider \(\widehat{\mathcal{G}}^-\). Let $\pi:E\to E_{\le 0}^*$ be the orthogonal projection. The directions of $\mathcal C_{\le0}$ are separated from those of $E_+^*=\ker\pi$ by a positive angle, so $\|\pi \mathbf{v}\|\ge c\|\mathbf{v}\|$ for some $c>0$ and every $\mathbf{v}\in\mathcal C_{\le0}$.

Now let $\Gamma\in\widehat{\mathcal G}^-$ and $\mathbf x\in\Gamma$. If $\mathbf{v}$ is a limit of $(\mathbf{y}-\mathbf{x})/\|\mathbf{y}-\mathbf{x}\|$ as $\mathbf{y}\in\Gamma\setminus\{\mathbf{x}\}$ tends to $\mathbf{x}$, then for each $t\in\mathbb R$ the direction of $D(\varphi^t)_{\mathbf x}\mathbf{v}$ is a limit of secant directions of $\varphi^t(\Gamma)$. Since $\varphi^t(\Gamma)\in\mathcal G^-$ and $\mathcal C_{\le0}$ is closed, the entire tangent orbit of $\mathbf{v}$ lies in $\mathcal C_{\le0}$. By Lemma~\ref{lem:dominated-splitting}, $\mathbf{v}\in E_{\le0}(\mathbf x)$.

Thus the tangent cone, viewed as a cone of vectors at $\mathbf x$, is contained in $E_{\le0}(\mathbf x)$. The subspace $E_{\le0}(\mathbf x)$ has dimension $n+1$ and projects isomorphically onto $E_{\le 0}^*$ by the projection estimate. By Theorem~5 of Flett's paper~\cite{Flett67}, the graph map is differentiable at $\pi(\mathbf x)$, and $T_{\mathbf x}\Gamma=E_{\le0}(\mathbf x)$. Its derivative is the linear map whose graph is $E_{\le0}(\mathbf x)$. These subspaces vary continuously with $\mathbf x$ and are uniformly transverse to $\ker\pi$, so the derivative is continuous. Thus $\Gamma$ is a closed embedded $C^1$ submanifold of $E$.

For $\widehat{\mathcal G}^+$ the same argument uses the projection onto $E_{\ge 0}^*$ and the characterization of $E_{\ge0}(\mathbf x)$ in Lemma~\ref{lem:dominated-splitting}.
\end{proof}

\begin{lemma}
\label{lem:graph-compactness}
In each of the families $\widehat{\mathcal G}^{-}$ and $\widehat{\mathcal G}^{+}$, the graphs containing $\mathcal Z_0$ form a nonempty compact set in the topology of locally uniform convergence of the graph maps.
\end{lemma}

\begin{proof}
We first treat \(\widehat{\mathcal G}^{-}\). Let $\pi:E\to E_{\le 0}^*$ be the orthogonal projection. As in the proof of Lemma~\ref{lem:graph-regularity}, the estimate $\|\pi \mathbf{v}\|\ge c\|\mathbf{v}\|$ for $\mathbf{v}\in\mathcal C_{\le0}$ gives a common Lipschitz bound for the graph maps in $\mathcal G^-$. Let $(\Gamma_j)$ be a sequence of graphs in $\mathcal G^-$ containing $\mathcal Z_0$, with graph maps $h_j:E_{\le0}^*\to E_+^*$. Since the $h_j$ vanish on the nonempty set $\mathcal Z_0$ and have a common Lipschitz bound, they are uniformly bounded on each compact set. The Arzel\`a--Ascoli theorem therefore gives a subsequence converging locally uniformly to a function $h$. Its graph $\Gamma$ belongs to $\mathcal G^-$ since the secant condition is closed, and it contains $\mathcal Z_0$ since $h$ vanishes there.

Let $\Gamma_s=\varphi^s(E_{\le 0}^*)$. For $s>0$, Lemma~\ref{lem:cone-invariance} shows that every nonzero secant of $\Gamma_s$ lies in $\mathcal C_{\le0}$. By the projection estimate, $\pi|_{\Gamma_s}$ is bi-Lipschitz onto its image, which is closed by completeness and open by invariance of domain. Thus $\Gamma_s\in\mathcal G^-$. Since the flow fixes $\mathcal Z_0\subset E_{\le0}^*$ pointwise by~\eqref{eq:common-equilibria}, each $\Gamma_s$ contains $\mathcal Z_0$. So, there is a sequence $s_j\to+\infty$ such that the graph maps of $\Gamma_{s_j}$ converge locally uniformly to a map whose graph $\Gamma$ belongs to $\mathcal G^-$ and contains $\mathcal Z_0$.

Fix $t\in\mathbb R$. For all sufficiently large $j$, we have $s_j+t\ge0$, so $\varphi^t(\Gamma_{s_j})=\Gamma_{s_j+t}\in\mathcal G^-$. By continuity of $\varphi^t$, every secant of $\varphi^t(\Gamma)$ is a limit of secants of $\Gamma_{s_j+t}$ and hence lies in the closed cone $\mathcal C_{\le0}$. The projection argument above gives $\varphi^t(\Gamma)\in\mathcal G^-$. Since this holds for every $t$, we have $\Gamma\in\widehat{\mathcal G}^-$.

For compactness, take any sequence in $\widehat{\mathcal G}^-$ whose graphs contain $\mathcal Z_0$. By the first paragraph, a subsequence converges locally uniformly to a graph containing $\mathcal Z_0$. For each $t\in\mathbb R$, all the graphs in the sequence have their time-$t$ images in $\mathcal G^-$, so the preceding argument places the limiting graph in $\widehat{\mathcal G}^-$.

For $\widehat{\mathcal G}^+$, start with $E_{\ge0}^*$ and apply the same proof in backward time, using the backward invariance of $\mathcal C_{\ge0}$.
\end{proof}

To construct the center surfaces, we consider intersections $\Gamma_-\cap\Gamma_+$, where $\Gamma_-\in\widehat{\mathcal G}^{-}$ and $\Gamma_+\in\widehat{\mathcal G}^{+}$ both contain $\mathcal Z_0$.

\begin{lemma}
\label{lem:center-planes}
Every such intersection $\mathcal P=\Gamma_-\cap\Gamma_+$ is a closed embedded $C^1$ plane with the following properties.
\begin{enumerate}
\item The tangent space at each $\mathbf{x}\in\mathcal P$ is $E_0(\mathbf{x})$, and every nonzero secant of $\mathcal P$ lies in $W_0$.
\item Each restriction $r_i|_{\mathcal P}\colon\mathcal P\to\mathbb R^2$ is a $C^1$ diffeomorphism with a bi-Lipschitz constant independent of $i$ and $\mathcal P$.
\end{enumerate}

The family $\mathscr P$ of all such planes is nonempty and invariant under the gradient flow. In the $r_0$ chart, it is compact in the uniform $C^1$ topology.
\end{lemma}

\begin{proof}
By Lemma~\ref{lem:graph-compactness}, there are graphs in both families containing $\mathcal Z_0$. Fix any such pair $\Gamma_-$ and $\Gamma_+$. Their intersection $\mathcal P=\Gamma_-\cap\Gamma_+$ contains $\mathcal Z_0$ and hence is nonempty. By Lemma~\ref{lem:graph-regularity}, the tangent spaces of the two graphs at each point of intersection are $E_{\le0}(\mathbf{x})$ and $E_{\ge0}(\mathbf{x})$. They sum to $E$ and intersect in $E_0(\mathbf{x})$, so the intersection is transverse. It is therefore an embedded $C^1$ surface with tangent space $E_0(\mathbf{x})$, and is closed because both graphs are closed.

Let $\mathbf{x},\mathbf{x}'$ be distinct points of $\mathcal P$. For every $t\in\mathbb R$, the difference $\mathbf{v}(t)=\varphi^t(\mathbf{x}')-\varphi^t(\mathbf{x})$ lies in both $\mathcal C_{\le0}$ and $\mathcal C_{\ge0}$, since $\varphi^t(\Gamma_\pm)\in\mathcal G^\pm$. Apply Lemma~\ref{lem:uniform-cone-margins} forward from $-1$ and backward from $1$. Then $[\mathbf{v}(0)]$ is at least $\eta_0$ from both cone boundaries, so $\mathbf{v}(0)$ lies in both interiors. The uniform distance bound and \eqref{eq:cone-intersection} put the normalized secants in a fixed compact subset of $W_0$. No vector in this compact set has two adjacent zero coordinates, so there is a constant $c_*>0$ such that $\|r_i(\mathbf{v})\|\ge c_*$ for every $\mathbf{v}$ in the set and every \(i\). Hence
\[
 c_*\|\mathbf{x}'-\mathbf{x}\|\le \|r_i(\mathbf{x}')-r_i(\mathbf{x})\|\le \|\mathbf{x}'-\mathbf{x}\|\qquad(\mathbf{x},\mathbf{x}'\in\mathcal P).
\]
Thus $r_i|_{\mathcal P}$ is bi-Lipschitz onto its image, which is closed because $\mathcal P$ is complete. Since every unit tangent vector is a limit of normalized secant vectors, the bound $\|D(r_i|_{\mathcal P})_{\mathbf x}(\mathbf{v})\|\ge c_*\|\mathbf{v}\|$ holds on each tangent space $T_{\mathbf x}\mathcal P$, so $D(r_i|_{\mathcal P})_{\mathbf x}$ is injective. Since both spaces are two-dimensional, $D(r_i|_{\mathcal P})_{\mathbf x}$ is a linear isomorphism. The inverse function theorem therefore shows that $r_i|_{\mathcal P}$ is a local $C^1$ diffeomorphism. Its image is thus open as well as closed in $\mathbb R^2$. Since it is nonempty, it equals $\mathbb R^2$, and $r_i|_{\mathcal P}$ is a global $C^1$ diffeomorphism.

To prove compactness of $\mathscr P$, take a sequence $(\mathcal P_j)$ in $\mathscr P$ and write $\mathcal P_j=\Gamma_{-,j}\cap\Gamma_{+,j}$. By Lemma~\ref{lem:graph-compactness}, we may pass to a common subsequence along which the graph maps of $\Gamma_{-,j}$ and $\Gamma_{+,j}$ converge locally uniformly to those of $\Gamma_-\in\widehat{\mathcal G}^-$ and $\Gamma_+\in\widehat{\mathcal G}^+$, respectively. Both limiting graphs contain $\mathcal Z_0$, so $\mathcal P=\Gamma_-\cap\Gamma_+$ belongs to $\mathscr P$. It remains to show that, along a further subsequence, the parametrizations $g_j=(r_0|_{\mathcal P_j})^{-1}$ converge to $g=(r_0|_{\mathcal P})^{-1}$ in the uniform $C^1$ topology.

All these parametrizations agree with $(r_0|_{E_0^*})^{-1}$ outside the compact set $K=r_0(\iota(\overline{B_R}))$, since every surface contains $\iota(\mathbb R^2\setminus B_R)$ and $r_0$ is injective on each surface. Their common Lipschitz bound and their agreement at an exterior point give, by the Arzel\`a--Ascoli theorem, a subsequence converging uniformly on $K$ and hence on all of $\mathbb R^2$. For each $z\in\mathbb R^2$, the limit of $g_j(z)$ belongs to both limiting graphs and projects to $z$, so it equals $g(z)$.

Since $g_j$ is the inverse of $r_0|_{\mathcal P_j}$, we have
\[
 Dg_j(z)=\left(\left.(Dr_0)_{g_j(z)}\right|_{T_{g_j(z)}\mathcal P_j}\right)^{-1} =\left(r_0|_{E_0(g_j(z))}\right)^{-1}.
\]
 The same formula holds for $Dg(z)$. On $K$, the points $g_j(z)$ and $g(z)$ lie in a common compact subset of $E$. The continuity of $E_0$ and the uniform lower bound for $r_0$ on the tangent spaces therefore give uniform convergence of $Dg_j$ to $Dg$ on $K$. Outside $K$ the derivatives already agree. Thus $\mathscr P$ is compact in the uniform $C^1$ topology.

Finally, $\varphi^t(\Gamma_-\cap\Gamma_+)=\varphi^t(\Gamma_-)\cap\varphi^t(\Gamma_+)$. The two images remain in their respective families of graphs and contain $\mathcal Z_0$, so $\varphi^t(\mathscr P)=\mathscr P$ for every $t\in\mathbb R$.
\end{proof}

Lemma~\ref{lem:center-planes} gives an invariant family. It remains to select an invariant member.

\begin{lemma}\label{lem:invariant-plane-selection}
Let $\mathscr P$ be the compact family of planes containing $\mathcal Z_0$ defined above. There is $\mathcal{P}\in\mathscr P$ such that $\varphi^t(\mathcal{P})=\mathcal{P}$ for every $t\in\mathbb R$.
\end{lemma}
\begin{proof}
We order by inclusion the sets of critical points that contain $\mathcal Z_0$ and are contained in some plane in $\mathscr P$. For each set in a chain, the planes containing it form a nonempty closed subfamily of $\mathscr P$, since containment of a point passes to the limit. These subfamilies are nested, so compactness of $\mathscr P$ gives a plane containing the union of the chain.

Zorn's lemma gives a maximal set $\mathcal Z_{\max}$. We fix a plane $\mathcal P\in\mathscr P$ containing $\mathcal Z_{\max}$. By maximality, the critical points on any such plane are exactly those in $\mathcal Z_{\max}$. To prove that $\mathcal P$ is invariant, it suffices to show that $\xi(\mathbf{x})\in T_{\mathbf{x}}\mathcal P=E_0(\mathbf{x})$ for every $\mathbf{x}\in\mathcal P$.

Fix $\mathbf{x}\in\mathcal P$. We first show that every forward limit point of its orbit belongs to $\mathcal Z_{\max}$ and hence lies on every plane $\varphi^t(\mathcal P)$.

Let $K=r_0(\iota(\overline{B_R}))$, as in the proof of Lemma~\ref{lem:center-planes}. A nonconstant orbit stays over $K$, since every point of $\varphi^t(\mathcal P)$ projecting outside $K$ is an equilibrium. The inverse $r_0$-charts of these planes are uniformly bounded over $K$ because they have a common Lipschitz bound and agree at a point outside $K$. Thus the orbit of $\mathbf{x}$ is bounded, and its $\omega$-limit set, denoted by $\mathcal W$, is nonempty and compact.

Along the orbit we have
\[
 \frac{\mathrm{d}}{\mathrm{d}t}G(\varphi^t(\mathbf{x})) =\|\xi(\varphi^t(\mathbf{x}))\|^2.
\]
Thus $G(\varphi^t(\mathbf{x}))$ is nondecreasing. It is bounded along the orbit, so $G$ takes its limiting value at every point of $\mathcal W$. Since $\mathcal W$ is invariant, the same identity shows that every point of $\mathcal W$ is an equilibrium. For $\mathbf{x}'\in\mathcal W$, take $t_\ell\to\infty$ with $\varphi^{t_\ell}(\mathbf{x})\to\mathbf{x}'$ and a convergent subsequence of $\varphi^{t_\ell}(\mathcal P)$. The limit plane contains $\mathcal Z_{\max}$ and $\mathbf{x}'$, so maximality gives $\mathbf{x}'\in\mathcal Z_{\max}$.

Suppose that $\xi(\mathbf{x})$ has a nonzero component in $E_-(\mathbf{x})$. Write $\mathbf{x}(t)=\varphi^t(\mathbf{x})$ and let $s(t)=\|\xi(\mathbf{x}(t))\|$ be its speed. The orbit is nonconstant, so $s(t)>0$. Since the orbit is bounded and every point of $\mathcal W$ is an equilibrium, $s(t)\to0$ as $t\to\infty$. Fix $T>0$ with $C\kappa^T<1$, where $C,\kappa$ are the constants in Lemma~\ref{lem:dominated-splitting}. For each $j\ge1$, choose $t_j\ge j$ at which $s$ attains its maximum on $[j,\infty)$. Then $s(t_j+T)\le s(t_j)$. Passing to a subsequence, let $\mathbf{x}'$ be the limit of $\mathbf{x}(t_j)$ and $\mathbf{u}$ the limit of the unit velocities. The tangent flow carries $\xi(\mathbf{x})$ to $\xi(\mathbf{x}(t))$, so by Lemma~\ref{lem:dominated-splitting} the $E_0$ and $E_+$ components become negligible relative to the $E_-$ component. Hence $\mathbf{u}\in E_-(\mathbf{x}')$, and
\[
 \|D(\varphi^T)_{\mathbf{x}'}\mathbf{u}\|=\lim_{j\to\infty}\frac{s(t_j+T)}{s(t_j)}\le1.
\]

We now compare $\mathbf{u}$ with the secants from $\mathbf{x}'$ to $\mathbf{x}(t_j)$. Since $\mathbf{x}'\in\mathcal Z_{\max}$, both points lie on $\varphi^{t_j}(\mathcal P)$. By Lemma~\ref{lem:center-planes}, all these planes have the same tangent space at $\mathbf{x}'$, namely $E_0(\mathbf{x}')$. Let $g_j$ be the inverse $r_0$-chart of $\varphi^{t_j}(\mathcal P)$, and set $z'=r_0(\mathbf{x}')$ and $z_j=r_0(\mathbf{x}(t_j))$. Along a subsequence the maps $g_j$ converge in $C^1$, so their derivatives are equicontinuous near $z'$. Since $z_j\to z'$, integration along $[z',z_j]$ gives
\[
 \begin{aligned}
 \mathbf{x}(t_j)-\mathbf{x}' &=\int_0^1 Dg_j\bigl(z'+s(z_j-z')\bigr)(z_j-z')\,\mathrm{d}s\\
 &=Dg_j(z')(z_j-z')+o\bigl(\|z_j-z'\|\bigr).
 \end{aligned}
\]
The first term on the right lies in $E_0(\mathbf{x}')$, and $\|z_j-z'\|\le\|r_0\|\,\|\mathbf{x}(t_j)-\mathbf{x}'\|$. Thus the normalized secants converge, along a further subsequence, to a unit vector $\mathbf{v}\in E_0(\mathbf{x}')$.

Since $\mathbf{u}$ is a unit vector in $E_-(\mathbf{x}')$ and $\|D(\varphi^T)_{\mathbf{x}'}\mathbf{u}\|\le1$, Lemma~\ref{lem:dominated-splitting} gives
\[
 \bigl\|D(\varphi^T)_{\mathbf{x}'}|_{E_0(\mathbf{x}')}\bigr\|\le C\kappa^T\|D(\varphi^T)_{\mathbf{x}'}\mathbf{u}\|\le C\kappa^T<1.
\]
At the equilibrium $\mathbf{x}'$, the variational equation is $\dot{\mathbf{w}}=B\mathbf{w}$ with $B=D\xi(\mathbf{x}')$. Its flow preserves $E_0(\mathbf{x}')$, so $B\mathbf{v}\in E_0(\mathbf{x}')$. If $B\mathbf{v}=0$, then $D(\varphi^T)_{\mathbf{x}'}\mathbf{v}=\mathbf{v}$, contrary to the strict contraction above. Thus $B\mathbf{v}\ne0$. Taylor's formula gives
\[
 \frac{\xi(\mathbf{x}(t_j))}{\|\mathbf{x}(t_j)-\mathbf{x}'\|} \longrightarrow B\mathbf{v}.
\]
Hence $\mathbf{u}=B\mathbf{v}/\|B\mathbf{v}\|\in E_0(\mathbf{x}')$, contrary to $\mathbf{u}\in E_-(\mathbf{x}')$. This rules out a nonzero $E_-$ component.

The same argument for $-\xi$, using the $\alpha$-limit set of $\mathbf{x}$, excludes a nonzero $E_+$ component.

Thus $\xi(\mathbf{x})\in E_0(\mathbf{x})=T_{\mathbf{x}}\mathcal P$ for every $\mathbf{x}\in\mathcal P$. In local charts on $\mathcal P$, the restricted field is continuous and has local solutions. By uniqueness, these solutions agree with the ambient trajectories. At any finite endpoint, completeness of the ambient flow and closedness of $\mathcal P$ give a limit point in $\mathcal P$, where the local argument applies again. This works in both time directions, so $\varphi^t(\mathcal P)=\mathcal P$ for every $t\in\mathbb R$.
\end{proof}

Lemma~\ref{lem:invariant-plane-selection} gives an invariant plane in the family constructed in Lemma~\ref{lem:center-planes}, which completes the proof of Theorem~\ref{thm:invariant-plane}.

\end{document}